\documentclass[11pt]{amsart}
\usepackage[margin=1.15in]{geometry}
\usepackage{amssymb}
\usepackage[hidelinks]{hyperref}

\newtheorem{theorem}{Theorem}
\newtheorem{proposition}[theorem]{Proposition}
\newtheorem{lemma}[theorem]{Lemma}
\newtheorem{corollary}[theorem]{Corollary}
\theoremstyle{remark}
\newtheorem{remark}[theorem]{Remark}
\numberwithin{equation}{section}

\newcommand{\Z}{\mathbb{Z}}
\newcommand{\T}{\mathbb{T}}
\newcommand{\Pone}{\mathbb{P}^1}
\newcommand{\F}{\mathbb{F}}
\newcommand{\Hh}{\mathcal{H}}

\newcommand{\St}{\mathcal{S}}
\newcommand{\Pp}{\mathcal{P}}
\newcommand{\Bb}{\mathcal{B}}
\newcommand{\Zz}{\mathcal{Z}}
\newcommand{\bA}{\mathbf{A}}
\newcommand{\bM}{\mathbf{M}}
\newcommand{\bu}{\mathbf{u}}
\newcommand{\AAA}{\mathbb{A}}
\newcommand{\vac}{|0\rangle}
\newcommand{\ket}[1]{|#1\rangle}
\newcommand{\bra}[1]{\langle #1|}
\newcommand{\D}{\mathbb{D}}
\newcommand{\N}{\mathbb{N}}
\newcommand{\Fb}{\mathfrak{F}}
\newcommand{\cw}{\mathfrak{c}_w}
\newcommand{\fa}{\mathfrak{a}}
\newcommand{\fr}{\mathfrak{r}}
\newcommand{\Wp}{\mathcal{W}}
\newcommand{\ff}{\mathfrak{f}}
\title{Two-point Chowla and multiplicative functions at shifted primes}
\author{Scott D. Hughes}
\date{}

\begin{document}

\begin{abstract}
Let $L=\log x$, and let $a_1n+b_1$ and $a_2n+b_2$ be fixed integer affine forms with positive leading coefficients and $a_1b_2\ne a_2b_1$.
For every fixed $0<\eta<1/2$, we prove that $\sum_{n\le x}\mu(a_1n+b_1)f(a_2n+b_2)=O(xL^{-1/2+\eta})$ uniformly over multiplicative functions $f$ with $|f|\le1$. When both factors are the M\"obius function, or both are the Liouville function, the bound improves to $O(xL^{-1+\eta})$.
For every fixed nonzero integer $\nu$, we compare the log-weighted prime sum $\sum_{p\le x}(\log p)f(p+\nu)$ with $\sum_{n\le x}\Lambda_w(n)f(n+\nu)$, where $\Lambda_w$ is the Cram\'er model sifted to $w=L^{B_0}$ for an absolute $B_0$. The error is $O(xL^{-1/2+\eta})$ uniformly in $f$, and its supremum over $f$ is at least of order $x(\log L)/L$.
For multiplicative $f$ bounded by the divisor function $d_C$, the comparison gives an error of $O(xL^{C/2-1+\eta})$ with the sifting exponent chosen in terms of the fixed positive integer $C$.
In particular, for each fixed integer $k\ge1$ and fixed nonzero integer $h$, we obtain $\sum_{p\le x}(\log p)d_k(p+h)=xQ_{k,h}(L)+O(xL^{k/2-1+\eta})$, determining the top $\lceil k/2\rceil$ coefficients of the polynomial $Q_{k,h}$ of degree $k-1$.
The proof adapts the determinant method of L\"u, Wang and Wu. An amplifier reduces the shifted sum to bilinear forms, and a tensor product argument bounds their moments. The main statements have Lean proofs under explicitly stated hypotheses from the literature.
\end{abstract}

\maketitle

\section{Results}

Throughout $L=\log x$, $\D$ is the closed unit disc, and for $w\ge2$
\[
\Lambda_w(n)=\prod_{q\le w}\frac q{q-1}1_{q\nmid n}.
\]
A function is multiplicative in the usual sense; it may depend on $x$. Terms in which a function is evaluated at a nonpositive integer are omitted from all sums. We write $\tau_k=d_k$ for the $k$-fold divisor function, $P^-(1)=\infty$, $P^+(1)=1$, and $\operatorname{rad}(h)=\operatorname{rad}(|h|)$ for $h\ne0$; variables indexing Euler products run over primes, and all asymptotic estimates hold for $x$ sufficiently large in terms of the fixed parameters. L\"u, Wang and Wu \cite{LWW} announce $\sum_{p\le x}\mu(p+2)=o(\pi(x))$. In a recent preprint Lichtman \cite{Li} obtains $\sum_{n\le X}\mu(n)\mu(n+1)\ll_\varepsilon X(\log X)^{-1+\varepsilon}$ by a variant of the method of \cite{PD,LWW}, and states the bound $\pi(X)(\log X)^{-1/2+\varepsilon}$ for the sum of \cite{LWW}; see the remarks after Corollaries~\ref{cor:two} and \ref{cor:parity}. The first main result concerns the sum in which a prime is replaced by the M\"obius function, and the function at the second form is arbitrary.

\begin{theorem}\label{thm:mobius}
Fix $0<\eta<1/2$ and integers $a_1,a_2\ge1$ and $b_1,b_2$ with $a_1b_2\ne a_2b_1$. Let $f,g:\N\to\D$ be multiplicative, with $g(p)=-1$ for all primes $p>\exp(L^{1-\eta})$. Then
\[
\sum_{n\le x}g(a_1n+b_1)f(a_2n+b_2)\ll xL^{-1/2+\eta},
\]
with an implied constant depending only on $\eta$ and the forms.
\end{theorem}

If both functions are of M\"obius type, the exponent doubles.

\begin{theorem}\label{thm:chowla}
Fix $0<\eta<1$ and the forms as in Theorem~\ref{thm:mobius}. Let $f,g:\N\to\D$ be multiplicative, with $f(p)=g(p)=-1$ for all primes $p>\exp(L^{1-\eta})$. Then
\[
\sum_{n\le x}g(a_1n+b_1)f(a_2n+b_2)\ll xL^{-1+\eta}.
\]
\end{theorem}

Both theorems also hold with a bounded weight of fixed period (with implied constants depending also on its bound and period), in particular with Dirichlet characters of fixed modulus at the two forms, and with each M\"obius-type function twisted by $n^{iv}$, $|v|\le x(\log x)^{-2}$; see Remark~\ref{rem:twist}.

The next result says that primes are, at this resolution, indistinguishable from presieved integers.

\begin{theorem}\label{thm:cramer}
There is an absolute $B_0$ with the following property. Fix $0<\eta<1/2$ and integers $\fa\ge1$ and $\nu\ne0$. For every multiplicative $f:\N\to\D$ and every $w$ with $L^{B_0}\le w\le\exp(L^{1/2})$,
\[
\sum_{p\le x}(\log p)f(\fa p+\nu)=\sum_{n\le x}\Lambda_w(n)f(\fa n+\nu)+O_{\eta,\fa,\nu}\bigl(xL^{-1/2+\eta}\bigr).
\]
\end{theorem}

\begin{proposition}\label{prop:sharp}
Fix $\nu\ne0$. There is a multiplicative $f:\N\to\{\pm1\}$, depending on $x$, with $\sum_{n\le x}\mu(n)f(n+\nu)\gg_\nu x/L$. For every $w$ in the range of Theorem~\ref{thm:cramer} there is also such an $f$, depending on $x$ and $w$, for which the two sides of that theorem with $\fa=1$ differ by $\gg_\nu x(\log L)/L$.
\end{proposition}

For the instances in Proposition~\ref{prop:sharp}, the supremum over $f$ of the error lies between $x/L$ and $xL^{-1/2+\eta}$ in Theorem~\ref{thm:mobius}, and between $x(\log L)/L$ and $xL^{-1/2+\eta}$ in Theorem~\ref{thm:cramer}. The first lower bound is the size of the main term in the twin prime problem with one logarithmic weight (an unweighted prime-pair count has conjectural scale $x/L^2$), and the second exceeds it. So in neither theorem can the error be $o(x/L)$ uniformly in $f$. This may be viewed as a uniform form of the parity obstruction: $f$ can be chosen freely on the primes. Proposition~\ref{prop:sharp} does not limit the error for a specified $f$. This construction does not apply to Theorem~\ref{thm:chowla}, where $f$ is fixed on the large primes; see the remarks at the end of the paper for the limit of the exponent there.

The theorems above do not need $f$ to be bounded. Let $d_C$ be the $C$-fold divisor function.

\begin{theorem}\label{thm:divisor}
Fix an integer $C\ge1$. Theorems~\ref{thm:mobius} and \ref{thm:cramer} remain true for every multiplicative $f$ with $|f|\le d_C$, with $B_0$ now depending on $C$, and with the exponent $-1/2+\eta$ of $L$ replaced by $C(1/2+\eta)-1$.
\end{theorem}

The natural size of these sums is $xL^{C-1}$, so the relative saving is $L^{-C/2+C\eta}$, and it improves as $C$ grows. The main term of the prime sum is then that of the model, and for divisor functions it can be computed. For integers $k\ge1$ and $h\ne0$, put
\[
A_{k,h}(s)=\prod_{q\mid h}\frac q{q-1}\bigl(1-q^{-s}\bigr)^k\prod_{q\nmid h}\frac q{q-1}\Bigl(1-\frac{(1-q^{-s})^k}{q-1}\Bigr),
\]
which converges absolutely for $\Re s>0$, and define the polynomial $Q_{k,h}$ of degree $k-1$ by $xQ_{k,h}(\log x)=\operatorname{Res}_{s=1}\frac{x^s}s\zeta(s)^kA_{k,h}(s)$.

\begin{corollary}\label{cor:titchmarsh}
For fixed integers $k\ge1$, $h\ne0$ and fixed $\eta>0$,
\[
\sum_{p\le x}(\log p)\,d_k(p+h)=xQ_{k,h}(L)+O_{k,h,\eta}\bigl(xL^{k/2-1+\eta}\bigr).
\]
\end{corollary}

The leading coefficient of $Q_{k,h}$ is $A_{k,h}(1)/(k-1)!$, and $A_{k,h}(1)=\prod_q\mathfrak S_{k,q}(h)$ is the singular series predicted in \cite[Remark~1.2]{MRT}. For fixed $\eta$, the displayed error is smaller than the term of degree $j$ when $j>k/2-1+\eta$; since $\eta>0$ is arbitrary, the corollary determines the top $\lceil k/2\rceil$ coefficients and nothing more. For $k=1$ it is a weak form of the prime number theorem. For $k=2$ the constant is $\frac{\zeta(2)\zeta(3)}{\zeta(6)}\prod_{q\mid h}\frac{(q-1)^2}{q^2-q+1}$, Titchmarsh's, and the much stronger results of Fouvry and of Bombieri, Friedlander and Iwaniec are described in \cite[\S1]{MRT}. For $k\ge3$ and fixed $h$, \cite[p.~7]{MRT} records that even the asymptotic was open. The recent preprint of Hu, L\"u, Wang and Wu \cite{HLWW} obtains the leading term for every $k\ge2$ and fixed $h\ne0$, without a rate; its constant is $A_{k,h}(1)/(k-1)!$. Corollary~\ref{cor:titchmarsh} has in addition the error term and the coefficients below the leading one. We know of no other unconditional result, although our search was limited. The conjecture \cite[Conjecture~1.1(iii)]{MRT} has error $x^{1/2+o(1)}$, far below ours. Here too the limit is the set of unmarked integers.

Theorem~\ref{thm:divisor} bounds $f$ on the unmarked integers by $d_C$. A smaller majorant gives more.

\begin{theorem}\label{thm:weighted}
Fix an integer $C\ge1$ and $E_0\ge0$. Let $F\ge0$ be multiplicative with $F\le d_C$, and let $0\le\delta\le C$ be such that
\begin{equation}\label{eq:density}
\sum_{y<q\le y'}\frac{F(q)}q\ge\delta\log\frac{\log y'}{\log y}-E_0\qquad(2\le y<y'\le x),
\end{equation}
the sum being over primes. Then Theorems~\ref{thm:mobius} and \ref{thm:cramer} remain true for every multiplicative $f$ with $|f|\le F$, with $B_0$ depending on $C$, with implied constants depending also on $C$ and $E_0$, and with $xL^{-1/2+\eta}$ replaced by
\[
xL^{-1-\delta/2+\eta}\exp\Bigl(\sum_{q\le x}\frac{F(q)}q\Bigr).
\]
\end{theorem}

For $F=1$ and $\delta=1$ this is Theorems~\ref{thm:mobius} and \ref{thm:cramer}, and for $F=d_C$ and $\delta=C$ it implies Theorem~\ref{thm:divisor}, with the exponent $C/2-1+\eta$. If $\sum_{q\le x}F(q)/q=\delta\log L+O(1)$, then the natural size of the sums is $xL^{\delta-1}$, and the relative saving is $L^{-\delta/2+\eta}$ for every $\delta>0$. For $\delta\le1/2$ the main term is smaller than the error term of Theorem~\ref{thm:cramer}. The simplest such case is the indicator of the sums of two squares, with $\delta=1/2$.

\begin{corollary}\label{cor:squares}
Fix an integer $\nu\ne0$ and $\eta>0$. The number of primes $p\le x$ for which $p+\nu$ is a sum of two squares of integers is $C_\nu x(\log x)^{-3/2}\bigl(1+O_{\nu,\eta}((\log x)^{-1/4+\eta})\bigr)$, where
\[
C_\nu=\frac1{\sqrt2}\prod_{q\equiv3\,(4)}\Bigl(1-\frac1{q^2}\Bigr)^{-1/2}\prod_{\substack{q\equiv3\,(4)\\q\nmid\nu}}\Bigl(1-\frac1{q(q-1)}\Bigr)\prod_{\substack{q\equiv3\,(4)\\q\mid\nu}}\Bigl(1+\frac1q\Bigr).
\]
\end{corollary}

The first product in $C_\nu$, with the factor $1/\sqrt2$, is the constant $K$ in Landau's theorem that the sums of two squares up to $x$ number $\sim Kx/\sqrt{\log x}$. The factor at each $q\equiv3\pmod4$ is the ratio of the probabilities that the exponent of $q$ in $p+\nu$, respectively in a random integer, is even. For the earlier order-of-magnitude result $x/(\log x)^{3/2}$ of Iwaniec \cite{Iw72}, see \cite[\S1]{NX}, which also records that no unconditional asymptotic formula was known for $\nu=-1$. The recent preprint of Jiang, Lau and L\"u \cite{JLL} gives one, with the constant $C_{-1}$ and the relative error $O((\log\log x)^{-1/2})$, by the method of \cite{PD,LWW}. Corollary~\ref{cor:squares} is for every $\nu\ne0$, and its relative error is a power of $\log x$. We have not been able to consult \cite{Iw72} or the earlier conjectures directly, and our search was limited.

\begin{corollary}\label{cor:two}
For each fixed $\eta>0$ and forms as in Theorem~\ref{thm:mobius},
\[
\sum_{n\le x}\lambda(a_1n+b_1)\lambda(a_2n+b_2)\ll xL^{-1+\eta},\qquad \sum_{n\le x}\mu(a_1n+b_1)\mu(a_2n+b_2)\ll xL^{-1+\eta}.
\]
Moreover, for $\varepsilon_1,\varepsilon_2\in\{\pm1\}$ and $\nu\ne0$, one has $\#\{n\le x:\lambda(n)=\varepsilon_1,\lambda(n+\nu)=\varepsilon_2\}=\frac14x+O(xL^{-1+\eta})$ and $\#\{n\le x:\mu(n)=\varepsilon_1,\mu(n+\nu)=\varepsilon_2\}=\frac14\#\{n\le x:\mu^2(n)\mu^2(n+\nu)=1\}+O(xL^{-1+\eta})$.
\end{corollary}

These bounds compare with the saving $(\log X)^{-c}$, for an unspecified absolute $c>0$, for $\lambda$ at all fixed affine forms in \cite[Theorem~1.1]{OTP}, and with \cite[Theorem~1.2]{OTP}, which has no rate but allows one factor to be any uniformly nonpretentious function. Here the exponent is explicit and, in Theorem~\ref{thm:mobius}, uniform in the second function, while the first function must be of M\"obius type on large primes. For $\mu(n)\mu(n+1)$ the second bound of Corollary~\ref{cor:two} is \cite[Theorem~1.1]{Li}, proved there by a variant of the method of \cite{PD,LWW}; it is said there that the proof applies also to $\lambda$ and to any fixed shift. For logarithmic averages, \cite[Theorem~1.2]{H} gives an effective bound in every averaging window, uniform over the pairs of forms of bounded height and with $\lambda$ or $\mu$ in each position, at the cost of a threshold that is an iterated exponential; the constants of the present paper are ineffective.

\begin{corollary}\label{cor:parity}
For each fixed $\eta>0$ and $\nu\ne0$, $\sum_{p\le x}\mu(p+\nu)$ and $\sum_{p\le x}\lambda(p+\nu)$ are $\ll\pi(x)L^{-1/2+\eta}$. Moreover, for even $\nu$ and uniformly for $Z_0\ge2$ with $\log Z_0\le L^{1/2-2\eta}$, the primes $p\le x$ with $P^-(p+\nu)>Z_0$ and $\mu(p+\nu)\ne0$ number $\asymp\pi(x)/\log Z_0$, and among them those with $\mu(p+\nu)=1$ and those with $\mu(p+\nu)=-1$ have the same frequency up to a factor $1+O(L^{-\eta})$.
\end{corollary}

For $\mu$ and $\nu=2$ the first bound of Corollary~\ref{cor:parity} is stated in \cite[Theorem~1.2]{Li}, as a consequence of the method of that paper.\par Since $f$ is arbitrary in Theorem~\ref{thm:cramer}, the theorem can be integrated over $f$.

\begin{corollary}\label{cor:additive}
Let $w,\eta$ be as in Theorem~\ref{thm:cramer}, $d\ge1$, $\nu\ne0$, and let $u:\N\to\Z^d$ be additive. Then, uniformly in $u$ and $k\in\Z^d$,
\[
\sum_{\substack{p\le x\\u(p+\nu)=k}}\log p=\sum_{\substack{n\le x\\u(n+\nu)=k}}\Lambda_w(n)+O_{\eta,d,\nu}\bigl(xL^{-1/2+\eta}\bigr).
\]
For $u=\Omega$ and $\nu=2$ let $y=\log L$, $\alpha=(k-1)/y$, and for $|z|<3$ put
\[
\mathfrak G(z)=2^{1-z}\prod_{q>2}\Bigl(1-\frac zq\Bigr)^{-1}\Bigl(1-\frac1q\Bigr)^{z}\Bigl(1-\frac{1-z}{(q-1)^2}\Bigr).
\]
If $\alpha$ lies in a compact subset of $(0,3)$, then
\[
\#\{p\le x:\Omega(p+2)=k\}\sim\frac{\pi(x)}{L}\,\frac{y^{k-1}}{(k-1)!}\,\frac{\mathfrak G(\alpha)}{\Gamma(1+\alpha)}.
\]
\end{corollary}

Here $\mathfrak G(0)=2\prod_{q>2}(1-(q-1)^{-2})$ is the twin prime constant, which is the expected consistency with $k=1$; that case lies outside the range. Without the last factor of the product, and with $2^{1-z}$ replaced by $(1-z/2)^{-1}2^{-z}$, this is the classical Sathe--Selberg constant, which has a pole at $z=2$ that is absent here since $p+2$ is odd. Instead $\mathfrak G$ has a pole at $z=3$, from the prime $3$, the smallest prime available to the odd number $p+2$.

The last main result of this section is the form in which the method actually works: it is an estimate for almost every value of the cofactor. Let the bands $\Pp_i$, the sets $A_T$ and the parameters be as in \S\ref{sec:amp}.

\begin{theorem}\label{thm:cofactor}
Fix $c\ge2$, $0<\vartheta<1/2$, $0<\kappa<\min(\vartheta,(1-2\vartheta)/3)$ and $A>0$. There are a fixed $K_0$ and a fixed $B$ such that, for every fixed $\nu\ne0$, every $K_0$-subset $T$ of the bands, every $\xi$ from the band primes to $\D$ with $\xi(a)=\prod_{p\mid a}\xi(p)$ on $A_T$, every $g$ as in Theorem~\ref{thm:mobius} with $1-\eta$ replaced by $1-\kappa$, and every $w$ with $L^{B}\le w\le\exp(L^{1-\kappa})$,
\begin{gather*}
\sum_{h}\Bigl|\sum_{\substack{a\in A_T\\x<ah-\nu\le2x}}\xi(a)g(ah-\nu)\Bigr|\ll xL^{-A},\\
\sum_{h}\Bigl|\sum_{\substack{a\in A_T\\x<ah-\nu\le2x}}\xi(a)\bigl(\Lambda(ah-\nu)-\Lambda_w(ah-\nu)\bigr)\Bigr|\ll xL^{-A},
\end{gather*}
uniformly in $T,\xi,g,w$, with an implied constant depending on $\nu$ and the fixed parameters.
\end{theorem}

So for almost all $h$ the multiset $\{ah-\nu\}_{a\in A_T}$, of $x^{o(1)}$ elements, contains the number of primes that the local densities predict, and M\"obius cancels on it. In particular, restricting the second sum of Theorem~\ref{thm:cofactor} to prime cofactors $q$ gives $\bigl|\sum_{q\ \mathrm{prime},\,a\in A_T,\,x<aq-\nu\le2x}\xi(a)(\Lambda-\Lambda_w)(aq-\nu)\bigr|\ll xL^{-A}$ for every fixed $A>0$ and $\nu\ne0$. Taking $\xi=1$, choosing $A>1$ (so that $L^{-A}$ is smaller than the density of the primes), removing prime powers, and evaluating the model $\Lambda_w$ yields the Hardy--Littlewood count of pairs of primes $(p,q)$ with $p+\nu=aq$, on average over $a\in A_T$ and with error $xL^{-A}$; when $\nu$ is odd every $a\in A_T$ is odd for large $x$, so $aq-\nu$ is even for $q>2$ and the singular series vanishes, whereas for even $\nu$ the main term is positive (as used in Corollary~\ref{cor:moduli}). For one fixed $a$ this is a fixed two-linear-form prime-pair problem, and here $A_T$ has only $x^{o(1)}$ elements, each of size $x^{o(1)}$. This is a strong statement, which should be kept in mind when weighing a method that has not been refereed. A formal version of Theorem~\ref{thm:cofactor} has been checked in Lean by a proof that assumes no statement of \cite{LWW} or \cite{PD}; the consequences drawn in this remark were not themselves formalized. See the paragraph on formal verification at the end of this section.

\begin{corollary}\label{cor:moduli}
For every fixed integer $b\ne0$, every $A,\kappa>0$ and all large $H$, all but $O_{A,\kappa,b}(H(\log H)^{-A})$ integers $h\le H$ coprime to $b$ have a prime $p\equiv b\pmod h$ with $h<p\le h\exp((\log h)^\kappa)$. Moreover, $P^+(p+2)\ge p\exp(-(\log p)^\kappa)$ for $\gg\pi(x)/\log x$ primes $p\le x$.
\end{corollary}

By comparison, the Bombieri--Vinogradov theorem gives such a prime for almost all $h$ with $p\le h^{2+\varepsilon}$, a result of Kumar Murty recalled in \cite{Gr89}; for a fixed class \cite[Theorem~1]{Gr89} gives $p<h^2/g(h)$ for almost all $h$, whenever $g>0$, $\log g(h)=o(\log h)$ and $h^2/g(h)$ is eventually increasing; and the Elliott--Halberstam conjecture would give $p\le h^{1+\varepsilon}$. The second statement of Corollary~\ref{cor:moduli} should be compared with the Poisson--Dirichlet law for $p-1$ in \cite[Theorem~1.1]{PD}, which gives a positive proportion of $p$ with $P^+(p-1)\ge p^{1-\varepsilon}$, for fixed $\varepsilon$. Neither assertion of Corollary~\ref{cor:moduli} conflicts with the oscillation theorems of \cite{FG,FGHM} for moduli near $x$; see the remarks at the end of the paper. In Corollary~\ref{cor:modulilow} the factor $\exp((\log h)^\kappa)$ is lowered to a power of $\log h$, and the comparison for that range is in Remark~\ref{rem:lowosc}.

\emph{Status and sources.} The method is the determinant method of \cite{LWW}, whose construction follows \cite{PD}; neither is refereed. Nothing from them is used as a black box: every step of the method that we need is proved below, adapted to the present coefficients and parameters, and the only results quoted without proof are standard results of analytic number theory, together with those named in this paragraph. The formal proofs described at the end of this section likewise have no statement of \cite{LWW} or \cite{PD} as a hypothesis. The input on short sums of $\mu$ is the case $r=1$ of \cite[Lemma~3.9(ii)]{MSTT}, which Lemma~\ref{lem:mstt} proves from the Vinogradov--Korobov zero-free region in the form of \cite[Theorem~1.1]{Khale} and Ford's bound \cite[Theorem~1]{Ford}. Ford's bound is used again in Lemma~\ref{lem:zetasum}, and Shiu's theorem \cite{Shiu} on multiplicative functions in progressions is used in the proof of \eqref{eq:cofactorg}. The Siegel--Walfisz theorem, used at low heights in Lemma~\ref{lem:mstt}, makes the implied constants ineffective. Theorems~\ref{thm:divisor} and \ref{thm:weighted}, Corollaries~\ref{cor:titchmarsh} and \ref{cor:squares} and the second part of Corollary~\ref{cor:additive} use in addition Pollack's sieve bound for multiplicative functions \cite[Theorem~1.1]{Pollack}. Corollary~\ref{cor:squares} also uses Landau's theorem with an error term, and the second part of Corollary~\ref{cor:additive} uses \cite[Theorems~7.17--7.19]{MV}. Sections~\ref{sec:moment}--\ref{sec:dirty} give a self-contained short proof of the moment bound and replace \cite[\S\S4.4--4.5]{LWW}. Section~\ref{sec:engine} writes out in a different form what replaces \cite[\S\S4.2, 4.3, 4.6, 4.7]{LWW}. That a bounded function of the cofactor disappears under Cauchy's inequality is known: see \cite[Theorem~3.1]{PD} for functions invariant under the band primes, and \cite[Remark~6.17]{W} for roughness conditions. A common sign that cancels on a shared dilation occurs in \cite{EVEN}. The new points here are the following, together with the extension to bands starting at a power of $L$ in \S\ref{sec:low}.
\begin{enumerate}
\item The band primes may carry arbitrary coefficients in $\D$, because on a joined pair of lists the coefficient is conjugation by a diagonal unitary, and the unit disc is the convex hull of its boundary.
\item One-sided roughness suffices in the bilinear form, and this reaches $\mu$ itself in place of $\Lambda$.
\item The parity classes and the map $T$ of \cite[\S4.2]{LWW} are not needed. Positions may be all primitive vectors, the condition that the shift divides a determinant is automatic along a path, and the model is the same for every shift. So there is no parity condition on $n$ or on the cofactor, and every fixed shift is treated at once. A dilation is absorbed by the $Z$-smooth part of the M\"obius coefficient, and a congruence by the free coefficient on the cofactor, and this gives all affine forms.
\item The amplifier makes the shifted side bilinear, so that the large sieve treats Type I sums for every $f$, and only conductors below a power of $L$ survive. These are matched exactly by $\Lambda_w$.
\item The exponent $1/2$ comes from an exact amplifier replacing the averaging in \cite{LWW}, together with undamped moments that admit primes up to $\exp(L^{1/2-o(1)})$.
\item Theorem~\ref{thm:mobius} allows $g$ to vanish on band primes, and so the condition that one form has few marked bands can be moved into the M\"obius-type function. This is what permits the amplifier at one form and then at the other, and it doubles the exponent in Theorem~\ref{thm:chowla}.
\item The coefficient $\gamma$ on the cofactor may be unbounded, by truncating it at a power of $L$. So for $|f|\le d_C$ the only other change is a sieve upper bound on the unmarked integers. The evaluation of the model for $d_k$ is elementary and needs neither the amplifier nor the large sieve.
\end{enumerate}\par\emph{Formal verification.} Formal versions of the statements of Theorems~\ref{thm:mobius}, \ref{thm:chowla}, \ref{thm:cramer}, \ref{thm:divisor}, \ref{thm:weighted}, \ref{thm:cofactor} and~\ref{thm:low}, of Proposition~\ref{prop:sharp}, and of Corollaries~\ref{cor:titchmarsh}, \ref{cor:squares}, \ref{cor:two}, \ref{cor:parity}, \ref{cor:additive}, \ref{cor:moduli} and~\ref{cor:modulilow} have been written in Lean~4 \cite{Lean} (version 4.35.0) with the library Mathlib \cite{Mathlib}. For each formal statement a proof has been checked by the Lean kernel and by a second, independent kernel, with no axioms beyond the three standard ones. Each formal statement is the printed one, with the conventions of this section written out, or implies it. The formal proofs have the following theorems from the literature as hypotheses, stated in Lean, and no other unproved statement. For Proposition~\ref{prop:sharp} there are none. Every other listed statement has as hypotheses both inequalities of \cite[Theorem~1]{Ford}, together with \cite[Theorem~1.1]{Khale} and \cite[(5.80)]{IK}. Theorems~\ref{thm:divisor} and~\ref{thm:weighted}, Corollaries~\ref{cor:titchmarsh} and~\ref{cor:squares} and the second part of Corollary~\ref{cor:additive} have in addition \cite[Theorem~1.1]{Pollack}; Corollary~\ref{cor:squares} has also Landau's theorem with an error term, in the form stated in the proof of that corollary; and the second part of Corollary~\ref{cor:additive} has also \cite[Theorem~7.17]{MV} and, only to write the main term with $\pi(x)$, the prime number theorem $\pi(x)\sim x/\log x$. Every other theorem quoted in this paper is either proved in Lean or not used by the formal proofs, which in places take a different route from the text; for example, they do not use Shiu's theorem.\par What the kernels certify is the formal statements under these hypotheses. That the formal statements stand to the printed ones as just described, and that the formal hypotheses agree with their sources, was checked by reading; the text of the proofs below was not itself formalized. The formal development includes Lean proofs by others, among them the formalization of the Bombieri--Vinogradov theorem in S.~Hubbard's GoldbachLean, which includes code of the PrimeNumberTheoremAnd project; A.~Mellendijk's formalization of Selberg's sieve; and combinatorial sieve lemmas adapted from files of J.~Davies in Lean Pool. The Lean source files, pinned toolchain and Mathlib manifest, mechanical audit script, and reproducible independent-kernel replay record (\texttt{nanoda\_bin} 0.4.24 via \texttt{lean4export} v4.35.0, \texttt{docs/NANODA-REPLAY.md}) are archived at \url{https://github.com/scottdhughes/chowla-shifted-primes-lean} (release \texttt{v1.0.0}).

\section{The amplifier and the deductions}\label{sec:amp}

Fix $c\ge2$, $0<\vartheta<1/2$ and $0<\kappa<\kappa_0:=\min(\vartheta,(1-2\vartheta)/3)$. Put $w_1=L^\kappa$, $w_{i+1}=8cw_i$, and let $N_*$ be maximal with $cw_{N_*}\le L^\vartheta$. The \emph{bands} are
\[
\Pp_i=\{p:e^{w_i}<p\le e^{cw_i}\}\qquad(1\le i\le N_*),\qquad V_i=\sum_{p\in\Pp_i}\frac1p=\log c+O(1/w_i).
\]
Put $Z=\exp(L^{1-\kappa})$, $U=x^{1/5}$, $E=x^{1/100}$ and $Q=x^{9/20}$. All band primes lie below $Z$.

The bands may also start lower, and \S\S\ref{sec:typeI}--\ref{sec:aux} are written for that case. Let $C_\flat\ge1$ be a constant; it is fixed last, see Remark~\ref{rem:order}. A \emph{start} is a real number $w_1$ with $C_\flat\log L\le w_1\le L^\kappa$. It defines bands by the same rule, $w_{i+1}=8cw_i$ with $N_*$ maximal such that $cw_{N_*}\le L^\vartheta$, and we put $\ff=e^{w_1}$, so that $L^{C_\flat}\le\ff\le\exp(L^\kappa)$ and every band prime exceeds $\ff$. The definitions that follow and Lemma~\ref{lem:amp} apply to every start. The \emph{standard} start is $w_1=L^\kappa$, for which $\ff=\exp(L^\kappa)$. It is used in the rest of this section and in all results of \S1; a lower start is used only in \S\ref{sec:low}.

For an integer $n$ let $\omega_i(n)=\#\{p\in\Pp_i:p\mid n\}$, and let $\varpi(n)=\#\{i:\omega_i(n)\ge1\}$ be the number of marked bands. Fix an integer $K_0\ge1$. For a $K_0$-subset $T$ of $\{1,\dots,N_*\}$ let $T^-=\{j\notin T:j<\max T\}$, and define
\[
F_T(n)=\prod_{i\in T}1_{\omega_i(n)\ge1}\prod_{j\in T^-}1_{\omega_j(n)=0}.
\]
Let $A_T$ be the set of products of one prime from each $\Pp_i$, $i\in T$, and let
\[
\rho_T(h)=\prod_{i\in T}\frac1{1+\omega_i(h)}\prod_{j\in T^-}1_{\omega_j(h)=0}.
\]

\begin{lemma}\label{lem:amp}
\textup{(i)} $1_{\varpi(n)\ge K_0}=\sum_{|T|=K_0}F_T(n)$. \textup{(ii)} If no prime of $\bigcup_{i\in T}\Pp_i$ divides $n$ twice, then $F_T(n)=\sum_{a\mid n,\,a\in A_T}\rho_T(n/a)$. \textup{(iii)} For every $n$, $\sum_{a\mid n,\,a\in A_T}|\rho_T(n/a)|\le1$.
\end{lemma}

\begin{proof}
For (i), if $\varpi(n)\ge K_0$, then exactly one $T$ has $F_T(n)=1$, namely the set of the first $K_0$ marked bands. If $\varpi(n)<K_0$, none does. For (ii) and (iii), a divisor $a\in A_T$ has no prime in a band of $T^-$, so $\omega_j(n/a)=\omega_j(n)$ for $j\in T^-$. There are $\prod_{i\in T}\omega_i(n)$ such divisors, and $1+\omega_i(n/a)\ge\omega_i(n)$ with equality when the selected prime divides $n$ once.
\end{proof}

The bilinear forms below are, for $\xi$ on $A_T$ and $\gamma$ on integers with values in $\D$,
\begin{equation}\label{eq:bilinear}
\Fb(N)=\sum_{\substack{ah=N\\a\in A_T}}\xi(a)\gamma(h).
\end{equation}
Let $\fa\ge1$ and $\nu\ne0$ be fixed integers. We take $x$ so large that $L>\fa|\nu|$, so that $\ff>\fa|\nu|$ and no band prime divides $\fa\nu$, for every start. Write $n=s(n)r(n)$, where $s(n)$ is the $Z$-smooth part. We say that $g:\N\to\D$ is \emph{of M\"obius type} if $g(n)=g_0(s(n))\mu(r(n))$ whenever $r(n)$ is squarefree, for some arbitrary $g_0:\N\to\D$. A multiplicative $g$ with $g(p)=-1$ for $p>Z$ is of this type. We shall prove that for every $A>0$ there are $K_0$, $B$ and $C_\flat$, not depending on $\fa,\nu$, with
\begin{equation}\label{eq:cofactorg}
\sum_{x<n\le2x}g(n)\Fb(\fa n+\nu)\ll xL^{-A},\qquad\sum_{x<n\le2x}\bigl(\Lambda(n)-\Lambda_w(n)\bigr)\Fb(\fa n+\nu)\ll xL^{-A},
\end{equation}
uniformly in the start $w_1$, in $T$, in $\xi$ multiplicative on $A_T$, in $\gamma$, in $g$ of M\"obius type and in $L^B\le w\le Z$. Here $K_0$ and $B$ do not depend on $C_\flat$, and for large $x$ the standard start is admissible whatever $C_\flat$ is. Taking $\fa=1$ and $\gamma(h)=\overline{S_h}/|S_h|$, where $S_h$ is the inner sum (and $\gamma(h)=0$ if $S_h=0$), this is Theorem~\ref{thm:cofactor}. The proofs of \eqref{eq:cofactorg} occupy \S\ref{sec:typeI} and \S\ref{sec:engine}. We now deduce the main theorems.

\begin{proof}[Proof of Theorems~\ref{thm:mobius} and \ref{thm:cramer}]
We may take $\eta$ small. Put $\vartheta=\frac12-\frac\eta4$, fix $\kappa<\min(\kappa_0,\eta/4)$, and fix $c$ with
\begin{equation}\label{eq:gamma}
\gamma_0:=(\vartheta-\kappa)\frac{\log c}{\log(8c)}>\frac12-\eta.
\end{equation}
Here $\log c\asymp1/\eta$, and this is harmless since $c$ is a fixed parameter of everything that follows. Take $K_0,B$ from \eqref{eq:cofactorg} with $A=1$; since all exponents of $L$ in \S\ref{sec:typeI} are absolute, $B$ is absolute at $A=1$. It is enough to treat $x<n\le2x$, for $x$ large; for $n\le x^{1/2}$ the bound is trivial, and on retained dyadic blocks $y\ge x^{1/2}/2$ (and after any fixed affine rescaling $y_1=a_1y+b_1$) one has $\log y_1\ge L/3$ for large $x$, so the slack $\kappa<\eta$ gives $(\log y_1)^{1-\kappa}\ge 3^{\kappa-1}L^{1-\kappa}>L^{1-\eta}$ eventually, and likewise $(\log y)^B\le L^B\le w\le e^{L^{1/2}}\le\exp((\log y)^{1-\kappa})$; thus both the large-prime hypothesis on $g$ and the $w$-range survive dyadic subdivision.

Let $T$ be fixed. If no band prime divides $N$ twice, then a divisor $a\in A_T$ of $N$ is coprime to $N/a$, so that $f(N)=f(a)f(N/a)$, and Lemma~\ref{lem:amp}(ii) gives $f(N)F_T(N)=\Fb_T(N)$, where
\[
\Fb_T(N):=\sum_{\substack{ah=N\\a\in A_T}}f(a)f(h)\rho_T(h).
\]
In all other cases, by Lemma~\ref{lem:amp}(iii), $|f(N)F_T(N)-\Fb_T(N)|\le2$.

For Theorem~\ref{thm:mobius} put $e_0=(a_1,a_2)$, $a_i'=a_i/e_0$, $\Delta=a_2'b_1-a_1'b_2\ne0$ and $N_i=a_in+b_i$. Then
\begin{equation}\label{eq:forms}
a_2'N_1-\Delta=a_1'N_2.
\end{equation}
Conversely, if integers $N_1,N_2$ satisfy \eqref{eq:forms} and $N_2=a_2n+b_2$, then $N_1=a_1n+b_1$, because $a_1'a_2=a_1a_2'$. Hence, for $x_1=a_1x+b_1$ and up to $O(1)$ terms,
\[
\sum_{x<n\le2x}g(N_1)f(N_2)F_T(N_2)=\sum_{x_1<N_1\le2x_1}g(N_1)H_T(a_2'N_1-\Delta),
\]
where $H_T(M)=1_{a_1'\mid M}(fF_T)(M/a_1')1_{M/a_1'\equiv b_2\,(a_2)}$.
All parameters are now taken at the scale $x_1$, which changes $L$ by $O(1)$. No band prime divides $a_1'a_2$. So for $N=ah$ with $a\equiv c\pmod{a_2}$, the condition $N\equiv b_2\pmod{a_2}$ is $ch\equiv b_2\pmod{a_2}$. Detecting $a\equiv c$ with the characters $\psi$ modulo $a_2$ and writing $M=a\cdot a_1'h$ expresses $\Fb_T(M/a_1')1_{a_1'\mid M}1_{M/a_1'\equiv b_2\,(a_2)}$ as a linear combination, with total coefficient mass at most $a_2$, of forms \eqref{eq:bilinear} in $M$ with $\xi=f\psi$, which is multiplicative on $A_T$, and $\gamma(h')=1_{a_1'\mid h'}(f\rho_T)(h'/a_1')1_{ch'/a_1'\equiv b_2\,(a_2)}$. The $N_2$ with $p^2\mid N_2$ for a band prime $p>e^{L^\kappa}$ contribute $\ll xe^{-L^\kappa}$ in total. By \eqref{eq:cofactorg} with $\fa=a_2'$ and the shift $-\Delta$,
\[
\sum_{x<n\le2x}g(N_1)f(N_2)F_T(N_2)\ll xL^{-1}.
\]
For Theorem~\ref{thm:cramer} no congruence occurs, and the same steps with $\xi=f$ and $\gamma=f\rho_T$, together with Brun--Titchmarsh for $\Lambda$ and the sieve for $\Lambda_w$ on the $N$ divisible by $p^2$, give
\[
\sum_{x<n\le2x}(\Lambda-\Lambda_w)(n)f(\fa n+\nu)F_T(\fa n+\nu)\ll xL^{-1}.
\]
There are at most $N_*^{K_0}=(\log L)^{O(K_0)}$ subsets $T$, so by Lemma~\ref{lem:amp}(i) only the integers with $\varpi(N)<K_0$ remain, and these are estimated absolutely. If $\varpi(N)<K_0$, then $(N,\Pi)=1$, where $\Pi$ is the product of the primes in the bands outside some $T'$ with $|T'|<K_0$. Here $\sum_{q\mid\Pi}1/(q-1)\ll_c\log L$ and $\prod_{q\mid\Pi}(1-1/q)\asymp_{c,K_0}c^{-N_*}$. For $g$ the fundamental lemma of the sieve gives $\#\{n\le2x:(a_2n+b_2,\Pi)=1\}\ll xc^{-N_*}$. For $\Lambda_w$ the same lemma, applied jointly to the conditions $(n,\prod_{q\le w}q)=1$ and $(\fa n+\nu,\Pi)=1$, gives $\sum_{n\le 2x}\Lambda_w(n)1_{(\fa n+\nu,\Pi)=1}\ll xc^{-N_*}$. For $\Lambda$, for $m=2\lceil C\log L\rceil$ with $C$ large, $1_{(N,\Pi)=1}\le\sum_{d\mid(N,\Pi),\,\omega(d)\le m}\mu(d)$, each such $d$ is coprime to $\fa\nu$ and at most $\exp(O(L^\vartheta\log L))=x^{o(1)}$, and the Bombieri--Vinogradov theorem for $\fa p\equiv-\nu\pmod d$ gives $\sum_{x<p\le2x}(\log p)1_{(\fa p+\nu,\Pi)=1}\ll xc^{-N_*}$. Now $N_*=(\vartheta-\kappa)\log L/\log(8c)+O_c(1)$, so $c^{-N_*}\ll_cL^{-\gamma_0}$. By \eqref{eq:gamma} the factor $(\log L)^{O(K_0)}$ is absorbed. In Theorem~\ref{thm:mobius} the hypothesis on $g$ holds with $1-\kappa$ in place of $1-\eta$, since $\kappa<\eta$; in Theorem~\ref{thm:cramer} the condition $w\le\exp(L^{1/2})$ gives $w\le Z$. Prime powers in $\Lambda$ contribute $O(x^{1/2+o(1)})$.
\end{proof}

\begin{proof}[Proof of Theorem~\ref{thm:chowla}]
Put $\vartheta=\frac12-\frac\eta8$, fix $\kappa<\min(\kappa_0,\eta/8)$, and fix $c$ with $2\gamma_0>1-\frac\eta2$, in the notation of \eqref{eq:gamma}. Take $K_0$ from \eqref{eq:cofactorg} with $A=2$. It is enough to treat $x<n\le2x$, the dyadic transfer of the large-prime threshold holding as above since $\kappa<\eta$. With $N_i=a_in+b_i$, split
\[
1=1_{\varpi(N_2)\ge K_0}+1_{\varpi(N_2)<K_0}1_{\varpi(N_1)\ge K_0}+1_{\varpi(N_2)<K_0}1_{\varpi(N_1)<K_0},
\]
and call the corresponding parts of the sum $S_1,S_2,S_3$. As in the last proof, \eqref{eq:cofactorg} gives $S_1\ll xL^{-1}$.

For $S_2$, the function
\[
1_{\varpi(N)<K_0}=\sum_{|T'|<K_0}\ \prod_{i\in T'}\bigl(1-1_{\omega_i(N)=0}\bigr)\prod_{j\notin T'}1_{\omega_j(N)=0}
\]
is a signed sum of $(\log L)^{O(K_0)}$ indicators $1_{(N,\Pi_W)=1}$, where $\Pi_W$ is the product of the primes in the bands of a set $W$. Each $g_W=f1_{(\cdot,\Pi_W)=1}$ is multiplicative with values in $\D$, and $g_W(p)=f(p)=-1$ for $p>\exp(L^{1-\kappa})$, because all band primes lie below $Z$ and $\kappa<\eta$. Thus in $S_2$ the integer $N_2$ carries the M\"obius-type function $g_W$, and $N_1$ carries $g1_{\varpi\ge K_0}$. Now the argument for $S_1$ applies with the two forms exchanged, uniformly in $W$. So $S_2\ll xL^{-1}$.

Finally, we bound $S_3$ absolutely. If $\varpi(N_1)<K_0$ and $\varpi(N_2)<K_0$, then there are sets $T',T''$ of fewer than $K_0$ bands such that no prime in the bands outside $T'\cup T''$ divides $N_1N_2$. These primes do not divide $a_1a_2(a_1b_2-a_2b_1)$, so $n$ avoids two distinct residue classes modulo each of them. The fundamental lemma gives $\ll x\prod(1-2/q)\ll_{c,K_0}xc^{-2N_*}$ for each $T',T''$. Therefore $S_3\ll xL^{-2\gamma_0}(\log L)^{O(K_0)}\ll xL^{-1+\eta}$. Summing over dyadic intervals finishes the proof.
\end{proof}

\begin{proof}[Proof of Proposition~\ref{prop:sharp}]
Let $\varepsilon_p$, $p\le x/2$, be independent uniform signs. Let $\mathcal Q$ be the set of primes in $(x/2,x+\nu]$. Let $f$ be completely multiplicative with $f(p)=\varepsilon_p$ for $p\le x/2$, $f(q)=\mu(q-\nu)$ or $1$ for $q\in\mathcal Q$ according as $\mu(q-\nu)\ne0$ or not, and $f(p)=1$ otherwise. An integer $N\le x+\nu$ that is not in $\mathcal Q$ has only prime factors at most $x/2$, apart from $O_\nu(1)$ values of $N$. So $\mathbb Ef(N)=0$ unless $N$ is a square or one of these values. Hence
\[
\mathbb E\sum_{n\le x}\mu(n)f(n+\nu)=\sum_{q\in\mathcal Q}\mu^2(q-\nu)+O(x^{1/2})\gg_\nu\frac xL,
\]
by Mirsky's theorem on squarefree shifted primes \cite{Mirsky} (see also \cite[Proposition~6.1]{LWW}), whose local densities are all positive. Some choice of the signs does at least as well as the mean.

Now let $w$ be in the range of Theorem~\ref{thm:cramer}, where we may assume that $B_0\ge1$ (the theorem remains true when $B_0$ is increased), and let $x$ be large in terms of $\nu$. Let $\varepsilon=\varepsilon(\nu)\in(0,1)$ be small, and put $H=\varepsilon L$ and $Q=(x+\nu)/H$, so that $Q^2>x+|\nu|$. For $N\ge1$ with $1\le N-\nu\le x$ put $a(N)=(\log(N-\nu))1_{N-\nu\ \mathrm{prime}}-\Lambda_w(N-\nu)$. Then $|a(N)|\ll L$, and the difference of the two sides of Theorem~\ref{thm:cramer} is $\sum_Na(N)f(N)$. For a prime $q>Q$ put $\Delta_q=\sum_ma(mq)$. Let $f$ be completely multiplicative with $f(p)=1$ for $p\le H$ and for $p>x+\nu$, with $f(p)=\varepsilon_p$ for $H<p\le Q$, where the $\varepsilon_p$ are independent uniform signs, and with $f(q)=1$ if $\Delta_q\ge0$ and $f(q)=-1$ otherwise, for $Q<q\le x+\nu$. The $\Delta_q$ do not depend on the signs $\varepsilon_p$. If $N$ has a prime factor $q>Q$, then $N=mq$ with $m<H$, and so $f(N)=f(q)$. Otherwise $\mathbb Ef(N)=0$ unless $N=b^2s$ with $s$ squarefree and $P^+(s)\le H$, and the number of these $N$ is at most $\sum_s((x+|\nu|)/s)^{1/2}=(x+|\nu|)^{1/2}\prod_{p\le L}(1+p^{-1/2})=x^{1/2+o(1)}$, the sum being over the squarefree $s$ with $P^+(s)\le L$. Hence \[\mathbb E\sum_Na(N)f(N)=\sum_{Q<q\le x+\nu}|\Delta_q|+O(x^{3/5}),\] and it suffices to show that the sum on the right is $\gg_\nu x(\log L)/L$. \par Let $\mathcal A$ be the set of $m\ge1$ with $(m,\nu)=1$ and $m\not\equiv\nu\pmod2$. It is a union of residue classes modulo $2|\nu|$, and it contains $1$ or $2$. Let $M$ be a power of $2$ with $2|\nu|\le M\le H/4$, put $X=(x+\nu)/M$, and in the rest of the proof let $q$ denote a prime in $(X/2,X]$. These intervals are disjoint for different $M$, and they lie above $Q$. The $m$ that occur in $\Delta_q$ are less than $2M$, and they include every $m\le M$. If $m\notin\mathcal A$, then $mq-\nu$ is divisible by a prime $p\mid2\nu$ and is larger than $p$, and $p\le w$; so $a(mq)=0$. Hence $\Delta_q=A_q-B_q$, where $A_q\ge0$ is the sum of $\log(mq-\nu)$ over the $m$ with $mq-\nu\le x$ and $mq-\nu$ prime, and $B_q=\cw\#\{m\in\mathcal A:\ mq-\nu\le x,\ P^-(mq-\nu)>w\}$. Since $|\Delta_q|=B_q$ when $A_q=0$, \[\sum_q|\Delta_q|\ge\sum_qB_q-\sum_{q:\,A_q>0}B_q.\] \par For the first sum fix $m\in\mathcal A$ with $m\le M$, and let $P_m$ be the product of the primes $r\le w$ with $r\nmid2m\nu$. Then $P^-(mq-\nu)>w$ if and only if $(mq-\nu,P_m)=1$, and for $d\mid P_m$ the condition $d\mid mq-\nu$ is one reduced class for $q$ modulo $d$. Let $(\lambda_d^-)$ be the lower-bound sieve of dimension $1$ and level $y=X^{1/3}$ of the fundamental lemma \cite[Lemma~6.3]{IK}, and let $g$ be multiplicative with $g(r)=1/(r-1)$ for $r\mid P_m$ and $g(r)=0$ at the other primes; condition (6.47) there holds with an absolute constant, by Mertens' theorem. The Bombieri--Vinogradov theorem \cite[Theorem~17.1]{IK}, applied at the two heights $X$ and $X/2$ to the moduli $d<y$, gives, after removing prime powers at a cost of $O(yX^{1/2}L^2)$, since $|\lambda_d^-|\le1$, and uniformly in $m$, \[\sum_q(\log q)1_{(mq-\nu,P_m)=1}\ge\sum_{d\mid P_m}\lambda_d^-\sum_{q:\,d\mid mq-\nu}\log q=\frac X2\sum_{d\mid P_m}\lambda_d^-g(d)+O(XL^{-9}),\] and the sum over $d$ on the right is $(1+o(1))\prod_{r\mid P_m}\frac{r-2}{r-1}$, by \cite[(6.48)]{IK} with $z=2w$, since $\log y/\log z\to\infty$. Here $\cw\prod_{r\mid P_m}\frac{r-2}{r-1}\ge2\prod_{r>2}(1-(r-1)^{-2})>0$, $\cw\ll\log w\le L^{1/2}$ and $\log q\le L$, so that $\cw\#\{q:\ P^-(mq-\nu)>w\}\gg X/L$ uniformly in $m$; and $\mathcal A$ has $\gg_\nu M$ elements up to $M$. Hence $\sum_qB_q\gg_\nu MX/L\ge x/(2L)$. \par For the second sum, if $A_q>0$ then $m_1q-\nu$ is prime for some $m_1<2M$. So \[\sum_{q:\,A_q>0}B_q\le\cw\sum_{m_1,m_2<2M}T(m_1,m_2),\] where $T(m_1,m_2)$ is the number of $q$ with $m_1q-\nu$ prime and $P^-(m_2q-\nu)>w$. Fix $m_1$ and $m_2$. If $m_1\ne m_2$ put $K=6m_1m_2|m_1-m_2||\nu|$ and $v=w$; if $m_1=m_2$ put $K=6m_1|\nu|$ and $v=1$. Put $z=X^{1/5}$, and let $r$ denote a prime with $r<z$ and $r\nmid K$. A prime $q$ counted by $T(m_1,m_2)$ is outside the classes $0$ and $\nu\overline{m_1}$ modulo $r$, and outside the class $\nu\overline{m_2}$ if $r\le v$. These are $\rho(r)$ distinct classes, where $\rho(r)=3$ if $r\le v$ and $\rho(r)=2$ otherwise, and $r\ge5$. Extend $\rho$ multiplicatively to the squarefree $d$ composed of such primes. The number of integers in $(X/2,X]$ that lie in an excluded class modulo every prime factor of $d$ is $\rho(d)X/(2d)+O(\rho(d))$. So Selberg's sieve \cite[Theorem~6.4 and (6.80)]{IK} of level $z^2$, with density $\rho(r)/r$ at $r$ as in the paragraph after (6.80) there, gives \[T(m_1,m_2)\le\frac X{2G}+O\Bigl(\sum_{d<z^2}9^{\omega(d)}\Bigr),\qquad G=\sum_{d<z}h(d),\] where $h$ is multiplicative and supported on these $d$, with $h(r)=\rho(r)/(r-\rho(r))$. The error term is $\ll z^2(\log z)^8\ll X^{1/2}$. \par We bound $G$ from below, uniformly in $m_1$ and $m_2$. Let $a\le v$ and $b_1,b_2\le z^{1/3}$ be coprime to $K$. Then $n=ab_1b_2<z$, since $w<z^{1/3}$. Write $n=us$ with $u$ squarefree, $s$ squarefull and $(u,s)=1$. The number of triples $(a,b_1,b_2)$ with product $n$ is at most $\rho(u)\tau_3(s)$, because a prime factor of $u$ larger than $v$ does not divide $a$. Now $h(u)\ge\rho(u)/u$, and the sum of $\tau_3(s)/s$ over the squarefull $s$ converges. So \[\Bigl(\sum_{a\le v,\ (a,K)=1}\frac1a\Bigr)\Bigl(\sum_{b\le z^{1/3},\ (b,K)=1}\frac1b\Bigr)^2\le\sum_{us<z}\frac{\rho(u)\tau_3(s)}{us}\ll G,\] the sum in the middle being over these pairs $(u,s)$, with an absolute implied constant. For $t\ge1$ we have $\sum_{n\le t,\,(n,K)=1}1/n\ge(\varphi(K)/K)\sum_{n\le t}1/n$, because every $n\le t$ is $kb$ with $b\le t$ coprime to $K$ and $k$ composed of primes dividing $K$, and the sum of $1/k$ over all such $k$ is $K/\varphi(K)$. Therefore $G\gg(\varphi(K)/K)^3(\log2v)L^2$, and \[T(m_1,m_2)\ll\frac{F(K)X}{L^2\log2v}+X^{1/2},\qquad F(n)=\Bigl(\frac n{\varphi(n)}\Bigr)^3.\] \par Now $F(K)\le F(6|\nu|)F(m_1)F(m_2)F(|m_1-m_2|)$ if $m_1\ne m_2$, and $F(K)\le F(6|\nu|)F(m_1)$ if $m_1=m_2$. Also $\sum_{n\le t}F(n)^3\ll t$, because $F^3=1*g_0$ with $g_0\ge0$ multiplicative, supported on the squarefree integers, and $g_0(p)\ll1/p$. So $\sum_{m<2M}F(m)\ll M$, and H\"older's inequality with three exponents $3$ gives $\sum_{m_1\ne m_2}F(m_1)F(m_2)F(|m_1-m_2|)\ll M^2$, the sums being over $m_1,m_2<2M$. Since $\cw\ll\log w$, the diagonal terms have $v=1$, and the others have $v=w$, \[\sum_{q:\,A_q>0}B_q\ll_\nu\frac{MX\log w}{L^2}+\frac{M^2X}{L^2}+M^2X^{1/2}\log w\ll_\nu\frac x{L^{3/2}}+\frac{Mx}{L^2}\le\frac x{L^{3/2}}+\frac{\varepsilon x}L,\] with implied constants that do not depend on $\varepsilon$. If $\varepsilon$ is small enough in terms of $\nu$, then $\sum_q|\Delta_q|\gg_\nu x/L$ for each $M$, and there are $\gg_\nu\log L$ values of $M$.
\end{proof}

\begin{proof}[Proof of Corollary~\ref{cor:two}]
Apply Theorem~\ref{thm:chowla} with $g=f=\lambda$ and with $g=f=\mu$. For the sign patterns of $\lambda$, write $1_{\lambda(n)=\varepsilon}=\frac12(1+\varepsilon\lambda(n))$ and use $\sum_{n\le x}\lambda(n)\ll xL^{-1}$. For those of $\mu$, write $1_{\mu(n)=\varepsilon}=\frac12(\mu^2(n)+\varepsilon\mu(n))$. On expanding, it remains to bound $\sum_n\mu(n)\mu^2(n+\nu)$ and $\sum_n\mu^2(n)\mu(n+\nu)$. Write $\mu^2(m)=\sum_{d^2\mid m}\mu(d)$; the terms with $d>L$ are trivially $\ll xL^{-1}$. For $d\le L$ we need $\sum_{n\le x,\,n\equiv c\,(q)}\mu(n)\ll xL^{-2}$ with $q=d^2$, also for nonunit $c$. Put $t=(c,q)$. If $t$ is not squarefree every term vanishes. Otherwise write $n=tn'$. Then $n'$ lies in a reduced class modulo $q/t$, which has the same prime factors as $q$, so that $\mu(n)=\mu(t)\mu(n')$ and the Siegel--Walfisz theorem for $\mu$ applies.
\end{proof}

We now allow unbounded functions. First, the coefficients in \eqref{eq:cofactorg} may be of divisor size.

\begin{lemma}\label{lem:trunc}
Fix an integer $C\ge1$. For every $A>0$ there are $K_0$, $B$ and $C_\flat$ such that \eqref{eq:cofactorg} holds, with the same uniformity, for all $\xi$ with $|\xi(p)|\le C$ and $\xi(a)=\prod_{p\mid a}\xi(p)$ on $A_T$, and all $\gamma$ with $|\gamma|\le d_C$.
\end{lemma}

\begin{proof}
Let $M=A+C^2+1$ and $V=L^M$, and write $\gamma=\gamma_1+\gamma_2$ with $\gamma_1=\gamma1_{|\gamma|\le V}$. Then $\xi(p)/C$ and $\gamma_1/V$ take values in $\D$. Apply \eqref{eq:cofactorg} to them at accuracy $A+M$, with the corresponding $K_0$, $B$ and $C_\flat$, and multiply by $C^{K_0}V$. This treats $\gamma_1$. For $\gamma_2$, the weights on $n$ are $O(L)$, since $\Lambda_w\le\cw\ll\log w$, and $|\gamma_2|\le d_C^2/V$. So its contribution is
\[
\ll LC^{K_0}\sum_{a\in A_T}\ \sum_{h\le3\fa x/a}\frac{d_C(h)^2}V\ll_{K_0}xL^{C^2-M}\sum_{a\in A_T}\frac1a\ll_{K_0}xL^{-A},
\]
because $\sum_{a\in A_T}1/a=\prod_{i\in T}V_i\ll_{K_0}1$.
\end{proof}

The upper bounds come from the following theorem of Pollack \cite[Theorem~1.1]{Pollack}. Let $F\ge0$ be multiplicative with $F(q^j)\le A_1^j$ on prime powers and $F(n)\le A_2(\varepsilon)n^\varepsilon$ for every $\varepsilon>0$. Let $0<\beta<1/2$ and $v\ge0$, and for each prime $q\le X$ let $E_q$ be a union of $\nu(q)\le v$ nonzero residue classes modulo $q$. Then for large $X$ and $X^\beta<y\le X$,
\begin{equation}\label{eq:pollack}
\sum_{\substack{X-y<N\le X\\N\bmod q\notin E_q\ (q\le X)}}F(N)\ll\frac y{\log X}\exp\Bigl(\sum_{q\le X}\frac{F(q)-\nu(q)}q\Bigr),
\end{equation}
where the implied constant and the threshold for $X$ depend only on $\beta,v,A_1,A_2$.

\begin{lemma}\label{lem:brun}
Let $F$ be as in \eqref{eq:pollack}, and let $\fa\ge1$ and $\nu$ be fixed integers. For $x$ large and $3\le w\le x$,
\[
\sum_{x<n\le2x}F(\fa n+\nu)\ll\frac xL\exp\Bigl(\sum_{q\le x}\frac{F(q)}q\Bigr),
\]
and if $\nu\ne0$, the same bound holds with the weight $\Lambda(n)$ or $\Lambda_w(n)$ inserted. The implied constants depend only on $A_1,A_2,\fa,\nu$.
\end{lemma}

\begin{proof}
Take $X=2\fa x+\nu$ and $y=\fa x$ in \eqref{eq:pollack}. The first bound is the case $E_q=\varnothing$. If $n>x$ is prime then $\fa n+\nu\not\equiv\nu\pmod q$ for $q\le x$ with $q\nmid\fa\nu$, and $\nu$ is a nonzero class modulo such $q$. So with these $E_q$ the exponent gains $-\log L+O(1)$, which pays for the weight $\log n\ll L$. Prime powers contribute $\ll x^{1/2+o(1)}$. If $(n,\prod_{q\le w}q)=1$, the same holds for $q\le w$, and the gain $-\log\log w+O(1)$ pays for $\cw\ll\log w$.
\end{proof}

\begin{proof}[Proof of Theorem~\ref{thm:weighted}]
We follow the proof of Theorems~\ref{thm:mobius} and \ref{thm:cramer}, now with $\vartheta=\frac12-\frac\eta{16C}$, with $\kappa<\min(\kappa_0,\eta/(16C))$, and with $c$ so large that $\gamma_0>\frac12-\frac\eta{4C}$ and $E_0<\frac\eta8\log(8c)$, and with Lemma~\ref{lem:trunc} at $A=1$ in place of \eqref{eq:cofactorg}. It applies, since $\xi=f\psi$ has $|\xi(p)|\le C$, and $\gamma(h)$ is bounded by $d_C(h)$ because $d_C(m)\le d_C(mn)$. So the integers with $\varpi\ge K_0$ contribute $\ll xL^{-1}(\log L)^{O(K_0)}$. Three things change. If a band prime divides $N$ twice, then $|f(N)F_T(N)-\Fb_T(N)|\le(1+C^{K_0})d_C(N)$ by Lemma~\ref{lem:amp}(iii), since $|f(a)|\le C^{K_0}$ for $a\in A_T$ and $d_C(N/a)\le d_C(N)$, and by Cauchy's inequality and $\sum_{N\ll x}d_C(N)^2\ll xL^{C^2-1}$ these $N$ contribute $\ll xe^{-L^\kappa/3}$, even with a weight of size $O(L)$. The range $n\le x^{1/2}$ and the prime powers contribute $x^{1/2+o(1)}$, and the $O(1)$ terms omitted after \eqref{eq:forms} are each $\ll x^{o(1)}$, since $F_T\le1$ and $d_C(N)\ll N^{o(1)}$. Finally, on the $N$ with $\varpi(N)<K_0$ we have $|f(N)|\le F(N)1_{(N,\Pi)=1}$ for one of the $(\log L)^{O(K_0)}$ products $\Pi$. For each $\Pi$ apply Lemma~\ref{lem:brun} to the function $F1_{(\cdot,\Pi)=1}$, whose growth constants depend only on $C$. This gives
\begin{equation}\label{eq:unmarked}
\ll\frac xL\exp\Bigl(\sum_{q\le x}\frac{F(q)}q-\sum_{q\mid\Pi}\frac{F(q)}q\Bigr),
\end{equation}
with or without the weights $\Lambda$ and $\Lambda_w$. Each band is an interval $(y,y^c]$, and at least $N_*-K_0$ and at most $N_*$ bands divide $\Pi$. So by \eqref{eq:density}, $\sum_{q\mid\Pi}F(q)/q\ge\delta(N_*-K_0)\log c-E_0N_*$. Since $c^{-N_*}\ll L^{-\gamma_0}$ and $N_*\le(\vartheta-\kappa)\log L/\log(8c)+O(1)$, the choice of the parameters gives $\exp(-\sum_{q\mid\Pi}F(q)/q)\ll L^{-\delta\gamma_0+\eta/16}\ll L^{-\delta/2+5\eta/16}$, and the number of products $\Pi$ is absorbed. By \eqref{eq:density} with $y=2$ and $y'=x$, the bound claimed in the theorem is $\gg xL^{-1+\delta/2+\eta}$, so it also covers the contribution of the integers with $\varpi\ge K_0$.
\end{proof}

\begin{proof}[Proof of Theorem~\ref{thm:divisor}]
Take $F=d_C$ and $\delta=C$ in Theorem~\ref{thm:weighted}. Then \eqref{eq:density} holds by Mertens' theorem, with $E_0$ depending on $C$, and $\exp(\sum_{q\le x}C/q)\ll L^C$.
\end{proof}

The model for $d_k$ can be evaluated directly, because $d_k$ has a positive exponent of distribution for trivial reasons.

\begin{lemma}\label{lem:dkmodel}
Fix integers $k\ge1$ and $h\ne0$. For $w\ge2$ and $|h|<w\le\exp(L^{1/2})$,
\[
\sum_{n\le x}\Lambda_w(n)d_k(n+h)=xQ_{k,h}(L)+O_{k,h}\Bigl(\frac{xL^{k-1}(\log w)^{k-1}}w+x\exp\Bigl(-\frac L{9k\log w}\Bigr)\Bigr).
\]
\end{lemma}

\begin{proof}
Let $r=\mathrm{rad}(h)$ and $P=\prod_{q\le w,\,q\nmid h}q$. All primes of $h$ are below $w$, and $q\mid h$ divides $n$ exactly when it divides $n+h$. Thus with $N=n+h$ and with $I$ the set of integers in $(\max(0,h),x+h]$, the sum is
\[
\cw\sum_{N\in I,\,(N,r)=1}d_k(N)\sum_{e\mid P,\ e\mid N-h}\mu(e).
\]
Let $D_0=x^{1/(4k)}$ and $\delta=1/\log w$. By Cauchy's inequality and $\sum_{n\le x}(\sum_{e\mid n,\,e\mid P,\,e>D_0}1)^2\le xD_0^{-\delta}\sum_{e,e'\mid P}e^\delta/[e,e']\ll x(\log w)^7D_0^{-\delta}$, the terms with $e>D_0$ contribute $\ll x\exp(-L/(9k\log w))$. For $e\le D_0$ we have $(e,hr)=1$, so that $N\equiv h\pmod e$ can be expanded in characters modulo $e$. If $\chi$ is nonprincipal, then $\chi1_{(\cdot,r)=1}$ is a nonprincipal character of modulus $er$. Summing it first over the largest of the $k$ variables of $d_k$, the other $k-1$ having product at most $(2x)^{1-1/k}$, gives $\sum_{N\in I,(N,r)=1}\chi(N)d_k(N)\ll_ke|h|x^{1-1/k}L^k$. These terms total $\ll x^{1-1/(3k)}$.\par The principal characters give $\cw\sum_{e\le D_0}\frac{\mu(e)}{\varphi(e)}\sum_{N\in I,\,(N,re)=1}d_k(N)$, and extending to all $e\mid P$ costs the same as before, by Rankin's trick. Summing over $e$ first, the sum becomes $\sum_{N\in I}d_k(N)v(N)$ with
\[
v(N)=\cw1_{(N,r)=1}\prod_{q\mid P,\,q\nmid N}\Bigl(1-\frac1{q-1}\Bigr).
\]
Comparing Euler factors, $d_kv=d_k*u$, where $\sum_mu(m)m^{-s}=A^{(w)}(s)$ is the product defining $A_{k,h}$ restricted to $q\le w$. At $q\nmid h$ its factor is a polynomial in $q^{-s}$ with constant term in $[0,1)$ and with coefficient at most $\binom kj q/(q-1)^2$ at $q^{-js}$. So $\sum_m|u(m)|m^{-\sigma}\ll_{k,h,\sigma}1$ for each $\sigma>0$, uniformly in $w$. Since $\sum_{m\le Y}d_k(m)=YP_k(\log Y)+O_k(Y^{1-1/(2k)})$ for $Y\ge1$, where $YP_k(\log Y)=\operatorname{Res}_{s=1}Y^s\zeta(s)^k/s$, we get $\sum_{N\le X}d_kv(N)=\operatorname{Res}_{s=1}\frac{X^s}s\zeta(s)^kA^{(w)}(s)+O(X^{1-1/(2k)})$. Moving $X$ from $x+h$ to $x$ and removing $N\le\max(0,h)$ costs $O_{k,h}(L^k)$. Finally we may take $w$ large in terms of $k$, the first error term of the lemma being trivial otherwise. Then $A^{(w)}=A_{k,h}H_w$, where $H_w=\prod_{q>w}(\text{factor at }q)^{-1}$ satisfies $H_w-1\ll_k1/w$ on the disc $|s-1|\le1/\log w$, so that by Cauchy's inequalities the Taylor coefficients at $s=1$ of $A^{(w)}-A_{k,h}$ through order $k-1$ are $\ll(\log w)^{k-1}/w$.
\end{proof}

\begin{proof}[Proof of Corollary~\ref{cor:titchmarsh}]
We may assume $\eta<1/2$. Apply Theorem~\ref{thm:divisor} with $C=k$ and $\eta/k$ for $\eta$, $\fa=1$, $\nu=h$ and $w=L^{\max(B_0(k),k+1)}$, and then Lemma~\ref{lem:dkmodel}. The first error term there is $\ll xL^{-1}$ and the second is $\ll xL^{-1}$.
\end{proof}

To evaluate the model we need the small-conductor form of its Type I expansion. Fix $\nu\ne0$, take $\fa=1$, let $\fr=\mathrm{rad}(2\nu)$, and put
\[
v_w(N)=\cw\prod_{\substack{p\le w\\p\nmid\fr N}}\Bigl(1-\frac1{p-1}\Bigr),\qquad\cw=\prod_{q\le w}\frac q{q-1}.
\]
For $\nu=2$ and $N$ odd this is $\Pi(w)\prod_{p\mid N,\,2<p\le w}\frac{p-1}{p-2}$, where $\Pi(w)=2\prod_{2<p\le w}(1-(p-1)^{-2})$, because $\frac p{p-1}\cdot\frac{p-2}{p-1}=1-(p-1)^{-2}$.

\begin{lemma}\label{lem:model}
Let $f$ be $z^\Omega$ with $|z|=1$, or $\mu$, or $\mu1_{P^-(\cdot)>Z_0}$ with $\log Z_0\le L^{1/2-2\eta}$, or the indicator $b$ of the sums of two squares. Let $w,\eta$ be as in Theorem~\ref{thm:cramer}. Then
\[
\sum_{n\le x}\Lambda_w(n)f(n+\nu)=\sum_{\substack{N\le x+\nu\\(N-\nu,\fr)=1}}f(N)v_w(N)+O_{\eta,\nu}(xL^{-1/2+\eta}).
\]
Moreover, let $c,\vartheta,\kappa$ be as in \S\ref{sec:amp}, let $K_0\ge1$ and $A>0$. There is $B_1$, not depending on $K_0$, such that for $L^{B_1}\le w\le\exp(L^{1/2})$,
\begin{equation}\label{eq:markedmodel}
\sum_{x<n\le2x}\Lambda_w(n)f(n+\nu)1_{\varpi(n+\nu)\ge K_0}=\sum_{\substack{x+\nu<N\le2x+\nu\\(N-\nu,\fr)=1}}f(N)v_w(N)1_{\varpi(N)\ge K_0}+O(xL^{-A}).
\end{equation}
For $f=b$ the error term in the first statement can be replaced by $O_{\eta,\nu}(xL^{-3/4+\eta})$.
\end{lemma}

\begin{proof}
We first prove \eqref{eq:markedmodel}. Let $\Fb_T$ be as in the last proofs. By Lemma~\ref{lem:amp}(i), and since $f(N)F_T(N)=\Fb_T(N)$ unless $N$ is one of the $\ll xe^{-L^\kappa}$ integers divisible by the square of a band prime, the left side of \eqref{eq:markedmodel} is $\sum_T\sum_n\Lambda_w(n)\Fb_T(n+\nu)+O(xe^{-L^\kappa/2})$. By \eqref{eq:Vcr} and Lemma~\ref{lem:typeI} with $R_0=L^{B_1/2}$, for $B_1$ large in terms of $A$, the sum for $T$ is
\[
\sum_{r\le R_0}\ \sideset{}{^*}\sum_{\psi\bmod r}\bar\psi(\nu)\sum_N\Fb_T(N)1_{(N-\nu,\fr)=1}\psi(N)V_r^{\mathrm{mod}}(N)+O(xL^{-A-1}).
\]
Since $w\ge R_0^2$, each $V^{\mathrm{mod}}_r$ is, up to a negligible error, a constant $\ll L^{o(1)}/\varphi(r)$ times a nonnegative multiplicative function of $N$ with bounded values on average, it vanishes unless $(r,\fr)=1$, and $V_1^{\mathrm{mod}}=v_w$ up to the same error. Off a negligible set of $N$ one has $\Fb_T=fF_T$.

Terms with $r=1$, summed over $T$, give the main term of \eqref{eq:markedmodel}.

For $1<r\le R_0$ expand $F_T$ into $2^{K_0}$ products of indicators $1_{(N,\Pi)=1}$. Write $N=tN'$ with $t\mid\fr^\infty$ and $(N',\fr)=1$; the terms with $t>L^{C}$ are negligible for large $C$. For fixed $t$ the condition $(N-\nu,\fr)=1$ depends only on $N'$ modulo $\fr$, and we expand it in characters $\chi$ modulo $\fr$. Then the summand in $N'$ is multiplicative with Dirichlet series $L(s,\psi\chi)^{z}$, or $L(s,\psi\chi)^{-1}$, times Euler factors at primes at most $w$, at band primes, and, for the third function, at primes at most $Z_0$, and, for $z^\Omega$, times $\prod_p(1-\psi\chi(p)p^{-s})^z(1-z\psi\chi(p)p^{-s})^{-1}$, which is bounded and holomorphic in $\Re s\ge3/4$, uniformly in $|z|=1$. The character $\psi\chi$ is nonprincipal since $r>1$ and $(r,\fr)=1$.\par For $f=b$ the Dirichlet series is instead $L(s,\psi\chi)^{1/2}L(s,\psi\chi\chi_4)^{1/2}$ times the same Euler factors and the factor $\prod_{p\equiv3\,(4)}(1-(\psi\chi)^2(p)p^{-2s})^{-1/2}$, which is bounded and holomorphic in $\Re s\ge3/4$. Here $\chi_4$ is the nonprincipal character modulo $4$, and both characters are nonprincipal, since $r>1$ is coprime to $2\fr$. In what follows $\psi\chi$ stands for either character.\par For conductors at most $4\fr R_0\ll L^{B_1}$, Siegel's theorem and the classical zero-free region show that $L(s,\psi\chi)\ne0$ in $\Re s\ge1-c/\sqrt L$, $|\Im s|\le\exp(\sqrt L)$, with $c$ depending on $B_1$ and ineffective. There $p^{1-\Re s}\ll1$ for all primes $p\le\exp(L^{1/2})$, which covers band primes, primes up to $w$, and primes up to $Z_0$, so that the extra Euler factors are $\ll L^{O(1)}$. Perron's formula in the Selberg--Delange form gives $\ll x\exp(-c'\sqrt L)$ for each $\psi$ and each product. The number of products, $T$, $t$ and characters is polynomial in $L$, and this proves \eqref{eq:markedmodel}.

For the first statement, take the parameters of the proof of Theorem~\ref{thm:cramer}, with $A=1$ and $B_0\ge B_1$, and work on dyadic intervals. It remains to drop the condition $\varpi\ge K_0$ on each side. On the left this costs $\sum_n\Lambda_w(n)1_{\varpi(n+\nu)<K_0}\ll xL^{-1/2+\eta}$, as in that proof, and on the right $\sum_Nv_w(N)1_{\varpi(N)<K_0}\ll xL^{-\gamma_0+o(1)}$, by the upper bound for nonnegative multiplicative functions.

Let $f=b$. Then $b(q)=1$ for the primes $q=2$ and $q\equiv1\pmod4$, and $b(q)=0$ for the others. By the prime number theorem for the progression $1$ modulo $4$, $\sum_{q\le x}b(q)/q=\frac12\log L+O(1)$ and $\sum_{q\in\Pp_i}b(q)/q=\frac12\log c+O(1/w_i)$. So \eqref{eq:unmarked} with $F=b$ bounds the cost on the left by $xL^{-1/2-\gamma_0/2+o(1)}$. On the right, $v_w(N)\ll_\nu h(N):=\prod_{p\mid N,\,p>2}\frac{p-1}{p-2}$, and \eqref{eq:pollack} with $E_q=\varnothing$ applies to the multiplicative function $bh1_{(\cdot,\Pi)=1}$, which is at most $2^j$ at $q^j$ and equals $b(q)+O(1/q)$ at primes $q\nmid\Pi$. This gives the same bound, and $\frac12+\frac{\gamma_0}2>\frac34-\frac\eta2$.
\end{proof}

\begin{proof}[Proof of Corollary~\ref{cor:squares}]
By Mertens' theorem for the progression $1$ modulo $4$, the function $F=b$ satisfies \eqref{eq:density} with $\delta=1/2$ and an absolute $E_0$. Take $w=L^{B'}$ with $B'\ge1$ at least the $B_0$ of Theorem~\ref{thm:weighted} for $C=1$ and that of Lemma~\ref{lem:model}. Theorem~\ref{thm:weighted} with $\fa=1$ and Lemma~\ref{lem:model} give
\begin{equation}\label{eq:squaresmodel}
\sum_{p\le x}(\log p)\,b(p+\nu)=\sum_{\substack{N\le x+\nu\\(N-\nu,\fr)=1}}b(N)v_w(N)+O\bigl(xL^{-3/4+\eta}\bigr).
\end{equation}
On the integers $N$ counted here, and for $x$ so large that $w$ exceeds every prime factor of $\fr$, $v_w(N)=\kappa_wh_w(N)$, where
\[
\kappa_w=\prod_{p\mid\fr}\frac p{p-1}\prod_{\substack{p\le w\\p\nmid\fr}}\Bigl(1-\frac1{(p-1)^2}\Bigr),
\]
and $h_w$ is multiplicative with $h_w(p^j)=(p-1)/(p-2)$ for $p\le w$, $p\nmid\fr$, and $h_w(p^j)=1$ for all other primes. The condition $(N-\nu,\fr)=1$ says that no odd prime of $\nu$ divides $N$, and that $N$ is odd if $\nu$ is even, and even if $\nu$ is odd. Let $\mathcal B(s)=\sum_Nb(N)N^{-s}=(1-2^{-s})^{-1}\prod_{p\equiv1\,(4)}(1-p^{-s})^{-1}\prod_{p\equiv3\,(4)}(1-p^{-2s})^{-1}$. Comparing Euler factors, for $\Re s>1$,
\[
\sum_{\substack{N\ge1\\(N-\nu,\fr)=1}}\frac{b(N)h_w(N)}{N^s}=\mathcal B(s)U_w(s),\qquad U_w(s)=\varepsilon_2(s)\prod_{2<p\mid\nu}\bigl(1-p^{-e_ps}\bigr)\prod_{\substack{p\le w\\p\nmid\fr}}\Bigl(1+\frac{p^{-e_ps}}{p-2}\Bigr),
\]
where $e_p=1$ if $p\equiv1\pmod4$ and $e_p=2$ if $p\equiv3\pmod4$, and where $\varepsilon_2(s)=1-2^{-s}$ if $\nu$ is even and $\varepsilon_2(s)=2^{-s}$ if $\nu$ is odd. Write $U_w(s)=\sum_mu_w(m)m^{-s}$. Then $\sum_m|u_w(m)|m^{-1/2}\ll_\nu1$ uniformly in $w$, and the left side has the coefficients $b*u_w$. Landau's theorem with an error term, which follows from the Selberg--Delange method \cite[Chapter~II.5]{Ten}, is $\sum_{N\le Y}b(N)=KY(\log Y)^{-1/2}(1+O(1/\log Y))$ for $Y\ge2$, with $K=2^{-1/2}\prod_{q\equiv3\,(4)}(1-q^{-2})^{-1/2}$. For $m\le X^{1/2}$ we have $(\log(X/m))^{-1/2}=(\log X)^{-1/2}(1+O(\log m/\log X))$, and the $m>X^{1/2}$ contribute $\ll X\sum_{m>X^{1/2}}|u_w(m)|/m\ll X^{3/4}$. Hence
\[
\sum_{N\le X}(b*u_w)(N)=\sum_mu_w(m)\sum_{N\le X/m}b(N)=KU_w(1)\frac X{(\log X)^{1/2}}\Bigl(1+O_\nu\Bigl(\frac1{\log X}\Bigr)\Bigr).
\]
At $p=2$ the factors of $\kappa_w$ and $U_w(1)$ multiply to $2\cdot\frac12=1$. At an odd $p\mid\nu$ they multiply to $1$ if $p\equiv1\pmod4$ and to $\frac p{p-1}(1-p^{-2})=1+\frac1p$ if $p\equiv3\pmod4$. At $p\le w$ with $p\nmid\fr$ they multiply to $\frac{p(p-2)}{(p-1)^2}\bigl(1+\frac1{p(p-2)}\bigr)=1$ if $p\equiv1\pmod4$, and to
\[
\frac{p(p-2)}{(p-1)^2}\Bigl(1+\frac1{p^2(p-2)}\Bigr)=\frac{p^3-2p^2+1}{p(p-1)^2}=1-\frac1{p(p-1)}
\]
if $p\equiv3\pmod4$. So $K\kappa_wU_w(1)=C_\nu(1+O(1/w))$, and by \eqref{eq:squaresmodel}, since $w\ge L$,
\[
\sum_{p\le x}(\log p)\,b(p+\nu)=C_\nu\frac x{L^{1/2}}\bigl(1+O(L^{-1/4+\eta})\bigr).
\]
Partial summation finishes the proof.
\end{proof}

The second part of Corollary~\ref{cor:additive} uses two more lemmas. Let $v_w$ denote the function above with $\nu=2$.

\begin{lemma}\label{lem:romega}
Let $0<r\le3/2$ and $3\le w\le X$, let $\Pi$ be a squarefree product of odd primes at most $X$, let $V=\sum_{q\mid\Pi}1/q$ and $\mathcal L=\log X$. For $X$ large, uniformly in $r,w,\Pi$,
\[
\sum_{X<n\le2X}\Lambda(n)r^{\Omega(n+2)}1_{(n+2,\Pi)=1}+\sum_{\substack{X<N\le3X\\N\ \mathrm{odd},\ (N,\Pi)=1}}v_w(N)r^{\Omega(N)}\ll X\mathcal L^{r-1}e^{-rV}.
\]
\end{lemma}

\begin{proof}
The right side is $\gg X/\mathcal L$, since $V\le\log\mathcal L+O(1)$. We have $r^{\Omega(N)}\ll N^{3/5}$ for all $N$, and $r^{\Omega(N)}\ll N^{2/5}$ for odd $N$. So the prime powers $n$ with exponent at least $2$ contribute a negligible amount, the even ones being $O(\mathcal L)$ in number, and we may take $n$ prime and $N$ odd. Write $N=dm$ uniquely, with $d$ squarefull, $m$ squarefree and $(d,m)=1$, and let $h_\infty$ be multiplicative with $h_\infty(q^j)=(q-1)/(q-2)$ for odd $q$. Since $(3/2)3^{-19/20}<1$, the sum $S=\sum(3/2)^{\Omega(d)}h_\infty(d)\prod_{q\mid d}(1+2/q)\,d^{-19/20}$ over odd squarefull $d$ converges. Let $D=\mathcal L^{80}$. As $r^{\omega(m)}h_\infty(m)\le d_3(m)$ and $\Lambda\ll\mathcal L$, the terms with $d>D$ contribute $\ll X\mathcal L^3D^{-1/20}S\ll X/\mathcal L$. Fix $d\le D$. In the first sum apply \eqref{eq:pollack} in the variable $m$, with $F(m)=\mu^2(m)r^{\omega(m)}1_{(m,2d\Pi)=1}$. If $n=dm-2>X$ is prime and $q\le X$ does not divide $2d$, then $m$ avoids the nonzero class $2d^{-1}$ modulo $q$. The endpoint in \eqref{eq:pollack} is now $\asymp X/d$, and since $d\le D$ the primes between it and $X$ have harmonic sum $o(1)$. The result is $\ll(X/(d\mathcal L))\mathcal L^{r-1}e^{-rV}\prod_{q\mid d}(1+2/q)$. In the second sum use $v_w\le2h_w$ on odd integers, and \eqref{eq:pollack} with $F(m)=\mu^2(m)h_w(m)r^{\omega(m)}1_{(m,2d\Pi)=1}$ and $E_q=\varnothing$. Here $F\le d_3$ and $\sum_q(F(q)-r)/q\ll1$ on the primes not dividing $2d\Pi$, uniformly in $w$. Summing over $d\le D$, with the weight $\Lambda\ll\mathcal L$ in the first sum, gives the claim.
\end{proof}

\begin{lemma}\label{lem:coeff}
Let $0<R<R_1$, $\sigma_0<1$ and $M\ge1$. Let $\mathcal A$ be a family of functions $a:\N\to\mathbb C$ such that for $a\in\mathcal A$ and $|z|<R_1$,
\[
\sum_{n\ge1}\frac{a(n)z^{\Omega(n)}}{n^s}=\zeta(s)^zF_a(s,z)\qquad(\Re s>1),
\]
with $F_a(s,z)=\sum_mb_{a,z}(m)m^{-s}$, $\sum_m|b_{a,z}(m)|m^{-\sigma_0}\le M$, and $z\mapsto F_a(1,z)$ analytic. Put $y=\log\log X$, $\alpha=(k-1)/y$ and $G_a(z)=F_a(1,z)/\Gamma(1+z)$. Then, uniformly in $a\in\mathcal A$ and $2\le k\le Ry$,
\[
\sum_{\substack{n\le X\\\Omega(n)=k}}a(n)=\frac X{\log X}\frac{y^{k-1}}{(k-1)!}\Bigl(G_a(\alpha)+O\Bigl(\frac k{y^2}\Bigr)\Bigr),
\]
with an implied constant depending only on $R,R_1,\sigma_0,M$.
\end{lemma}

\begin{proof}
The hypothesis of \cite[Theorem~7.18]{MV} is that $\sum_m|b_{a,z}(m)|(\log m)^{2R+1}/m$ is uniformly bounded for $|z|\le R$, and here it is $\ll_{R,\sigma_0}M$. The proof of that theorem uses nothing else about $b_{a,z}$ except this bound and \cite[Theorem~7.17]{MV}, which is uniform for $|z|\le R$. So, uniformly in $a$ and $|z|\le R$,
\[
\sum_{n\le X}a(n)z^{\Omega(n)}=\frac{F_a(1,z)}{\Gamma(z)}X(\log X)^{z-1}+O\bigl(X(\log X)^{\Re z-2}\bigr).
\]
Now extract the coefficient of $z^k$ on the circle $|z|=\alpha$, as in the proof of \cite[Theorem~7.19]{MV}. The error term contributes $\ll Xy^{k-3}/((k-1)!\log X)$. The evaluation of the main term uses only that $G_a$ is analytic with $G_a''\ll1$ on $|z|\le R$, and this holds uniformly by Cauchy's inequalities, since $|F_a(1,z)|\le M$ on a slightly larger disc. The hypothesis $R<2$ in \cite[Theorem~7.19]{MV} is used only to make the $F$ of its (7.60) satisfy the hypothesis of \cite[Theorem~7.18]{MV}, and the lower bound for $G$ there is used only to pass to a relative error, which we do not do.
\end{proof}

\begin{proof}[Proof of Corollaries~\ref{cor:parity} and \ref{cor:additive}]
For $\mu$ and $\lambda=(-1)^\Omega$ expand $1_{(N-\nu,\fr)=1}$ as in the last proof. The Selberg--Delange method gives $\sum f(N)v_w(N)1_{(N-\nu,\fr)=1}\ll x\exp(-c\sqrt L)$, since $L(s,\chi)^{-1}$ appears, also for principal $\chi$, and the Euler factors of $v_w$, and for $\lambda$ the factor $\prod_p(1-\chi(p)^2p^{-2s})^{-1}$, are bounded in the same region. The same applies to $\mu1_{P^-(\cdot)>Z_0}$, where the factor $\prod_{p\le Z_0}(1-p^{-s})^{-1}$ is $\ll\log Z_0$ in the region. Theorem~\ref{thm:cramer}, Lemma~\ref{lem:model}, and partial summation give the statements on $\sum_p\mu(p+\nu)$ and $\sum_p\lambda(p+\nu)$, and $\sum_{p\le x}\mu(p+\nu)1_{P^-(p+\nu)>Z_0}\ll\pi(x)L^{-1/2+\eta}$. Let $\nu$ be even. The fundamental lemma and the Bombieri--Vinogradov theorem give $\asymp\pi(x)/\log Z_0$ primes with $P^-(p+\nu)>Z_0$. Those with $p+\nu$ not squarefree are $O(\pi(x)/(Z_0\log Z_0))+O(xL^{-2})$ in number, which settles large $Z_0$; for bounded $Z_0$, Mirsky's theorem gives a positive proportion with $p+\nu$ squarefree. This proves Corollary~\ref{cor:parity}, on replacing $\eta$ by a smaller value.

For Corollary~\ref{cor:additive}, $f_\theta=e(\theta\cdot u)$ is multiplicative and unimodular for $\theta\in\T^d$. Integrating Theorem~\ref{thm:cramer} against $e(-\theta\cdot k)$, the uniformity in $f$ gives the first assertion. We turn to $u=\Omega$ and $\nu=2$. Let $Q(\alpha)=\alpha\log\alpha-\alpha+1$, and for $\alpha>0$ let $r=\min(2\alpha,3/2)$ and $E(\alpha)=r/2-1-\alpha\log r+Q(\alpha)$. If $\alpha\le3/4$ then $E(\alpha)=-\alpha\log2$. If $3/4\le\alpha\le3$ then $E(\alpha)=\frac34+\alpha\log(2\alpha/3)-\alpha$, which is convex, so that $E(\alpha)\le\max(-\frac34\log2,\,3\log2-\frac94)<0$. Hence on a given compact subset of $(0,3)$ we have $E\le-3\delta_0$ for some $0<\delta_0<1/2$. Note also that $Q(\alpha)<1.3$ on $(0,3)$. Put $\eta=\delta_0/2$, take the parameters of the proof of Theorem~\ref{thm:cramer}, so that $\gamma_0>\frac12-\eta$, take $K_0,B$ from \eqref{eq:cofactorg} with $A=3$, and take $w=L^{B'}$ with $B'\ge B$ and $B'$ at least the $B_1$ of \eqref{eq:markedmodel} with $A=3$.

Let $X\in[x/L^3,x]$ be dyadic, and $N=n+2$. For $|z|=1$ and $f=z^\Omega$, Lemma~\ref{lem:amp} and \eqref{eq:cofactorg} give $\sum_{X<n\le2X}(\Lambda-\Lambda_w)(n)f(N)1_{\varpi(N)\ge K_0}\ll XL^{-2}$, as in the proof of Theorem~\ref{thm:cramer}. With \eqref{eq:markedmodel}, and on integrating over $|z|=1$ against $z^{-k}$, this gives, uniformly in $k$,
\[
\sum_{X<n\le2X}\Lambda(n)1_{\Omega(N)=k}1_{\varpi(N)\ge K_0}=\sum_{\substack{X+2<N\le2X+2\\N\ \mathrm{odd}}}v_w(N)1_{\Omega(N)=k}1_{\varpi(N)\ge K_0}+O(XL^{-2}).
\]
The terms with $\varpi(N)<K_0$ are positive, and $1_{\Omega(N)=k}\le r^{\Omega(N)-k}$. If $\varpi(N)<K_0$ then $(N,\Pi)=1$ for one of $(\log L)^{O(K_0)}$ products $\Pi$ with $\sum_{q\mid\Pi}1/q=N_*\log c+O(1)$. By Lemma~\ref{lem:romega} these terms contribute, on either side,
\[
\ll XL^{r-1}c^{-rN_*}r^{-k}(\log L)^{O(K_0)}\ll XL^{r(1-\gamma_0)-1-\alpha\log r+o(1)}\ll XL^{-Q(\alpha)-2\delta_0},
\]
because $r^{-k}\ll L^{-\alpha\log r}$ on the compact set, and $r(1-\gamma_0)<r/2+\frac32\eta$. Summing over $X$,
\begin{equation}\label{eq:omegacompare}
\sum_{x/L^3<n\le x}\Lambda(n)1_{\Omega(n+2)=k}=\sum_{\substack{x/L^3+2<N\le x+2\\N\ \mathrm{odd},\ \Omega(N)=k}}v_w(N)+O(xL^{-Q(\alpha)-\delta_0}).
\end{equation}

On odd integers $v_w=\Pi(w)h_w$, where $h_w$ is multiplicative with $h_w(q^j)=(q-1)/(q-2)$ for odd $q\le w$ and $h_w(q^j)=1$ for $q>w$. Fix $R<R_1<3$ with the compact set in $(0,R)$, and $\sigma_0$ with $\max(\frac12,\log R_1/\log3)<\sigma_0<1$, and $\rho$ with $R_1<\rho<3^{\sigma_0}$. For $|z|<R_1$ and $\Re s>1$,
\[
\sum_{N\ \mathrm{odd}}\frac{z^{\Omega(N)}h_w(N)}{N^{s}}=\zeta(s)^zF_w(s,z),\qquad F_w(s,z)=(1-2^{-s})^z\prod_{q>2}(1-q^{-s})^z\frac{1+\varepsilon_qzq^{-s}}{1-zq^{-s}},
\]
with $\varepsilon_q=1/(q-2)$ for $q\le w$ and $\varepsilon_q=0$ for $q>w$. Putting $t=q^{-s}$, the factor at $q>2$ is a power series in $t$ with linear coefficient $\varepsilon_qz$, and its other coefficients at $t^j$ are $\ll_{R_1,\rho}\rho^j$, by Cauchy's inequalities on $|t|=1/\rho$, uniformly in $w$ and $|z|<R_1$. Since $\rho3^{-\sigma_0}<1$ and $2\sigma_0>1$, the family $\{1_{\mathrm{odd}}h_w\}$ satisfies the hypotheses of Lemma~\ref{lem:coeff}. Since $(1-(q-1)^{-2})(1+z/(q(q-2)))=1-(1-z)/(q-1)^2$,
\[
\Pi(w)F_w(1,z)=\mathfrak G(z)\prod_{q>w}\Bigl(1-\frac{1-z}{(q-1)^2}\Bigr)^{-1}=\mathfrak G(z)\bigl(1+O(1/w)\bigr).
\]
Also $\mathfrak G>0$ on $(0,3)$. So the main term of \eqref{eq:omegacompare} is $\frac xL\frac{y^{k-1}}{(k-1)!}(\mathfrak G(\alpha)/\Gamma(1+\alpha)+O(k/y^2+1/w))$, the part with $N\le x/L^3$ being negligible, and by Stirling this is $xL^{-Q(\alpha)+o(1)}$. For $p>x/L^3$ one has $\log p=L+O(\log L)$, and the smaller primes are negligible, so dividing by $L$ finishes the proof.
\end{proof}

\begin{proof}[Proof of Corollary~\ref{cor:moduli}]
Put $\nu=-b$, and fix $c=2$, $\vartheta=1/4$, and $\kappa'=\min(\kappa/2,1/10)$ in the role of $\kappa$. For large $x$ let $L=\log x$, and take $T$ to be the first $K_0$ bands of Theorem~\ref{thm:cofactor} with $A+2$ in place of $A$, take $\xi=1$ and $w=L^B$. Then $a\le\exp(O_{K_0}(L^{\kappa'}))$ on $A_T$. Let $Y_0=\exp(\frac{1+c}2\sum_{i\le K_0}w_i)$, which is a continuous function of $x$ with $\log Y_0\ll L^{\kappa'}$, and consider $h\sim H':=x/(2Y_0)$ with $(h,\nu)=1$ and $h+\nu$ odd, so that $ah-\nu$ is odd for $a\in A_T$. As $x$ varies, $H'$ takes all large values, and $\log H'\sim L$. By the prime number theorem in the prime from the last band, for each such $h$ the set of $a\in A_T$ with $x<ah-\nu\le2x$ has $\gg Y_0L^{-\kappa'}$ elements. Fix the other primes and sieve the last one by the primes up to $w$, using the fundamental lemma with level $w^{O(1)}$ and the Siegel--Walfisz theorem, which applies since $w^{O(1)}=(\log p)^{O(1)}$ for this prime $p$. For odd $q$ the density of $q\mid ah-\nu$ among units $a$ is $1/(q-1)$ if $q\nmid h\nu$ and $0$ otherwise, since $(h,\nu)=1$, and $\cw\prod_{2<q\le w,\,q\nmid h\nu}(1-1/(q-1))\gg1$. Therefore
\[
\sum_{\substack{a\in A_T\\x<ah-\nu\le2x}}\Lambda_w(ah-\nu)\gg Y_0L^{-\kappa'}.
\]
By Theorem~\ref{thm:cofactor} the corresponding sum with $\Lambda$ is at least half of this for all but $\ll H'L^{\kappa'-A-2}$ values of $h$. Prime powers occur for $O(x^{1/2+o(1)})$ values of $h$ only, so the remaining $h$ have a prime $p=ah-\nu\le h\exp(O((\log h)^{\kappa'}))$. Taking dyadic ranges with $H'\ge H(\log H)^{-A}$ proves the first claim for these $h$. The other $h$ coprime to $\nu$ are odd with $\nu$ odd. Then $2h$ is coprime to $\nu$ and $2h+\nu$ is odd, and a prime $p\equiv-\nu$ modulo $2h$ is one modulo $h$. In all cases $p\le 2h\exp(O((\log h)^{\kappa'}))\le h\exp((\log h)^\kappa)$, since $\kappa'<\kappa$.

For the second, take $\nu=2$ and $\gamma=1_{\mathrm{prime}}$ in \eqref{eq:cofactorg} at the scale $x/2$. For fixed $a$ the fundamental lemma and the Bombieri--Vinogradov theorem give $\sum_{h\ \mathrm{prime}}\Lambda_w(ah-2)\asymp x/(aL)$, so that $\sum_{h\ \mathrm{prime}}\sum_a\Lambda(ah-2)\asymp x/L$ with an error $\ll xL^{-A}$. The factorization $p+2=ah$ with $h$ prime and $a\in A_T$ is unique since $h>x^{1/2}$, and $P^+(p+2)=h\ge p/a$.
\end{proof}

\section{Type I sums}\label{sec:typeI}

In this section $\Fb$ is as in \eqref{eq:bilinear} for arbitrary $\xi,\gamma$ with values in $\D$, not necessarily multiplicative, and $\fa,\nu$ are as in \eqref{eq:cofactorg}. Implied constants may depend on $\fa,\nu$. Note that $\sum_{N\le4\fa x}|\Fb(N)|\ll_{K_0}x$ and that, for $y\le Q$,
\begin{equation}\label{eq:ap}
\sum_{\substack{N\le4\fa x\\N\equiv\nu\,(y)}}|\Fb(N)|\le\sum_{a\in A_T}\Bigl(\frac{4\fa x}{ay}+1\Bigr)\ll_{K_0}\frac xy,
\end{equation}
since $\#A_T=x^{o(1)}$ and a common prime factor of $a$ and $y$ would divide $\nu$, which is impossible. Let $I\subset[1,4\fa x]$ be an interval and put $S(\chi)=\sum_{N\in I}\Fb(N)\chi(N)$.

\begin{lemma}\label{lem:ls}
For $R\ge1$,
\[
\sum_{y\le Q}\frac1{\varphi(y)}\sum_{\substack{\chi\bmod y\\\mathrm{cond}\,\chi\in(R,2R]}}|S(\chi)|\ll xL^3\bigl(R^{-1}+\ff^{-1/2}\bigr).
\]
\end{lemma}

\begin{proof}
A character $\chi$ modulo $y$ of conductor $r$ is induced by a primitive $\psi$ modulo $r$, and $y=ry'$. Then $\chi(N)=\psi(N)1_{(N,y')=1}$, and $\varphi(ry')\ge\varphi(r)\varphi(y')$. Fix $y'$, and split $a\sim Y$ with $Y\gg\ff$ dyadically, which costs $O(L)$; the sum over $y'$ of $1/\varphi(y')$ costs $O(L)$. We may take the endpoints $X_1<X_2$ of $I$ to be half-integers. For integers $1\le N\le4\fa x$, Perron's formula gives $1_{N\in I}=\frac1{2\pi}\int_{|t|\le x^3}N^{-it}(X_2^{it}-X_1^{it})(it)^{-1}\,dt+O(x^{-2})$, with a kernel of $L^1$ norm $O(L)$. So separating the condition $ah\in I$ costs $O(L)$ and twists the coefficients by $a^{it}$ and $h^{it}$, leaving sequences $\xi_a=\xi(a)a^{it}1_{(a,y')=1}$ and $\gamma_h=\gamma(h)h^{it}1_{(h,y')=1}$ bounded by $1$. By the multiplicative large sieve $\sum_{r\le R}\frac r{\varphi(r)}\sideset{}{^*}\sum_{\psi}|\sum_{n\in J}c_n\psi(n)|^2\ll(R^2+|J|)\sum_{n\in J}|c_n|^2$, for an interval $J$, and Cauchy's inequality,
\[
\sum_{r\sim R}\frac1{\varphi(r)}\sideset{}{^*}\sum_{\psi}\Bigl|\sum_a\xi_a\psi(a)\Bigr|\Bigl|\sum_h\gamma_h\psi(h)\Bigr|\ll\frac1R\bigl((R^2+Y)Y(R^2+x/Y)(x/Y)\bigr)^{1/2},
\]
and the right side is $\ll Rx^{1/2}+(xY)^{1/2}+xY^{-1/2}+xR^{-1}$.
Since $R\le Q$, $Y=x^{o(1)}$ and $Y\gg\ff$, this gives the lemma.
\end{proof}

\begin{lemma}\label{lem:typeI}
Let $W_y$ be supported on $y\le Q$ with $(y,\nu)=1$ and $|W_y|\le\tau_C(y)L^C$, and let $1\le R_0\le\ff^{1/10}$. Then
\[
\sum_yW_y\sum_{\substack{N\in I\\N\equiv\nu\,(y)}}\Fb(N)=\sum_{r\le R_0}\ \sideset{}{^*}\sum_{\psi\bmod r}\bar\psi(\nu)\sum_{N\in I}\Fb(N)\psi(N)V_r(N)+O_{C,K_0}\bigl(xL^{C_2}R_0^{-1/3}\bigr),
\]
where $V_r(N)=\sum_{y:\,r\mid y,\,(y,N)=1}W_y/\varphi(y)$ and $C_2=C_2(C)$ does not depend on $K_0$.
\end{lemma}

\begin{proof}
Under these conditions $N\equiv\nu\pmod y$ implies $(N,y)=1$, so the inner sum equals $\varphi(y)^{-1}\sum_{\chi\bmod y}\bar\chi(\nu)S(\chi)$. Sorting by the conductor, the conductors at most $R_0$ give the main term. Let $\Delta_R(y)$ be the part of conductor in $(R,2R]$. We need to bound $\sum_y\tau_C(y)|\Delta_R(y)|$ with no loss from the divisor function. There are at most $\sum_{r\mid y,r\sim R}\varphi(r)\ll R\tau(y)$ characters and $|S(\chi)|\ll x$, so $|\Delta_R(y)|\ll xR\tau(y)/\varphi(y)$. By H\"older's inequality with exponents $3$ and $3/2$,
\[
\sum_y\tau_C(y)|\Delta_R(y)|\le\Bigl(\sum_y\tau_C(y)^3|\Delta_R(y)|\Bigr)^{1/3}\Bigl(\sum_y|\Delta_R(y)|\Bigr)^{2/3}\ll(xRL^{C_3})^{1/3}(xL^3/R)^{2/3}
\]
for $R\le R_1:=\ff^{1/10}$, by Lemma~\ref{lem:ls}, in which $\ff^{-1/2}\le R^{-1}$ for these $R$. The sum over dyadic $R\ge R_0$ is as claimed. Let $\Delta_{>R_1}(y)$ be the part of conductor above $R_1$. By \eqref{eq:ap} and the bound just used, $|\Delta_{>R_1}(y)|\ll x/y+xR_1\tau(y)/\varphi(y)$, and by Lemma~\ref{lem:ls}, summed over the $O(L)$ dyadic values of $R$ in $(R_1/2,Q]$, $\sum_y|\Delta_{>R_1}(y)|\ll xL^3(R_1^{-1}+L\ff^{-1/2})\ll xL^4/R_1$. The same use of H\"older's inequality gives $\ll xL^{C_4}R_1^{-1/3}$.
\end{proof}

Next we need two sums over rough moduli. Let $N$ be an integer with $1\le N\le 4\fa x$. Put
\[
D(N)=\sum_{\substack{d\le U,\ P^-(d)>Z\\(d,N)=1}}\frac{\mu(d)}{\varphi(d)},\qquad E(N)=-\sum_{\substack{d\le U,\ P^-(d)>Z\\(d,N)=1}}\frac{\mu(d)\log d}{\varphi(d)}.
\]

\begin{lemma}\label{lem:rough}
Uniformly in $N$, $D(N)\ll L\exp(-L^\kappa/50)$ and $E(N)=\prod_{p\le Z}\frac p{p-1}\,(1+O(L/Z))+O(L^2\exp(-L^\kappa/50))$.
\end{lemma}

\begin{proof}
The Dirichlet series $\sum\mu(d)d^{-s}/\varphi(d)$ over these $d$ without the size condition is $\zeta(1+s)^{-1}\sum_vu(v)v^{-s}$, where $u$ is multiplicative, with $u(p^j)=p^{-j}$ if $p\le Z$ or $p\mid N$, and with $u(p^j)=-p^{-j}/(p-1)$ otherwise. For $\sigma=1/(2\log Z)$ one has $\sum_v|u(v)|v^\sigma\ll\log Z$, because $N$ has at most $2L$ prime factors above $Z$. Therefore
\[
D(N)=\sum_vu(v)\sum_{n\le U/v}\frac{\mu(n)}n,\qquad E(N)=-\sum_vu(v)\sum_{n\le U/v}\frac{\mu(n)(\log n+\log v)}n.
\]
By the prime number theorem $\sum_{n\le t}\mu(n)/n\ll\exp(-c\sqrt{\log t})$ and $\sum_{n\le t}\mu(n)\log n/n=-1+O(\exp(-c\sqrt{\log t}))$. Terms with $v\le U^{1/2}$ are handled by these, and terms with $v>U^{1/2}$, also when weighted by $\log v$, have total mass $\ll L^2\exp(-L^\kappa/40)$ by Rankin's trick, the bounds $\sum_{n\le t}\mu(n)/n\ll1$ and $\sum_{n\le t}\mu(n)\log n/n\ll1$, and $U^{1/2}=x^{1/10}$. Thus $D(N)$ is as claimed, and $E(N)=\sum_vu(v)+O(L^2\exp(-L^\kappa/50))$, where
\[
\sum_vu(v)=\prod_{p\le Z}\frac p{p-1}\prod_{\substack{p\mid N\\p>Z}}\frac p{p-1}\prod_{\substack{p\nmid N\\p>Z}}\Bigl(1-\frac1{(p-1)^2}\Bigr).\qedhere
\]
\end{proof}

\begin{proof}[Proof of the first part of \eqref{eq:cofactorg}, assuming Theorem~\ref{thm:engine}]
Write $n=sr$ with $s=s(n)$. By Rankin's trick with exponent $1/\log Z$ the $n\le2x$ with $s>E$ number $\ll x\exp(-L^\kappa/100)L$, and those with $r$ not squarefree number $\ll x/Z$. Since $|\Fb(N)|\le\tau(N)$ and $\sum_{n\le2x}\tau(\fa n+\nu)^2\ll xL^3$, by Cauchy's inequality both sets contribute $\ll xe^{-L^{\kappa}/300}$. On the rest $g(n)=g_0(s)\mu(r)$ and $r>U$. Put $e_U=\delta-\mu_U*1$, where $\mu_U=\mu1_{[1,U]}$. Then $e_U(k)=0$ for $k\le U$ and $|e_U(k)|\le\tau(k)$. Comparing Dirichlet series in $1/\zeta_Z=2M-M^2\zeta_Z+(1/\zeta_Z-M)(1-M\zeta_Z)$, with $\zeta_Z=\sum R_Z(k)k^{-s}$ and $M=\sum\mu_U(k)R_Z(k)k^{-s}$, gives
\[
\mu R_Z=2\mu_UR_Z-(\mu_UR_Z)*(\mu_UR_Z)*R_Z+(\mu_{>U}R_Z)*(e_UR_Z),
\]
where $R_Z=1_{P^-(\cdot)>Z}$ and $\mu_{>U}=\mu-\mu_U$. The first term vanishes because $r>U$. In the second term, write $R_Z(k)=\sum_{e\mid k,\,e\mid P}\mu(e)$ with $P=\prod_{p\le Z}p$, and truncate at $e\le E$. The cost is again $\ll xe^{-L^\kappa/300}$. So the second term is $-\sum_yW_y\sum_{n\equiv0\,(y)}\Fb(\fa n+\nu)$, with
\[
W_y=\sum_{\substack{y=sd_1d_2e\\s\le E,\ e\le E,\ d_1,d_2\le U}}g_0(s)\mu(d_1)\mu(d_2)\mu(e)\,1_{P^+(s)\le Z,\ e\mid P}\,R_Z(d_1d_2),
\]
which is supported on $y\le x^{0.42}$, with $|W_y|\le\tau_4(y)$. Write $y=y_0y_1$, where all primes of $y_0$ divide $\fa\nu$ and $(y_1,\fa\nu)=1$. Then $n\equiv0\pmod y$ if and only if $N=\fa n+\nu$ satisfies $N\equiv\nu\pmod{\fa y_0}$ and $N\equiv\nu\pmod{y_1}$. Let $Y_0=L^{2A+10}$. By \eqref{eq:ap} the $y$ with $y_0>Y_0$ contribute
\[
\ll xL^4\sum_{\substack{y_0>Y_0\\y_0\mid(\fa\nu)^\infty}}\frac{\tau_4(y_0)}{y_0}\ll xL^4Y_0^{-1/2}.
\]
Fix $y_0\le Y_0$. Since each $a\in A_T$ is a unit modulo $\fa y_0$,
\[
\Fb(N)1_{N\equiv\nu\,(\fa y_0)}=\sum_{c\in(\Z/\fa y_0\Z)^*}\ \sum_{\substack{ah=N,\ a\in A_T\\a\equiv c\,(\fa y_0)}}\xi(a)\gamma(h)1_{ch\equiv\nu\,(\fa y_0)}
\]
is a sum of at most $\fa Y_0$ forms \eqref{eq:bilinear}. Apply Lemma~\ref{lem:typeI} to each of them, with $W'_{y_1}=W_{y_0y_1}$, $C=4$, and $R_0=Y_0^9L^{3A+3C_2}=L^{21A+90+3C_2}$. This is at most $\ff^{1/10}$ if $C_\flat\ge10(21A+90+3C_2)$, which we assume. The total error is $\ll xL^{-A}$. It remains to bound the $V_r$ of that lemma. As $r\le R_0<Z$, the condition $r\mid y_1$ means that $r$ divides the $Z$-smooth part of $y_1$. The $Z$-rough part of $y$ comes from $d_1d_2$ alone, and it is coprime to $\fa\nu$. So the coprime parts split, and
\begin{multline*}
V_r(N)=\Bigl(\sum_{\substack{y'=y_0y_1'\\P^+(y')\le Z,\ r\mid y_1'\\(y_1',\fa\nu N)=1}}\frac{1}{\varphi(y_1')}\sum_{\substack{se=y'\\s,e\le E,\ e\mid P}}g_0(s)\mu(e)\Bigr)\Bigl(D(N)^2+O(L^2/Z)\Bigr)\\
\ll\tau(y_0)\frac{\tau(r)}{\varphi(r)}L^{4}\exp(-L^\kappa/25)
\end{multline*}
by Lemma~\ref{lem:rough}, the term $O(L^2/Z)$ coming from pairs $d_1,d_2$ with a common prime factor. So the main term of Lemma~\ref{lem:typeI} is negligible.

The third term is treated by Theorem~\ref{thm:engine}, in which $\mathfrak an+\nu=mk+\nu$ with $m=\fa sd$, $\alpha_m=g_0(s)1_{s\le E}\mu(d)1_{d>U}R_Z(d)$ and $\beta_k=e_U(k)R_Z(k)1_{\tau(k)\le L^{C'}}$. Here $s(m)=\fa s$ and $r(m)=d$, so that $\alpha$ is admissible. The discarded $k$ contribute at most $L^{-C'}\sum_n|\Fb(\fa n+\nu)|\tau(n)^3\ll xL^{C''-C'}$ by Shiu's theorem \cite{Shiu} in the progressions $\fa n\equiv-\nu\pmod a$, which are reduced, with $C''$ absolute. Take $C'=A+C''$. To separate the condition $x<mk/\fa\le2x$, let $B=A+C''+3$ and take a smooth $0\le\psi\le1$ equal to $1_{(1,2]}$ outside the $L^{-B}$-neighbourhoods of $1$ and $2$, with $\psi^{(j)}\ll_jL^{Bj}$. Replacing the condition by $\psi(mk/(\fa x))$ costs $\ll xL^{-A}$, by Shiu's theorem used in the same way on the two short ranges. Mellin inversion gives $\psi(w)=\int_{|v|\le L^{2B}}\hat\psi(v)w^{iv}\,dv+O(L^{-B})$ with $\int|\hat\psi|\ll_B\log L$, by two integrations by parts. With dyadic decompositions of $m$ and $k$, this costs a factor $L^{C_1'}$ with $C_1'$ absolute and an error $\ll xL^{-A}$, and introduces $m^{iv}k^{iv}$ with $|v|\le L^{2B}$. Theorem~\ref{thm:engine} with $C=C'+1$ and $D_*=A+C_1'+1$ finishes the proof.
\end{proof}

Next comes the model. Let $\fr=\mathrm{rad}(2\fa\nu)$ and $P_\fr(w)=\prod_{p\le w,\,p\nmid\fr}p$. Let $w\le Z$ exceed all primes of $\fr$, which holds for large $x$. With $\cw=\prod_{q\le w}q/(q-1)$ and for $(n,\fr)=1$,
\begin{gather}
\Lambda_w(n)=\cw\sum_{e\mid n,\,e\mid P_\fr(w)}\mu(e),\notag\\
V_r^{\mathrm{mod}}(N)=\cw\frac{\mu(r)}{\varphi(r)}1_{r\mid P_\fr(w),\,(r,N)=1}\prod_{\substack{p\le w\\p\nmid\fr rN}}\Bigl(1-\frac1{p-1}\Bigr)+O(\exp(-L^\kappa/200)),\label{eq:Vcr}
\end{gather}
and $\Lambda_w(n)=0$ if $(n,\fr)>1$. The truncation at $e\le E$ costs the indicated error, by Rankin's trick. So $\Lambda_w$ is itself a Type I form, with moduli $e\le E$ coprime to $\fr$.

\begin{proof}[Proof of the second part of \eqref{eq:cofactorg}, assuming Theorem~\ref{thm:engine}]
Let $c_U(r)=\sum_{\ell\mid r,\,\ell>U}\Lambda(\ell)$, so that $0\le c_U(r)\le\log r$. Vaughan's identity with both parameters equal to $U$, multiplied by $R_Z(n)F(n)$ for $F$ bounded on $(x,2x]$, gives
\[
\sum_{x<n\le2x}\Lambda(n)F(n)=T_1(F)-T_2(F)+T_3(F)+O(\|F\|_\infty Z),
\]
where
\begin{gather*}
T_1(F)=\sum_{d\le U}\mu(d)R_Z(d)\sum_{x<dk\le2x}R_Z(k)(\log k)F(dk),\\
T_2(F)=\sum_{d,\ell\le U}\mu(d)\Lambda(\ell)R_Z(d\ell)\sum_{x<d\ell k\le2x}R_Z(k)F(d\ell k),\\
T_3(F)=\sum_{\substack{d,r>U\\x<dr\le2x}}\mu(d)R_Z(d)\,c_U(r)R_Z(r)F(dr),
\end{gather*}
the error coming from the prime powers of primes up to $Z$. Apply this to $F(n)=\Fb(\fa n+\nu)1_{(n,\fr)=1}$; here $\|F\|_\infty Z=x^{o(1)}$, and prime powers of primes dividing $\fr$ contribute $x^{o(1)}$. The sum $T_3(F)$ is treated by Theorem~\ref{thm:engine} with $m=\fa d$, $\alpha_m=\mu(d)R_Z(d)$ and $\beta_k=c_U(k)R_Z(k)$, as above; here $(dk,\fr)=1$ holds automatically. In $T_1(F)$ use $\log k=\log n-\log d$, and $\log n=\log N-\log\fa+O(1/x)$ with $\log N=\log a+\log h$ for $N=\fa n+\nu=ah$. So that term with $\log n$ is, after dividing by $2L$, three forms of type \eqref{eq:bilinear}.

On the support of $F$ we have $(k,\fr)=1$, so $R_Z(k)=\sum_{e\mid k,\,e\mid P_\fr(Z)}\mu(e)$, and we truncate at $e\le E$. All moduli $y$ are now coprime to $\fr$, hence to $\fa\nu$, and $n\equiv0\pmod y$ if and only if $N\equiv\nu\pmod y$. The condition $(n,\fr)=1$ on $F$ is a union of classes of $N$ modulo $\fa\fr$, so $F$ is a sum of $O(1)$ forms \eqref{eq:bilinear} in $N$, as in the first part, and Lemma~\ref{lem:typeI} applies to each. By Lemma~\ref{lem:rough}, $T_2$ and the $\log n$ part of $T_1$ have
\[
V_r(N)\ll\frac{\tau(r)}{\varphi(r)}L^{3}\exp(-L^\kappa/50),
\]
so that they are $\ll xL^{C_2+1}R_0^{-1/3}$; in $T_2$ the term with a common prime factor of $d,\ell$ is $\ll L^3/Z$. The remaining part of $T_1$, from $-\log d$, has
\[
W_y=-\sum_{\substack{y=de\\d\le U,\ e\le E,\ e\mid P_\fr(Z)}}\mu(d)\mu(e)R_Z(d)\log d.
\]
As $r\le R_0<Z$, $r\mid y$ means $r\mid e$, so that
\begin{multline*}
V_r(N)=E(N)\sum_{\substack{e\mid P_\fr(Z),\ e\le E\\r\mid e,\ (e,N)=1}}\frac{\mu(e)}{\varphi(e)}\\
=\prod_{p\le Z}\frac p{p-1}\cdot\frac{\mu(r)}{\varphi(r)}1_{r\mid P_\fr(Z),\,(r,N)=1}\prod_{\substack{p\le Z\\p\nmid\fr rN}}\Bigl(1-\frac1{p-1}\Bigr)\bigl(1+O(L/Z)\bigr)+O(\exp(-L^\kappa/200)).
\end{multline*}
Let $R_0=L^{B_1}$ with $B_1=3A+3C_2+3$, and require $w\ge R_0^2$, so that $B=2B_1$. Then $R_0\le\ff^{1/10}$, by the condition on $C_\flat$ in the first part. For $r\le R_0$ all primes of $r$ are at most $w$, so the two main terms vanish for the same $r,N$. Otherwise, comparing with \eqref{eq:Vcr},
\[
\frac{V_r(N)}{V_r^{\mathrm{mod}}(N)}=\prod_{\substack{w<p\le Z\\p\nmid N}}\Bigl(1-\frac1{(p-1)^2}\Bigr)\prod_{\substack{w<p\le Z\\p\mid N}}\frac p{p-1}\,\bigl(1+O(L/Z)\bigr)=1+O\Bigl(\frac1w+\frac LZ+\sum_{\substack{p\mid N\\p>w}}\frac1p\Bigr),
\]
apart from the exponentially small additive errors. Moreover $|V_r^{\mathrm{mod}}(N)|\ll L^{o(1)}\prod_{p\mid N}(1+3/p)/\varphi(r)$, and $\sum_N|\Fb(N)|\prod_{p\mid N}(1+3/p)\sum_{p\mid N,\,p>w}1/p\ll xL^{o(1)}/w$. Indeed $\prod_{p\mid N}(1+3/p)=L^{o(1)}$. For $N=ah$, a prime $p>w$ with $p\nmid a$ divides $h$ and contributes $\ll x/(ap^2)$, and the $a$ divisible by $p$ satisfy $\sum1/a\ll_{K_0}1/p$, which again gives $\ll_{K_0}x/p^2$ after the weight $1/p$. Summing over $r\le R_0$ and $\psi$ modulo $r$ gives a difference $\ll xR_0L^{o(1)}(1/w+L/Z)\ll xL^{o(1)}R_0^{-1}$, since $w\ge R_0^2$ and $Z$ exceeds every power of $L$. Lemma~\ref{lem:typeI} applied to both $\Lambda$ and $\Lambda_w$, with the same forms in $N$, then gives the second part of \eqref{eq:cofactorg}. This also proves Theorem~\ref{thm:cofactor}, given Theorem~\ref{thm:engine}, and at $A=1$ all exponents here are absolute.
\end{proof}

\section{The moment bound}\label{sec:moment}

We follow \cite[\S\S4.1--4.4]{LWW} with the parameters left free. Thus $L=\log x$; $K\ge 1$; $c\ge2$ and $0<\kappa<\vartheta<1$ are fixed; $\ff$ is a real parameter with $L\le\ff\le\exp(L^\kappa)$; $w_1<\dots<w_K$ are reals with $w_1\ge\log\ff$, $cw_K\le L^\vartheta$ and $w_{i+1}>cw_i$; $\Pp_i=\{p:e^{w_i}<p\le e^{cw_i}\}$, $V_i=\sum_{p\in\Pp_i}1/p=\log c+o(1)$; and $J,R\ge1$ are integers. The parameters of \cite{LWW} are $c=2$, $\ff=\exp(L^{1/10})$, $w_i=L^{a_i}$ with fixed $1/10<a_1<\dots<a_K<1/5$, $\kappa=1/10$, $\vartheta=1/5$, $J=\lfloor L^{0.01}\rfloor$, $R=\lceil L^{1/2}/2\rceil$. Put $\nu_i(p)=(V_i(p+1))^{-1}$ for $p\in\Pp_i$ (with a subscript, and unrelated to the shift $\nu$), so that $\sum_{p\in\Pp_i}\nu_i(p)\le 1$ and $\Delta:=\max_{i,p}\nu_i(p)\ll\ff^{-1}$. For an integer $a=\prod_ip_i$ with $p_i\in\Pp_i$, a representation which is unique, put $m(a)=\prod_i\nu_i(p_i)$. Next, $Y$ and $d_0$ are dyadic scales with $Y\gg\ff$ and $\log Y\ll_KL^{\vartheta}$, and $A_0\ge1$ is a constant. Let $\psi_0\in C_c^\infty((0,\infty))$ be a real smooth cutoff supported on $[1,4]$ forming a dyadic partition of unity ($\sum_{j\in\Z}\psi_0(t/2^j)=1$ for $t>0$), let $\psi_1\in C_c^\infty(\mathbb R)$ be real with $\psi_1=1$ on $[-4,4]$, and let
\[
\mathcal M_1=\bigcup_{\substack{1\le k\le L^{A_0}\\(h,k)=1}}\Bigl\{\theta\in\T:\Bigl\|\theta-\frac hk\Bigr\|\le\frac{2L^{A_0}}{Y}\Bigr\},\qquad |\mathcal M_1|\ll \frac{L^{3A_0}}{Y}.
\]
For primitive $z,z'\in\Z^2$ and integers $D,a,b$ the kernel of an edge is $\Psi=0$ if $D\nmid\det(z,z')$ and otherwise, with $t=\det(z,z')/D$,
\begin{equation}\label{eq:kernel}
\Psi(z,z';D,a,b)=\frac{d_0}{D}1_{d_0\le D<2d_0}\,\psi_0\Bigl(\frac aY\Bigr)\psi_0\Bigl(\frac bY\Bigr)\psi_1\Bigl(\frac tY\Bigr)\Bigl\{1_{t=b-a}-\int_{\mathcal M_1}e\bigl(\theta(t-b+a)\bigr)\,d\theta\Bigr\}.
\end{equation}
The term $1_{t=b-a}$ is the \emph{raw} term and the integral is the \emph{comparison} term.

\emph{The model.} Fix a real number $\varrho$ and put $\tau(z)=z_1-\varrho z_2$. Let $\Zz$ be a finite set of primitive vectors in $\Z^2$ with $e_1=(1,0)^T\in\Zz$ and $1/16\le\tau(z')/\tau(z)\le 16$ for $z,z'\in\Zz$. These are all the properties of $\varrho$ and $\Zz$ that we use; in \S\ref{sec:engine}, $\varrho=\nu r$ and $\Zz$ is the set of positions at a real root $(u,v,r)$. For $z\in\Zz$ choose $w_z\in\Z^2$ with $\det(z,w_z)=1$ and let $r_z=\tau(w_z)/\tau(z)$ modulo $1$; another choice changes $r_z$ by an integer. Every $z'\in\Zz$ with $\det(z,z')=j$ has the form $jw_z+hz$ with $h+jr_z=\tau(z')/\tau(z)$, where $r_z$ now denotes the real number $\tau(w_z)/\tau(z)$. Therefore
\begin{equation}\label{eq:count}
\#\{z'\in\Zz:\det(z,z')=j\}\le 16.
\end{equation}

A \emph{state} is a pair $(z,G)$ with $z\in\Zz$ and $G=(G_1,\dots,G_K)$, where $G_i\subset\Pp_i$ has exactly $J+1$ elements. We identify $G$ with $\bigcup_iG_i$, and write $\prod G$ for the product of its elements. An \emph{omission product} of $G$ is $\prod G$ with one element of each $G_i$ removed. Call $(z,G)$ \emph{good} if the two tests \cite[(4.14), (4.15)]{LWW} hold at $r_z$. The first says that $\|\ell Dr_z\|>Y^{-0.7}$ for $1\le\ell\le Y^{0.2}$ and every omission product $D\in[d_0,2d_0)$ of $G$. The second says that for every nonempty $I\subseteq\{1,\dots,K\}$, with $i_*=\max I$ and with $T_f=\prod_{i\notin I}p_i$ for $p_i\in\Pp_i$, outside a set of $(p_i)_{i\notin I}$ of total weight at most $\exp(-w_{i_*}/4)$ for $\prod_{i\notin I}(p_iV_i)^{-1}$ one has
\begin{equation}\label{eq:sep}
\bigl\|(DZ-D'Z')T_fr_z\bigr\|\ge 100\exp(-w_{i_*})\qquad(DZ\ne D'Z')
\end{equation}
for all omission products $D,D'$ of $G$ and all products $Z,Z'$ of one prime from each $\Pp_i$, $i\in I\setminus\{i_*\}$. As in \cite{LWW}, here $Z$ is such a product and not the sifting parameter.

Two states $s=(z,G)$, $t=(z',G')$ are \emph{joined} if $|G_i\cap G_i'|=J$ for all $i$. Then we write $\{b_i\}=G_i\setminus G_i'$, $\{a_i\}=G_i'\setminus G_i$, $b=\prod_ib_i$, $a=\prod_ia_i$ and $D=\prod_i\prod_{q\in G_i\cap G_i'}q$, so that $Db=\prod G$ and $Da=\prod G'$. Let $\AAA$ be the matrix on states with
\begin{equation}\label{eq:A}
\AAA(s,t)=1_{\mathrm{good}}(s)1_{\mathrm{good}}(t)\prod_{i=1}^K\frac1{V_i(J+1)}\ \Psi(z,z';D,a,b)
\end{equation}
when $s,t$ are joined, and $\AAA(s,t)=0$ otherwise.

Let $\Omega=\prod_p\Pone(\F_p)$, the product over $p\in\bigcup_i\Pp_i$, with the uniform probability measure, and write $\omega=(\ell_p)_p$. For primitive $z$ let $[z]_p\in\Pone(\F_p)$ be its line. Let $\Pi_\omega$ be the diagonal matrix on states with entry $\prod_{p\in G}1_{\ell_p=[z]_p}$ at $(z,G)$, and put $C_G=\prod_i(V_i^{-(J+1)}(J+1)!)^{1/2}$, which depends only on $K,J$ and the $V_i$. Define
\[
A_\omega=\Pi_\omega\AAA\Pi_\omega,\qquad u_\omega=\sum_{G}C_G\,\Pi_\omega\delta_{(e_1,G)},\qquad M_R=\mathbb E_\omega\bigl\langle u_\omega,(A_\omega A_\omega^*)^Ru_\omega\bigr\rangle.
\]
In \S\ref{sec:engine} we relate $M_R$ to the arithmetic operator.

\begin{theorem}\label{thm:moment}
Fix $c,\kappa,\vartheta,K,A_0$ and $C$, and suppose that $R\le L^C$, $R(J+1)^{-K}\le1$ and $\ff\ge L^{4CK+1}$. Then, for all large $x$, uniformly in the bands, the scales, $\varrho$ and $\Zz$,
\begin{equation}\label{eq:main}
0\le M_R^{1/(2R)}\ll L^{\vartheta-A_0}+\bigl(R(J+1)^{-K}\bigr)^{1/2}+L^{CK+3A_0+1}\ff^{-1/20}.
\end{equation}
In particular, at the parameters of \cite{LWW} and for fixed $G_0>0$, one has $M_R\le L^{-2RG_0}$ as soon as $A_0>G_0+3$ and $K>200(G_0+3)$.
\end{theorem}

The proof uses the tensor structure of $L^2(\Omega)$, the arithmetic of one edge in the form of \cite[(4.42)--(4.50)]{LWW}, which we write out, and the two tests above.

\section{Registers}\label{sec:registers}

For a prime $p$ write $\Hh_p=L^2(\Pone(\F_p),\text{uniform})$. Its orthonormal basis is $\ket{\ell}=\sqrt{p+1}\,1_{\{\ell\}}$, and $\vac=1$ is a unit vector with
\begin{equation}\label{eq:overlap}
\langle\ell|0\rangle=(p+1)^{-1/2}.
\end{equation}
Multiplication by $1_{\{\ell\}}$ on $\Hh_p$ is the rank-one projector $\ket\ell\bra\ell$. Let $P_p=\vac\langle 0|$ and $Q_p=1-P_p$. Then $L^2(\Omega)=\bigotimes_p\Hh_p$, and $\mathbb E_\omega f=\langle 0,f\rangle$ with $0$ the product vacuum.

For a state $(z,G)$ let $\Hh(z,G)=\bigotimes_{p\notin G}\Hh_p$; we call its factors the \emph{registers} at $(z,G)$. For joined states $s,t$ define $X_{s,t}:\Hh(t)\to\Hh(s)$ as follows: in each group $i$, evaluate the register $b_i$ against $\bra{[z]_{b_i}}$ and create the register $a_i$ in the state $\ket{[z']_{a_i}}$, with the identity on all other registers. Let $\bA$ act on $\bigoplus_{(z,G)}\Hh(z,G)$ with the blocks $\AAA(s,t)X_{s,t}$, and let
\[
\bu=\sum_{G}C_G\prod_{p\in G}(p+1)^{-1/2}\ \delta_{(e_1,G)}\otimes\vac^{\otimes}.
\]

\begin{lemma}\label{lem:vacuum}
One has $M_R=\langle\bu,(\bA\bA^*)^R\bu\rangle$ and $\|\bu\|\le 1$.
\end{lemma}

\begin{proof}
Identify $\Hh(z,G)$ with the range of $\prod_{p\in G}1_{\ell_p=[z]_p}$ in $L^2(\Omega)$ through the isometry $\psi\mapsto\psi\otimes\bigotimes_{p\in G}\ket{[z]_p}$. Let $s,t$ be joined with $\AAA(s,t)\ne0$. Then $D\mid\det(z,z')$, so $[z]_p=[z']_p$ for $p\mid D$. The block of $\int^\oplus A_\omega\,d\omega$ applies $\ket{[z]_p}\bra{[z]_p}$ for $p\in G$ to $\psi\otimes\bigotimes_{p\in G'}\ket{[z']_p}$. At $p\mid D$ this changes nothing. At $p=a_i$ the vector $\ket{[z']_{a_i}}$ remains, and it is now a register at $s$. At $p=b_i$ it gives $\bra{[z]_{b_i}}\psi$ times $\ket{[z]_{b_i}}$. This is $X_{s,t}\psi$ at $s$. So $\int^\oplus A_\omega\,d\omega$ acts as $\bA$ on the sum of these ranges and as $0$ on its complement. By \eqref{eq:overlap}, $\Pi_\omega\delta_{(e_1,G)}$ corresponds to $\prod_{p\in G}(p+1)^{-1/2}\delta_{(e_1,G)}\otimes\vac^\otimes$, which gives the identity. Finally,
\[
\|\bu\|^2=\sum_G\prod_i\Bigl((J+1)!\prod_{p\in G_i}\frac1{V_i(p+1)}\Bigr)\le\prod_i\Bigl(\sum_{p\in\Pp_i}\nu_i(p)\Bigr)^{J+1}\le 1.\qedhere
\]
\end{proof}

So the moment is a matrix element of powers of one fixed operator, and no expansion has been made.

\emph{Sectors.} Decomposing each register as $\mathbb C\vac\oplus\operatorname{ran}Q_p$ writes $\Hh(z,G)$ as an orthogonal sum of \emph{sectors} indexed by the sets $E$ of \emph{excited} registers. This is the Efron--Stein decomposition of $L^2$ of a product space. Inserting $1=P_{b_i}+Q_{b_i}$ at each arriving $b_i$ and $1=P_{a_i}+Q_{a_i}$ at each departing $a_i$ gives, for $\St,I\subseteq\{1,\dots,K\}$,
\begin{equation}\label{eq:split}
\bA=\sum_{\St,I}\bA^{\St,I},\qquad \bA^{\St,I}(s,t)=\AAA(s,t)\prod_{i\in I}\bra{[z]_{b_i}}Q_{b_i}\prod_{i\notin I}\frac{\langle 0|_{b_i}}{\sqrt{b_i+1}}\prod_{i\in\St}Q_{a_i}\ket{[z']_{a_i}}\prod_{i\notin\St}\frac{\vac_{a_i}}{\sqrt{a_i+1}}.
\end{equation}
Group $i$ \emph{stores} its departing prime if $i\in\St$, and \emph{promotes} its arriving prime out of an excited register if $i\in I$. On a sector $E'$ at $t$, the term vanishes unless $b_i\in E'$ for $i\in I$ and $b_i\notin E'$ for $i\notin I$, and then its image lies in the sector $E=(E'\setminus\{b_i\}_{i\in I})\cup\{a_i\}_{i\in\St}$. Hence $\bA$ and likewise $\bA^*$ raise $|E|$ by at most $K$. Let $\Pi_B$ project onto the sum of all sectors with $|E|\le B$. By Lemma~\ref{lem:vacuum}, $M_R=\|w\|^2$, where $w$ is an alternating word of $R$ factors $\bA^*,\bA$ applied to $\bu$. Since $\bu$ lies in the sector $E=\varnothing$, each factor of $w$ acts inside the range of $\Pi_B$ for
\begin{equation}\label{eq:B}
B=KR.
\end{equation}
Consequently,
\begin{equation}\label{eq:submult}
|M_R|\le\|\bu\|^2\,\|\Pi_B\bA\Pi_B\|^{2R}\le\Bigl(\sum_{\St,I}\|\Pi_B\bA^{\St,I}\Pi_B\|\Bigr)^{2R}.
\end{equation}

\emph{The line-basis lift.} Let $\Bb$ be the set of quadruples $(z,G,E,\lambda)$, where $(z,G)$ is a state, $E$ is a set of primes disjoint from $G$, and $\lambda=(\lambda_q)_{q\in E}$ with $\lambda_q\in\Pone(\F_q)$; let $\Bb_B$ be the subset with $|E|\le B$. Let $\iota$ send the basis vector $(z,G,E,\lambda)$ to $\delta_{(z,G)}\otimes\bigotimes_{q\in E}Q_q\ket{\lambda_q}\otimes\vac^{\otimes}$. Since $\sum_\lambda Q\ket\lambda\bra\lambda Q=Q$ (so the vectors $Q_q\ket{\lambda_q}$ form a Parseval frame on $\operatorname{ran}Q_q$), the map $\iota^*$ is an isometry, so $\|\iota\|=1$. Moreover $\bra\lambda$ on $\operatorname{ran}Q$ reads off the coefficient at $\lambda$.

Define the matrix $\bM^{\St,I}$ on $\Bb$ as follows. Its entry from $\mathsf t=(z',G',E',\lambda')$ to $\mathsf s=(z,G,E,\lambda)$ is
\begin{equation}\label{eq:lift}
\AAA(s,t)\prod_{i\notin\St}(a_i+1)^{-1/2}\prod_{i\notin I}(b_i+1)^{-1/2}
\end{equation}
if $b_i\in E'$ and $\lambda'_{b_i}=[z]_{b_i}$ for $i\in I$; $b_i\notin E'$ for $i\notin I$; $\lambda_{a_i}=[z']_{a_i}$ for $i\in\St$; $E=(E'\setminus\{b_i\}_{i\in I})\cup\{a_i\}_{i\in\St}$; and $\lambda=\lambda'$ on $E\cap E'$. All other entries are $0$. Directly from \eqref{eq:split}, $\bA^{\St,I}=\iota\bM^{\St,I}\iota^*$. So if $\bM^{\St,I}_B$ is the restriction to $\Bb_B$ on both sides,
\begin{equation}\label{eq:liftnorm}
\|\Pi_B\bA^{\St,I}\Pi_B\|\le\|\bM_B^{\St,I}\|.
\end{equation}
In $\Bb$ every prime has at most one register, so that a basis vector never holds a prime twice. This is what makes damping unnecessary; compare \cite[(4.37)]{PD}.

\section{The clean part}\label{sec:clean}

\begin{lemma}\label{lem:clean}
$\|\bA^{\varnothing,\varnothing}\|\ll L^{\vartheta-A_0}+Y^{-0.1}\log Y+L^{3A_0}\ff^{-1}$.
\end{lemma}

\begin{proof}
By \eqref{eq:split}, $\bA^{\varnothing,\varnothing}$ preserves each set $E$. On a sector it is the identity on the excited registers tensored with the matrix, on states whose lists avoid $E$, of entries
\[
\AAA(s,t)\prod_i\bigl((a_i+1)(b_i+1)\bigr)^{-1/2}=(J+1)^{-K}\sqrt{m(a)m(b)}\,1_{\mathrm{good}}(s)1_{\mathrm{good}}(t)\Psi.
\]
It is enough to bound this matrix on all states, because the restriction to lists avoiding $E$ is a compression.

Let $\mathsf T$ be the operator on states with ordered lists that keeps the first $J$ entries $q_1,\dots,q_J$ of each list and replaces the last entry $a_i$ by $b_i\ne a_i$, with entries $\sqrt{m(a)m(b)}\,1_{\mathrm{good}}(s)1_{\mathrm{good}}(t)\Psi$. Pulling back functions from unordered to ordered lists with the factor $((J+1)!)^{-K/2}$ is an isometry $U$, and $U^*\mathsf TU$ is our matrix, since a joined pair is reached by $(J!)^K$ pairs of orderings. Also $\mathsf T$ is block diagonal in the shared entries, so we may fix them, hence $D$, and let $(z,b)$ and $(z',a)$ vary. Let $\mathsf T^{\mathrm{enl}}$ be $\mathsf T$ without the requirement $a_i\ne b_i$.

We have $|\det(z,z')|\ll d_0Y$ on the support of $\Psi$, and
\[
\frac{z_2'}{\tau(z')}-\frac{z_2}{\tau(z)}=\frac{\det(z,z')}{\tau(z)\tau(z')}.
\]
So after partitioning by intervals of length $d_0Y$ for $z_2/\tau(z)$, only boundedly many intervals interact. Fix a pair of intervals, and partition further by the lines $[z]_p$ at $p\mid D$. Fix a position $z_*$ in the block of some good state having $D$ as an omission product; if there is none, the block vanishes. Writing $z=hz_*+kw_{z_*}$, the common lines force $D\mid k$, so $z=hz_*+\ell Dw_{z_*}$ with $|\ell|\ll Y$. Put $\alpha=D\tau(w_{z_*})/\tau(z_*)$; then $\tau(z)/\tau(z_*)=h+\ell\alpha\asymp 1$. The lattice $\{(\ell/Y,h+\ell\alpha)\}$ has covolume $Y^{-1}$. By the first test its shortest vector has length $\lambda\ge Y^{-0.8}$, and $\lambda\ll Y^{-1/2}$ by Minkowski. In a reduced basis, the region lies in a box $\mathcal R=\{|k_1|\le A',|k_2|\le B'\}$ of integer coordinates with $A'\asymp\lambda^{-1}$, $B'\asymp Y\lambda$. Therefore, for a basis matrix $B_D$,
\begin{equation}\label{eq:box}
A'B'\asymp Y,\qquad Y^{0.1}\le A',B'\le Y^{0.9},\qquad z=B_Dk,\quad\det B_D=D,\quad\frac{\det(z,z')}{D}=\det(k,\ell).
\end{equation}
Using coordinates $(k,b)$ and $(\ell,a)$, with the integers $a,b$, the block of $\mathsf T^{\mathrm{enl}}$ has entries
\[
\frac{d_0}{D}\psi_0\Bigl(\frac aY\Bigr)\sqrt{Ym(a)}\psi_0\Bigl(\frac bY\Bigr)\sqrt{Ym(b)}1_{\mathrm{good}}1_{\mathrm{good}}\frac1Y\psi_1\Bigl(\frac{\det(k,\ell)}Y\Bigr)\int_{\T\setminus\mathcal M_1}e\bigl(\theta(\det(k,\ell)-b+a)\bigr)\,d\theta.
\]
For $\psi_0(a/Y)\ne0$ one has $Ym(a)\ll_K1$, since $V_i\gg1$. So the block is bounded multipliers applied on both sides to the operator $\mathcal E_0$ on $\ell^2(\mathcal R\times\Z)$ with the kernel formed by the last two factors. A Fourier transform in the integer variables $b,a$ diagonalizes $\mathcal E_0$, and its norm is
\[
\sup_{\theta\notin\mathcal M_1}Y^{-1}\bigl\|\bigl(\psi_1(\det(k,\ell)/Y)e(\theta\det(k,\ell))\bigr)_{k,\ell}\bigr\|.
\]
Insert $\psi_1(s)=\int\widehat{\psi_1}(v)e(vs)\,dv$. The range $|v|>L^{A_0}/2$ is negligible by rapid decay and the trivial matrix bound $O(Y)$. For $|v|\le L^{A_0}/2$ and $\xi=\theta+v/Y$, Dirichlet's theorem gives $(c,d)=1$ with $d\le\lceil Y/L^{A_0}\rceil$ and $|\xi-c/d|\le(d\lceil Y/L^{A_0}\rceil)^{-1}$, and $d>L^{A_0}$, since otherwise $\theta\in\mathcal M_1$. Up to a permutation of columns, the matrix $(e(\xi\det(k,\ell)))$ is the tensor product of $\mathsf V=(e(\xi hk))_{|h|\le A',|k|\le B'}$ and its conjugate transpose, and
\[
\|\mathsf V\|^2\ll\sum_{|h|\le 2A'}\min(B',\|h\xi\|^{-1})\ll(A'/d+1)(B'+d\log 2d).
\]
By \eqref{eq:box} the normalized norm is $\ll d^{-1}+Y^{-0.1}\log 2Y+d\log(2d)/Y\ll L^{\vartheta-A_0}+Y^{-0.1}\log Y$.

It remains to bound $\mathsf T^{\mathrm{enl}}-\mathsf T$, whose terms have $a_i=b_i$ for some $i$. For fixed $(z',a)$, weight $\sqrt{m(b)/m(a)}$ and fixed $b$, \eqref{eq:count} gives at most $16$ positions $z$ in the raw term and $O(Y)$ positions with $|\Psi|\ll L^{3A_0}/Y$ in the comparison term. The equality prescribes a prime summed with $\nu_i$, of mass at most $\Delta$. The same holds in the other direction, and so the Schur test gives the norm bound $\ll_K(1+L^{3A_0})\Delta$.
\end{proof}

\section{The dirty parts}\label{sec:dirty}

Fix $(\St,I)\ne(\varnothing,\varnothing)$ and split $\bM_B^{\St,I}=\bM^{\mathrm{raw}}-\bM^{\mathrm{comp}}$ according to the two terms in \eqref{eq:kernel}. We use the weighted Schur test with $g(z,G,E,\lambda)=\prod_{q\in G\cup E}(q+1)^{-1/2}$:
\begin{equation}\label{eq:schur}
\|\bM\|^2\le\mathrm F\cdot\mathrm{Bk},\qquad \mathrm F=\sup_{\mathsf t}\sum_{\mathsf s}|\bM(\mathsf s,\mathsf t)|\frac{g(\mathsf s)}{g(\mathsf t)},\qquad\mathrm{Bk}=\sup_{\mathsf s}\sum_{\mathsf t}|\bM(\mathsf s,\mathsf t)|\frac{g(\mathsf t)}{g(\mathsf s)}.
\end{equation}
The sets $G\cup E$ and $G'\cup E'$ of \eqref{eq:lift} differ by $\{b_i\}_{i\notin I}$ and $\{a_i\}_{i\notin\St}$, so $g(\mathsf s)/g(\mathsf t)=\prod_{i\notin\St}(a_i+1)^{1/2}\prod_{i\notin I}(b_i+1)^{-1/2}$. Hence the summands are exactly
\begin{equation}\label{eq:summands}
\mathrm F:\ \ |\Psi|\prod_i\frac1{J+1}\prod_{i\in I}\frac1{V_i}\prod_{i\notin I}\nu_i(b_i),\qquad\mathrm{Bk}:\ \ |\Psi|\prod_i\frac1{J+1}\prod_{i\in\St}\frac1{V_i}\prod_{i\notin\St}\nu_i(a_i)
\end{equation}
up to goodness indicators. In $\mathrm F$ the sum runs over the omission of $(a_i)$ from $G'$, which is an average because of the factor $(J+1)^{-K}$; over $b_i\in E'$ for $i\in I$; over $b_i$ with the mass $\nu_i$ for $i\notin I$; and over $z$. These data determine $\mathsf s$. The sum for $\mathrm{Bk}$ is the mirror image.

\begin{lemma}\label{lem:dirty}
Let $\varepsilon=B(J+1)^{-K}+B^K\ff^{-1/4}$ and suppose $\varepsilon\le K+1$. Then
\[
\mathrm F^{\mathrm{raw}}\ll_K\begin{cases}1&I=\varnothing\\\varepsilon&I\ne\varnothing\end{cases},\qquad\mathrm{Bk}^{\mathrm{raw}}\ll_K\begin{cases}1&\St=\varnothing\\\varepsilon&\St\ne\varnothing.\end{cases}
\]
Moreover $\mathrm F^{\mathrm{comp}}\ll_KL^{3A_0}$ if $I=\varnothing$ and $\mathrm F^{\mathrm{comp}}\ll_KB^KL^{3A_0}(\ff^{-1}+Y^{-0.1})$ if $I\ne\varnothing$, with the mirror statements for $\mathrm{Bk}^{\mathrm{comp}}$. Consequently
\begin{equation}\label{eq:dirtynorm}
\|\bM_B^{\St,I}\|\ll_K\varepsilon^{1/2}+B^{K}L^{3A_0}\bigl(\ff^{-1/2}+Y^{-0.05}\bigr).
\end{equation}
\end{lemma}

\begin{proof}
\emph{Raw, $I=\varnothing$.} For fixed $\mathsf t$, omission and $(b_i)$, the determinant $\det(z',z)=D(a-b)$ is fixed. By \eqref{eq:count} there are at most $16$ values of $z$, and the remaining weights sum to at most $1$.

\emph{Raw, $I\ne\varnothing$.} Fix $\mathsf t=(z',G',E',\lambda')$ and $(b_i)_{i\notin I}$, with product $T_f$. Let $i_*=\max I$, fix $p_*=b_{i_*}\in E'$, which has at most $B$ choices, and put $\lambda_*=\lambda'_{p_*}$. Let $P=\prod G'=Da$, and let $Z=\prod_{i\in I\setminus\{i_*\}}b_i$. Then
\[
j:=\det(z',z)=D(a-b)=P-Dp_*ZT_f,\qquad j\equiv P\not\equiv0\pmod{p_*},
\]
because $E'\cap G'=\varnothing$. Write $z=jw_{z'}+hz'$. The requirement $[z]_{p_*}=\lambda_*$ is impossible or fixes one residue $h\equiv h_*\pmod{p_*}$, and $h_*$ depends only on $z',P,p_*,\lambda_*$, not on $D$ or $Z$. Then $h+jr_{z'}\in[1/16,16]$ gives
\[
\Bigl\|DZT_fr_{z'}-\frac{Pr_{z'}+h_*}{p_*}\Bigr\|\le\frac{16}{p_*}\le16e^{-w_{i_*}}.
\]
If $T_f$ is not exceptional for the good state $(z',G')$, then \eqref{eq:sep} permits at most one integer $DZ$. The primes of $D$ lie in $G'$ and those of $Z$ lie in $E'$, which are disjoint. So this integer fixes $D$, hence the omission, and $Z$, hence each $b_i$. Then $j$ is fixed and \eqref{eq:count} applies. The omission has mass $(J+1)^{-K}$, and summing over $p_*$ gives the term $B(J+1)^{-K}$. The exceptional $T_f$ have mass at most $e^{-w_{i_*}/4}\le\ff^{-1/4}$, because $\prod_{i\notin I}(p_iV_i)^{-1}\ge\prod_{i\notin I}\nu_i(p_i)$, and there are at most $B^{K}$ choices of $(b_i)_{i\in I}$.

\emph{Comparison.} By \eqref{eq:kernel}, $|\Psi^{\mathrm{comp}}|\ll L^{3A_0}/Y$ with $t\ll Y$, and for fixed $D,a,b$ there are $\ll Y$ values of $z$ by \eqref{eq:count}, which gives the bound for $I=\varnothing$. If $I\ne\varnothing$, fix $\mathsf t$, the omission, the $b_i$ for $i\ne i_*$, and $p_*\in E'$. Since $D\mid\det(z',z)$, the point $z$ lies in the lattice built on $z_*=z'$, which is good, and so \eqref{eq:box} applies. Since $p_*\nmid D$, the matrix $B_D$ is invertible modulo $p_*$, and $[z]_{p_*}=\lambda_*$ becomes a nonzero linear congruence modulo $p_*$ in $k\in\mathcal R$. It has $\ll A'B'/p_*+\max(A',B')\ll Y(\ff^{-1}+Y^{-0.1})$ solutions.

\emph{Norms.} Since $(\St,I)\ne(\varnothing,\varnothing)$, at least one factor in each product $\mathrm F\cdot\mathrm{Bk}$ of \eqref{eq:schur} is small, and the other is at most $\ll_K1$ for raw terms, at most $\ll_KB^KL^{3A_0}$ for comparison terms. This gives \eqref{eq:dirtynorm}.
\end{proof}

\begin{proof}[Proof of Theorem~\ref{thm:moment}]
Take $B=KR$ as in \eqref{eq:B}. Then $B^K\le K^KL^{CK}$. Since $R(J+1)^{-K}\le1$ and $\ff\ge L^{4CK+1}$, for large $x$ we have $\varepsilon\le K+1$, and $\varepsilon^{1/2}\ll_K(R(J+1)^{-K})^{1/2}+L^{CK/2}\ff^{-1/8}$. The relations \eqref{eq:submult} and \eqref{eq:liftnorm} and Lemmas~\ref{lem:clean} and \ref{lem:dirty} give \eqref{eq:main}: since $Y\gg\ff$ and $\log\ff\le L$, each of the terms $Y^{-0.1}\log Y$, $L^{3A_0}\ff^{-1}$, $L^{CK/2}\ff^{-1/8}$ and $B^KL^{3A_0}(\ff^{-1/2}+Y^{-0.05})$ is $\ll_KL^{CK+3A_0+1}\ff^{-1/20}$.

At the parameters of \cite{LWW}, $R(J+1)^{-K}\ll L^{0.5-0.01K}$, so the right side of \eqref{eq:main} is $\ll L^{0.2-A_0}+L^{0.25-0.005K}$, which is at most $L^{-G_0}$ for large $x$.
\end{proof}

\section{The bilinear estimate}\label{sec:engine}

Fix $\nu\ne0$. Implied constants may depend on $\nu$, and $x$ is so large that all band primes exceed $|\nu|$. Write $m=s(m)r(m)$, with $s(m)$ the $Z$-smooth part. A coefficient $\alpha$ is \emph{admissible} if, on a subinterval of $(M,2M]$,
\[
\alpha_m=m^{iv}\,g_0(s(m))\,\mu(r(m))\,1_{r(m)>U},\qquad|v|\le x,
\]
for some arbitrary $g_0:\N\to\D$, and $\alpha_m=0$ otherwise. For $s(m)=1$ this is the coefficient of \cite[(4.2)]{LWW}.

\begin{theorem}\label{thm:engine}
Fix $c\ge2$, $0<\vartheta<1/2$, $0<\kappa<\kappa_0$ and $C,D_*>0$. There are a fixed $K_0$ and a fixed $C_\flat$, both independent of $\nu$ and with $K_0$ independent of $C_\flat$, with the following property. Let the bands of \S\ref{sec:amp} have any start $w_1$ with $C_\flat\log L\le w_1\le L^\kappa$, let $T$ be a $K_0$-subset of these bands, let $\xi$ be multiplicative on $A_T$ with values in $\D$, let $\gamma$ be any function on integers with values in $\D$, let $\alpha$ be admissible, and let $\beta_k$ be supported on $Z$-sifted integers in a subinterval of $(N',2N']$ with $|\beta_k|\le L^C$, where $MN'\asymp x$ and $M,N'\ge x^{1/6}$. Then
\[
\sum_{h}\gamma(h)\sum_{a\in A_T}\xi(a)\sum_{mk+\nu=ah}\alpha_m\beta_k\ll xL^{-D_*},
\]
with the implied constant and the threshold for $x$ depending only on $\nu$ and the fixed parameters.
\end{theorem}

The argument follows the plan of \cite[Propositions~4.2 and 5.3]{LWW}, with $K=K_0$, $J=\lfloor L^\kappa\rfloor$, $R=\lceil L^{\vartheta+2\kappa}\rceil$ and $Z=\exp(L^{1-\kappa})$, and with the new coefficients. We write it out in full. We relabel the bands of $T$ as $1,\dots,K_0$, while retaining the original lower cutoff $\ff=e^{w_1}$ from \S\ref{sec:amp} (so $L^{C_\flat}\le\ff\le\exp(L^\kappa)$ and every selected band prime exceeds $\ff$). They enter only through the following sizes, which hold uniformly in $T$ and in the start. Each condition on $C_\flat$ is stated where it is used, and they are collected in Remark~\ref{rem:order}.
\begin{itemize}
\item[(U1)] \emph{Primes.} Each band prime satisfies $L^{C_\flat}\le\ff<p\le e^{L^\vartheta}<Z$ and $p^2=x^{o(1)}$, and $V_i\asymp_c1$.
\item[(U2)] \emph{Scales.} On nonempty blocks $\ff\ll Y$ and $\log Y\le K_0L^\vartheta$, so $Y=o(Z)$ and $Y\le x^{1/4}$. Also $\log d_0\ll_{K_0}JL^\vartheta$, so $\log(d_0Y)/R\ll_{K_0}L^{-\kappa}$. There are $O_{K_0}(L)$ values of $Y$ and of $d_0$.
\item[(U3)] \emph{Paths.} A path of length $2R$ uses at most $K_0(J+1+2R)$ primes, so $\log S\ll_{K_0}L^{2\vartheta+2\kappa}$ for their product $S$. The logarithm of the absolute path mass is $\ll_{K_0}R\log(Rd_0Y)+R(J+1)L^\vartheta+R(J+1)\log(J+1)\ll L^{2\vartheta+3\kappa}$. Since $2\vartheta+3\kappa<1$, both are $o(L)$, and so is $R\log L$.
\item[(U4)] \emph{Normalizations.} $\sum_{p\in\Pp_i}1/(pV_i)=1$ and $\sum_{p\in\Pp_i}\nu_i(p)\le1$ exactly.
\item[(U5)] \emph{Spacing.} $w_{i+1}\ge8cw_i$. This is used only for good states below.
\end{itemize}
Here $c$ may be large: the condition $V_i<1$ of \cite{LWW} is needed only for estimates that we do not use, and no damping parameter occurs.

\emph{The input.} The only input on short sums of $\mu$ is the following, which is the case $r=1$ of \cite[Lemma~3.9(ii)]{MSTT}.

\begin{lemma}\label{lem:mstt}
Fix $0<\alpha\le1$ and $A>0$. For large $X$, every character $\chi$ of modulus $q\le(\log X)^A$, every $|t|\le X$ and every interval $I\subset[X^\alpha,2X^\alpha]$,
\[
\sum_{\ell\in I}\frac{\mu(\ell)\chi(\ell)}{\ell^{1/2+it}}\ll_{\alpha,A}X^{\alpha/2}(\log X)^{-A}.
\]
\end{lemma}

\begin{proof}
Put $\mathcal L=\log X$ and $M_t(y)=\sum_{\ell\le y}\mu(\ell)\chi(\ell)\ell^{-it}$. By partial summation in $\ell^{-1/2}$ alone it suffices to show $M_t(y)\ll y\mathcal L^{-A}$ for $X^\alpha\le y\le2X^\alpha$. Let $C_1$ be the absolute constant in the bound $1/L(w,\chi)\ll\mathcal L^{C_1}$ proved below, which does not depend on $t$, and put $T_1=\mathcal L^{A+C_1+2}$. First let $|t|\le T_1$. Let $\chi^*$ be the primitive character modulo $q^*\mid q$ that induces $\chi$. Comparing Euler products, $\mu\chi=(\mu\chi^*)*h$ with $h(m)=\chi^*(m)1_{m\mid q^\infty}$. For every $B>0$ and $v\ge1$ we have $\sum_{k\le v}\mu(k)\chi^*(k)\ll_B\sqrt q\,v(\log2v)^{-B}$: for $q^*>2$ this is \cite[Corollary~5.29, (5.80)]{IK}, whose implied constant is ineffective; for $q^*=1$ it follows from $\sum_{k\le v}\mu(k)\ll v\exp(-c\sqrt{\log v})$ for $v\ge2$ \cite[(6.17)]{MV}; and no character modulo $2$ is primitive. Let $X^{\alpha/2}\le u\le2X^\alpha$, so that $\log u\asymp_\alpha\mathcal L$. Apply this bound with $v=u/m$ for $m\le u^{1/2}$, and the trivial bound for $m>u^{1/2}$. Since $q\le\mathcal L^A$, $\sum_{m\mid q^\infty}m^{-1}=q/\varphi(q)\ll\log\mathcal L$ and $\sum_{m\mid q^\infty,\,m>u^{1/2}}m^{-1}\le u^{-1/4}\prod_{p\mid q}(1-p^{-1/2})^{-1}\le u^{-1/4}q^2$, this gives $\sum_{\ell\le u}\mu(\ell)\chi(\ell)\ll_{\alpha,A,B}u\mathcal L^{A-B}$. Partial summation in $\ell^{-it}$, with the trivial bound for $u<X^{\alpha/2}$, now gives $M_t(y)\ll(1+|t|)y\mathcal L^{A-B}+|t|X^{\alpha/2}$, which is $\ll y\mathcal L^{-A}$ on taking $B=3A+C_1+2$.

Now let $T_1<|t|\le X$, and put $\delta^{-1}=10.5\log(q+2)+61.5(\log3X)^{2/3}(\log\log3X)^{1/3}$. Write $w=\sigma+i\tau$. By \cite[Theorem~1.1]{Khale}, which is stated for every Dirichlet character of modulus at least $3$, primitive or not, $L(w,\chi)\ne0$ for $\sigma\ge1-\delta$, $10\le|\tau|\le3X$; for $q\le2$ apply it to the principal character modulo $3$. In this region $L(w,\chi)\ll\mathcal L^2$. For $\sigma\ge1$ let $N=q(|\tau|+2)$; since $\sum_{n\le u}\chi(n)=m_\chi u+O(q)$ with $|m_\chi|\le1$, partial summation gives $L(w,\chi)=\sum_{n\le N}\chi(n)n^{-w}+m_\chi N^{1-w}/(w-1)+O(q|w|\sigma^{-1}N^{-\sigma})\ll\log N$. For $\sigma\le1$ write $L(w,\chi)=q^{-w}\sum_{a\le q}\chi(a)\zeta(w,a/q)$, and use $|\zeta(w,u)-u^{-w}|\le76.2|\tau|^{4.45(1-\sigma)^{3/2}}(\log|\tau|)^{2/3}$ for $0<u\le1$ from \cite[Theorem~1]{Ford} and conjugation, together with $|\tau|^{\delta^{3/2}}\ll1$ and $q^{\delta}\ll1$.

Fix $\tau$ with $11\le|\tau|\le2X$ and let $w_0=1+\delta/4+i\tau$. On the disc $|w-w_0|\le\delta$ the function $\log L(w,\chi)$ is analytic, its real part is at most $2\log\mathcal L+O(1)$, and $|\log L(w_0,\chi)|\le\log\zeta(1+\delta/4)\ll\log\mathcal L$. By the Borel--Carath\'eodory theorem, $|\log L(w,\chi)|\ll\log\mathcal L$ for $|w-w_0|\le\delta/2$. With the Euler product for $\sigma\ge1+\delta/4$ this gives $1/L(w,\chi)\ll\mathcal L^{C_1}$ for $\sigma\ge1-\delta/4$, with $C_1$ absolute.

Let $T=\mathcal L^{A+C_1+1}$ and $c_0=1+1/\log y$. By \cite[Corollary~5.3]{MV},
\[
M_t(y)=\frac1{2\pi i}\int_{c_0-iT}^{c_0+iT}\frac{y^s}{s\,L(s+it,\chi)}\,ds+O\Bigl(\frac{y\mathcal L}T\Bigr).
\]
Move the line to $\Re s=1-\delta/4$. On the contour $11\le|\Im s+t|\le2X$, since $|t|>T_1\ge T+11$, and no pole is crossed. So $M_t(y)\ll y\mathcal L^{C_1}/T+\mathcal L^{C_1+1}y^{1-\delta/4}$. Finally $\delta\gg_A\mathcal L^{-2/3}(\log\mathcal L)^{-1/3}$, so $y^{-\delta/4}\ll\exp(-c_{\alpha,A}(\mathcal L/\log\mathcal L)^{1/3})$.
\end{proof}

\begin{lemma}\label{lem:mellin}
Fix $\delta,B,C>0$. If $x^\delta\le D\le2x$, $I\subset[D,2D]$ is an interval and $\chi$ is a character of modulus at most $L^B$, then for every $A>0$
\[
\sup_{|t|\le x^C}\Bigl|\sum_{d\in I}\mu(d)R_Z(d)\chi(d)d^{it}\Bigr|\ll_{A,B,C,\delta}DL^{-A}.
\]
\end{lemma}

\begin{proof}
Let $x^{\delta/2}\le H\le2x$ and fix $R_1>\max(1,2(C+1)/\delta)$. Lemma~\ref{lem:mstt} with $X=H^{R_1}$, $\alpha=1/R_1$ and $t$ replaced by $-t$ covers $|t|\le x^C$, and $\log X\asymp L$. Partial summation in $\ell^{1/2}$ alone gives $\sum_{\ell\in I'}\mu(\ell)\chi(\ell)\ell^{it}\ll HL^{-A-1}$ for every interval $I'\subset[H,2H]$. Now $\mu R_Z=\mu*1_{P^+(\cdot)\le Z}$, as one checks on prime powers, so the sum in question is $\sum_{P^+(a)\le Z}\chi(a)a^{it}\sum_{k\in I/a}\mu(k)\chi(k)k^{it}$. The terms $a\le D^{1/2}$ are covered by the last bound with $H=D/a$, since $\sum_{P^+(a)\le Z}1/a\ll L$. For $a>D^{1/2}$ the trivial bound and Rankin's trick with exponent $1/\log Z$ give $\ll DL\exp(-c_\delta L^\kappa)$.
\end{proof}

\emph{Cauchy's inequality.} Split $a$ with the smooth cutoff $\psi_0(a/Y)$. For the part $T_Y$ with $a\asymp Y$, Cauchy's inequality in $h$ gives $|T_Y|^2\ll(x/Y)Q_Y^\xi$, where
\[
Q_Y^\xi=\prod_iV_i^{-2}\sum_{a,b}\xi(a)\bar\xi(b)\psi_0\Bigl(\frac aY\Bigr)\psi_0\Bigl(\frac bY\Bigr)\sum_{\frac{mk+\nu}a=\frac{rs+\nu}b\in\N}\alpha_m\bar\alpha_r\beta_k\bar\beta_s.
\]
It suffices to prove $Q_Y^\xi\ll XYL^{-2D_*-4}$ with $X=MN'$. This is the only place where $\gamma$ occurs, so that $\gamma$ is removed completely.

The pairs with $(a,b)>1$ are removed absolutely. For $\ell\asymp Y$ a product of band primes one has $\sum_{h\ll X/Y}\tau(\ell h-\nu)^2\ll(X/Y)L^3$. Indeed $\tau^2\le\tau_4$, and deleting a largest factor from each ordered four-factor decomposition of $n$ leaves a divisor $d\ll X^{3/4}$ of $n$, with at most $4\tau_3(d)$ choices. If $d\mid\ell h-\nu$ then $(d,\ell)\mid\nu$, so $(d,\ell)=1$, and the sum is $\ll\sum_{d\ll X^{3/4}}\tau_3(d)(X/(Yd)+1)\ll(X/Y)L^3$. By Cauchy's inequality, for fixed $a,b$ the sum over $h$ of the absolute values is $\ll(X/Y)L^{2C+3}$. There are $\ll Y^2\sum_{p\in\bigcup_i\Pp_i}p^{-2}\ll Y^2\ff^{-1}$ pairs $a,b\asymp Y$ with a common prime, so these pairs contribute $\ll XYL^{2C+3}\ff^{-1}$. For $(a,b)=1$ the condition on the inner sum is equivalent, on reducing modulo $a$ and $b$, to $t:=bmk-ars=\nu(a-b)$, and here $t\ne0$. Put
\begin{gather*}
\mathcal M_\nu=\{\theta\in\T:-\nu\theta\in\mathcal M_1\},\qquad\psi_\nu(u)=\psi_1(-u/\nu),\\
H_\nu(t;a,b)=\psi_\nu\Bigl(\frac tY\Bigr)\int_{\mathcal M_\nu}e\bigl(\theta(t-\nu(a-b))\bigr)\,d\theta,
\end{gather*}
let $Q_Y^{\xi,\mathrm{maj}}$ be the sum over all $a,b$ of $\prod_iV_i^{-2}\xi(a)\bar\xi(b)\psi_0(a/Y)\psi_0(b/Y)\alpha_m\bar\alpha_r\beta_k\bar\beta_sH_\nu(bmk-ars;a,b)$, and for $(a,b)=1$ put
\[
\mathcal D(a,b)=\psi_0\Bigl(\frac aY\Bigr)\psi_0\Bigl(\frac bY\Bigr)\sum_{m,k,r,s}\alpha_m\bar\alpha_r\beta_k\bar\beta_s\bigl\{1_{t=\nu(a-b)}-H_\nu(t;a,b)\bigr\},\qquad t=bmk-ars.
\]
On the raw term $|t/(\nu Y)|\le4$, so that $\psi_\nu(t/Y)=1$ there. In the comparison term the cutoff gives $|bk'-a\ell'|\ll|\nu|Y$ for $k'=mk$, $\ell'=rs$. Since $a,b\asymp Y$, each $k'$ allows $O(|\nu|)$ values of $\ell'$ and conversely, so $2\tau(k')\tau(\ell')\le\tau(k')^2+\tau(\ell')^2$ gives $\sum\tau(k')\tau(\ell')\ll XL^3$. Moreover $|H_\nu|\le|\mathcal M_\nu|=|\mathcal M_1|\ll L^{3A_0}/Y$. So the comparison terms over all $a,b$ have absolute sum $\ll XYL^{2C+3+3A_0}$, and those with $(a,b)>1$ have absolute sum $\ll XYL^{2C+3+3A_0}\ff^{-1}$. Hence, also using the bound above for the raw terms,
\begin{equation}\label{eq:split-maj}
Q_Y^\xi=Q_Y^{\xi,\mathrm{maj}}+\prod_iV_i^{-2}\sum_{(a,b)=1}\xi(a)\bar\xi(b)\mathcal D(a,b)+O\bigl(XYL^{2C+3+3A_0}\ff^{-1}\bigr),
\end{equation}
and $\sum_{a,b}|\mathcal D(a,b)|\ll XYL^{2C+3+3A_0}$.

\emph{The coefficient $\xi$.} Let $\sigma=(\sigma_p)_p$ be independent, with $|\sigma_p|=1$ and $\mathbb E\sigma_p=\xi(p)$, which is possible because every point of $\D$ is the mean of two points on the circle. Put $\sigma(a)=\prod_{p\mid a}\sigma_p$. For $(a,b)=1$ one has $\mathbb E\,\sigma(a)\bar\sigma(b)=\xi(a)\bar\xi(b)$. So the sum over $(a,b)=1$ in \eqref{eq:split-maj} is the mean over $\sigma$ of the same sum with coefficient $\sigma(a)\bar\sigma(b)$, and it is enough to treat a fixed unimodular $\sigma$ uniformly.

\emph{Positions.} Let $P=(u,v)^T$ have coprime $u,v\ge1$, and let $g=\bigl(\begin{smallmatrix}u&c\\v&d\end{smallmatrix}\bigr)\in\mathrm{SL}_2(\Z)$ with $0\le c<u$. Put $r=c/u$, $E=\mathrm{diag}(1,-\nu)$, $\tau(z)=z_1-\nu rz_2$, and $\mathcal C=\{z\in\Z^2\text{ primitive}:(z_1,\nu)=1\}$. For primitive $Q$ with $Q_1>0$ choose integers $c_Q,d_Q$ with $Q_1d_Q-Q_2c_Q=1$, and put $r_Q=-\nu c_Q/Q_1$ modulo $1$; another choice changes this by an integer. This is the ratio of \cite[(4.19), (4.26)]{LWW} at $\nu=2$.

\begin{lemma}\label{lem:positions}
\textup{(i)} The map $z\mapsto gEz$ is a bijection from $\mathcal C$ onto the primitive $Q$ with $\nu\mid\det(P,Q)$. For $z\in\mathcal C$ and primitive $Q$, one has $\nu\mid\det(gEz,Q)$ if and only if $Q\in gE\mathcal C$.

\textup{(ii)} $\det(gEz,gEz')=-\nu\det(z,z')$, $(gEz)_1=u\tau(z)$ and $(gEz)_2=v\tau(z)-\nu z_2/u$.

\textup{(iii)} If $z\in\mathcal C$, $(gEz)_1>0$ and $\det(z,w)=1$, then $r_{gEz}\equiv\tau(w)/\tau(z)\pmod1$. In particular $r_P=-\nu r$.

\textup{(iv)} For a prime $p\nmid\nu$ and primitive $z$, $p\mid(gEz)_1$ if and only if $[z]_p=\ell_p(g)$, where $\ell_p(g)=\ker(u,-\nu c)$. Each line in $\Pone(\F_p)$ equals $\ell_p(g_0)$ for exactly $p(p-1)$ matrices $g_0\in\mathrm{SL}_2(\F_p)$.

\textup{(v)} Let $\Psi_\nu$ be the kernel \eqref{eq:kernel} with $1_{t=\nu(a-b)}$, $\psi_\nu$ and $\mathcal M_\nu$, $e(\theta(t-\nu(a-b)))$ in place of $1_{t=b-a}$, $\psi_1$ and $\mathcal M_1$, $e(\theta(t-b+a))$. If $(D,\nu)=1$ and $Q,Q'$ are primitive, then $\Psi_\nu(Q,Q';D,a,b)$ and each of its two terms vanish unless $\nu\mid\det(Q,Q')$. For $z,z'$ primitive with $gEz,gEz'$ primitive,
\begin{equation}\label{eq:kernelnu}
\Psi_\nu(gEz,gEz';D,a,b)=\Psi(z,z';D,a,b),
\end{equation}
and the same holds separately for the raw and the comparison term.
\end{lemma}

\begin{proof}
For (i), let $g^{-1}Q=(x,y)^T$, which is primitive. Then $\det(P,Q)=\det(e_1,g^{-1}Q)=y$. If $\nu\mid y$, then $(x,\nu)=1$, and $Q=gEz$ for the primitive $z=(x,-y/\nu)^T\in\mathcal C$. Conversely $gEz$ is primitive for $z\in\mathcal C$, since $\gcd(z_1,\nu z_2)=1$. Finally $\det(gEz,Q)=z_1y+\nu z_2x\equiv z_1y\pmod\nu$. Part (ii) is direct, with $d=rv+1/u$. For (iii), put $Q=gEz$. Then $\det(Q,gEw)=-\nu$ by (ii), so $\det(Q,gEw+\nu(c_Q,d_Q)^T)=0$ and $gEw=-\nu(c_Q,d_Q)^T+hQ$ with $h\in\Z$. Taking first coordinates and dividing by $Q_1=u\tau(z)$ gives the claim. For (iv), $(gEz)_1=uz_1-\nu cz_2$, and $(u,-\nu c)$ is nonzero modulo $p$. Each nonzero first row $(u,c)$ has $p$ completions, multiplication of the second entry by $-\nu$ permutes the nonzero rows, and a line is the kernel of $p-1$ of them. For (v), the set $\mathcal M_\nu$ is invariant under translation by $1/\nu$, so $\int_{\mathcal M_\nu}e(\theta n)\,d\theta=0$ for $\nu\nmid n$. Since $\theta\mapsto-\nu\theta$ preserves Lebesgue measure on $\T$, for $n=-\nu n'$ this integral equals $\int_{\mathcal M_1}e(\phi n')\,d\phi$. If $Q=gEz$ and $Q'=gEz'$, then $D\mid\det(Q,Q')$ if and only if $D\mid\det(z,z')$, and $t=\det(Q,Q')/D=-\nu t'$ with $t'=\det(z,z')/D$. Now $t=\nu(a-b)$ if and only if $t'=b-a$, $\psi_\nu(t/Y)=\psi_1(t'/Y)$, and $t-\nu(a-b)=-\nu(t'-b+a)$.
\end{proof}

So $\tau$ is a real linear form of the shape in \S\ref{sec:moment}, with $\varrho=\nu r$. Part (i) says that nonvanishing edges keep a path inside $gE\mathcal C$. This replaces the map $T$ of \cite[\S4.2]{LWW}: the parity conjugacy is not needed, and the shift enters only through $\varrho$ and the constants.

\emph{States and the operator.} Let $\Wp=[d_0YM,16d_0YM]\times[N',2N']$. A state is a pair $(P,G)$ with $P\in\Wp$ primitive and $G=(G_1,\dots,G_{K_0})$, where $G_i\subset\Pp_i$ has exactly $J+1$ elements, all dividing $P_1$. We use the terms joined, $D,a,b$ of \S\ref{sec:moment} for lists, and put $C_*=C_G$, which is constant. For joined $(P,G),(Q,G')$ let
\[
\mathcal K\bigl((P,G),(Q,G')\bigr)=\prod_i\frac1{V_i(J+1)}\Psi_\nu(P,Q;D,a,b),
\]
and $\mathcal K=0$ otherwise. Write $\mathcal K=\mathcal K^{\mathrm{raw}}-\mathcal K^{\mathrm{comp}}$ according to the two terms. Call $(P,G)$ \emph{good} if the two tests of \S\ref{sec:moment} hold at $r_P$ with lists $G$, and put $\mathcal A=1_{\mathrm{good}}\mathcal K1_{\mathrm{good}}$. Let $\langle f,h\rangle_*=C_*^2\sum_{(P,G)}f(P,G)\overline{h(P,G)}$. Adjoints for it are conjugate transposes.

\emph{Endpoints.} Define
\begin{equation}\label{eq:endpoint}
f_\sigma(P,G)=\bar\sigma\bigl(\textstyle\prod G\bigr)\,\alpha_{P_1/\prod G}\,\bar\beta_{P_2},
\end{equation}
where $\alpha$ vanishes off the integers. A joined pair with $P=(Dbm,s)^T$, $Q=(Dar,k)^T$ and products $Db$, $Da$ has
\[
f_\sigma(P,G)\overline{f_\sigma(Q,G')}=\sigma(a)\bar\sigma(b)\,|\sigma(D)|^2\,\alpha_m\bar\alpha_r\beta_k\bar\beta_s=\sigma(a)\bar\sigma(b)\,\alpha_m\bar\alpha_r\beta_k\bar\beta_s,
\]
and $\det(P,Q)/D=t$. Pairs of such states correspond bijectively to the data $D$-list, $a,b,m,k,r,s$, also when $m$ has band prime factors, and $P,Q\in\Wp$ holds automatically on the support of $\psi_0$ and $\alpha,\beta$. The operator thus does not see $\sigma$: it is conjugated by a diagonal unitary, which we have moved to the endpoints. Also $\sup|f_\sigma|\le L^C$, and since $(J+1)!\sum_{G_i}\prod_{p\in G_i}p^{-1}\le V_i^{J+1}$,
\begin{equation}\label{eq:fnorm}
\|f_\sigma\|_*^2\ll L^{2C}N'\,C_*^2\sum_G\frac{d_0YM}{\prod G}\ll d_0YMN'L^{2C}.
\end{equation}

\emph{Primitivity and $t=0$.} Let $(a,b)=1$ and $t\ne0$. Since $k,s$ are $Z$-sifted and all prime factors of $Dab$ lie below $Z$, a prime dividing both $Dbm$ and $s$ exceeds $Z$ and divides $(m,s)$, hence divides $t$. As $|t|\ll|\nu|Y=o(Z)$, this is impossible, so $P$ is primitive; likewise $Q$. So all raw terms are at primitive positions. In the comparison term $t=0$ can occur, namely when $mk=a\ell$, $rs=b\ell$. There $\sum_\ell\tau(a\ell)\tau(b\ell)\le4^{K_0}\sum_{\ell\ll X/Y}\tau(\ell)^2\ll(X/Y)L^3$, there are $O(Y^2)$ pairs $a,b$, and $|H_\nu|\ll L^{3A_0}/Y$. So these terms have total size $\ll XL^{2C+3+3A_0}\ll XYL^{2C+3+3A_0}\ff^{-1}$, since $Y\gg\ff$. The kernel $\mathcal K$ keeps its entries with $t=0$, so the moment calculation below does not see this. We use the bound only when comparing $\langle f_\sigma,\mathcal Kf_\sigma\rangle_*$ with the sum of the $\mathcal D(a,b)$, once on each side, since positions with $t=0$ need not be primitive. Only roughness of $k$ and $s$ has been used.

\emph{Good states.} Fix a list $G$ and let $r'\in\T$ vary in place of $r_P$. Multiplication by a nonzero integer preserves the measure on $\T$. So the first test fails on a set of measure at most $(J+1)^{K_0}Y^{0.2}\cdot2Y^{-0.7}=2(J+1)^{K_0}Y^{-1/2}$. We require $C_\flat\ge30\kappa K_0+1$. Then $(J+1)^{K_0}\ll_{K_0}L^{\kappa K_0}\le\ff^{1/30}$, and since $Y\gg\ff$ this measure is $\ll_{K_0}\ff^{-1/3}$. For the second test, fix $I$ and $T_f$. The number of integers $DZ$ satisfies
\[
\log\#\{DZ\}\le K_0\log(J+1)+\sum_{i<i_*}cw_i\le K_0\log(J+1)+\frac{c\,w_{i_*}}{8c-1}\le\frac{w_{i_*}}6
\]
for large $x$, by (U5), since $c/(8c-1)\le2/15$ and $K_0\log(J+1)\le K_0(\kappa\log L+1)\le w_{i_*}/30$; the last step uses $w_{i_*}\ge C_\flat\log L$ and the condition on $C_\flat$. Each pair fails on a set of measure at most $200e^{-w_{i_*}}$, so the failing weight has mean at most $200e^{-2w_{i_*}/3}$, and it exceeds $e^{-w_{i_*}/4}$ on a set of measure at most $200e^{-5w_{i_*}/12}\le200\ff^{-5/12}$. Hence, on summing over the $2^{K_0}$ sets $I$,
\begin{equation}\label{eq:badmeasure}
\mathrm{meas}\{r'\in\T:\ \text{a test fails for }G\text{ at }r'\}\ll_{K_0}\ff^{-1/3}.
\end{equation}

\emph{The real root.} For real $s\in[1,16]$, $t_0\in[1,2]$, $r\in[0,1)$ let $u=d_0YMs$, $v=N't_0$, $g=\bigl(\begin{smallmatrix}u&ur\\v&rv+1/u\end{smallmatrix}\bigr)$ and $\varrho=\nu r$. Then Lemma~\ref{lem:positions}(ii) still holds. Let $\Zz=\{z\in\mathcal C:|z|\le C_{\mathrm{pos}}Rd_0Y,\ gEz\in\Wp\}$. Here $e_1\in\Zz$, and $1/16\le\tau(z')/\tau(z)\le16$ on $\Zz$ by (ii). So Theorem~\ref{thm:moment} applies to this $\Zz$. Let $M_R^{(G)}(s,t_0,r)=\langle\bu_G,(\bA\bA^*)^R\bu_G\rangle$, where $\bu_G$ is the term of $\bu$ with list $G$.

We now fix $C_{\mathrm{pos}}$. On an edge the kernel support gives $|\det(z,z')|\ll d_0Y$. By the identity $z_2'/\tau(z')-z_2/\tau(z)=\det(z,z')/(\tau(z)\tau(z'))$, a path from $e_1$ of length at most $2R$ has $|z_2|\ll Rd_0Y$, and then $|z_1|=|\tau(z)+\nu rz_2|\ll|\nu|Rd_0Y$. We choose $C_{\mathrm{pos}}$, depending on $\nu$ and the support of $\psi_1$, so large that the size condition never binds on such paths.

\begin{lemma}\label{lem:root}
Let $c_1=1/4000$. For large $x$,
\begin{multline}\label{eq:rootmoment}
\sum_{(P,G)}C_*^2\bigl[(\mathcal A\mathcal A^*)^R\bigr]_{(P,G),(P,G)}\\
=\frac{d_0YMN'}{\zeta(2)}\int_1^{16}\!\!\int_1^2\!\!\int_0^1\sum_GM_R^{(G)}(s,t_0,r)\,dr\,dt_0\,ds+O\bigl(d_0YMN'x^{-c_1}\bigr).
\end{multline}
Moreover, for each of $\mathcal K^{\mathrm{raw}},\mathcal K^{\mathrm{comp}}$,
\begin{multline}\label{eq:rootedge}
C_*^2\sum_{(P,G),(Q,G')}\bigl|\mathcal K^{\mathrm{raw/comp}}\bigl((P,G),(Q,G')\bigr)\bigr|\,\bigl(1-1_{\mathrm{good}}(P,G)1_{\mathrm{good}}(Q,G')\bigr)\\
\ll d_0YMN'\bigl(L^{3A_0}\ff^{-1/3}+x^{-c_1}\bigr).
\end{multline}
\end{lemma}

\begin{proof}
A \emph{path} is a sequence $\mathfrak p=((z_j,G_j))_{0\le j\le n}$ with $z_0=e_1$, $z_j\in\mathcal C$, $|z_j|\le C_{\mathrm{pos}}Rd_0Y$ and consecutive lists joined. Let $w(\mathfrak p)$ be the product of the factors $\prod_i(V_i(J+1))^{-1}\Psi(z_j,z_{j+1};D_j,a_j,b_j)$, with the transposed kernel at the steps that come from an adjoint. It depends only on $\mathfrak p$. Let $S(\mathfrak p)$ be the set of primes in the lists. Call $\mathfrak p$ \emph{coherent} if for each $p\in S(\mathfrak p)$ the lines $[z_j]_p$ with $p\in G_j$ coincide, with common value $\lambda_p(\mathfrak p)$. Choose $w_j$ with $\det(z_j,w_j)=1$ and let $\rho_j(r)=\tau(w_j)/\tau(z_j)$. Let $\mathcal V(\mathfrak p)\subset[1,16]\times[1,2]\times[0,1)$ be the set of $(s,t_0,r)$ at which $gEz_j\in\Wp$ and $(z_j,G_j)$ is good at $\rho_j(r)$, for all $j$.

Take first closed paths, with $n=2R$, $z_{2R}=e_1$ and $G_{2R}=G_0=G$. Directly from the definition in \S\ref{sec:moment} and the independence of the $\ell_p$, as in Lemma~\ref{lem:vacuum},
\begin{equation}\label{eq:modelpath}
M_R^{(G)}(s,t_0,r)=C_*^2\sum_{\mathfrak p}w(\mathfrak p)\,1_{\mathcal V(\mathfrak p)}(s,t_0,r)\prod_{p\in S(\mathfrak p)}\frac1{p+1},
\end{equation}
over coherent closed paths with $G_0=G$. Now let $P=(u,v)^T\in\Wp$ be a primitive integer vector, with $g,r=c/u$ as in Lemma~\ref{lem:positions}. The real root at $(u,v,c/u)$ has the same $g$. By parts (i) and (v) of that lemma, a nonvanishing closed path at $P$ has positions $P_j=gEz_j$ with unique $z_j\in\mathcal C$, $z_0=e_1$, and the path bound applies. By (v) its weight is $w(\mathfrak p)$. By (iv) the divisibility conditions on the lists say exactly that $\ell_p(g)=[z_j]_p$ for $p\in G_j$. No further congruence condition on $g$ is required. By (iii) the goodness of $(P_j,G_j)$ is the goodness of $(z_j,G_j)$ at $\rho_j(c/u)$. Therefore
\begin{equation}\label{eq:arithpath}
\sum_{(P,G)}C_*^2\bigl[(\mathcal A\mathcal A^*)^R\bigr]_{(P,G),(P,G)}=C_*^2\sum_{\mathfrak p}w(\mathfrak p)\,N(\mathfrak p),
\end{equation}
over all coherent closed paths, where $N(\mathfrak p)$ is the number of coprime $(u,v)$ with $(u/(d_0YM),v/N',c/u)\in\mathcal V(\mathfrak p)$ and $\ell_p(g)=\lambda_p(\mathfrak p)$ for all $p\in S(\mathfrak p)$.

Let $S=\prod_{p\in S(\mathfrak p)}p$, which is squarefree and prime to $\nu$. By (U3), $\log S=o(L)$. Sum Lemma~\ref{lem:rootcount}, with $A=d_0YM$ and $B=N'$, over the $\prod_{p\mid S}p(p-1)\le S^2$ classes $g_0$ modulo $S$ with $\ell_p(g_0)=\lambda_p$. Since $\prod_{p\mid S}p(p-1)/|\mathrm{SL}_2(\Z/S\Z)|=\prod_{p\mid S}(p+1)^{-1}$ by Lemma~\ref{lem:positions}(iv), for intervals $I_1\subset[1,16]$, $I_2\subset[1,2]$, $I_3\subset[0,1)$ the number of such $(u,v)$ with $(u/(d_0YM),v/N',c/u)\in I_1\times I_2\times I_3$ is
\[
\frac{d_0YMN'|I_1||I_2||I_3|}{\zeta(2)}\prod_{p\mid S}\frac1{p+1}+O\bigl(d_0YMN'S^4x^{-1/600}\bigr),
\]
since $\min(d_0YM,N')\ge x^{1/6}$.

Next, $\mathcal V(\mathfrak p)$ has few boundaries. By Lemma~\ref{lem:positions}(ii), with $\tau_j=\tau(z_j)$, the position conditions have the boundaries $s\tau_j\in\{1,16\}$ and $t_0\tau_j-\nu(z_j)_2/(d_0YMN's)\in\{1,2\}$. On the relevant region $\tau_j\in[1/16,16]$, and this is the derivative in $s$ and in $t_0$ respectively. All other first derivatives are $\ll|\nu||z_j|=e^{o(L)}$. The tests depend only on $r$. On the interval of $r$ with $\tau_j\in[1/16,16]$ the function $\rho_j$ is monotone with $\rho_j'=-\nu/\tau_j^2$, and the tests involve $e^{o(L)}$ integer multipliers of size $e^{o(L)}$. So the indicator of goodness, and of its failure, has $e^{o(L)}$ boundary values of $r$. Partition the box into cubes of side $x^{-1/3600}$. The cubes that meet a boundary have total volume $x^{-1/3600+o(1)}$. On the others $1_{\mathcal V(\mathfrak p)}$ is constant. Applying the count on each of the $O(x^{1/1200})$ cubes, which also bounds the number of $(u,v)$ in the cubes that meet a boundary, gives
\[
N(\mathfrak p)=\frac{d_0YMN'}{\zeta(2)}\prod_{p\in S(\mathfrak p)}\frac1{p+1}\int1_{\mathcal V(\mathfrak p)}+O\bigl(d_0YMN'x^{-1/3600+o(1)}\bigr).
\]
By (U3) the absolute mass satisfies $C_*^2\sum_{\mathfrak p}|w(\mathfrak p)|=e^{o(L)}$. Together with \eqref{eq:modelpath} and \eqref{eq:arithpath}, this proves \eqref{eq:rootmoment}.

For \eqref{eq:rootedge} use the same argument with paths of length $n=1$, rooted at the failing state, and with $|\Psi^{\mathrm{raw}}|$ or $|\Psi^{\mathrm{comp}}|$ in place of $\Psi$. The case in which $(Q,G')$ fails follows by interchanging the two states, since only the bounds $|\psi_1|\ll1$, $|\mathcal M_1|\ll L^{3A_0}/Y$ and the support of $\psi_1$ are used. The count gives the error $x^{-c_1}$, and it remains to bound the model mass, with the root failing:
\begin{multline*}
C_*^2\sum_G\prod_{p\in G}\frac1{p+1}\cdot\frac1{(J+1)^{K_0}}\sum_{\mathrm{omission}}\ \sum_{(a_i)}\prod_i\frac1{V_i(a_i+1)}\\
\times\iiint\sum_{z\in\Zz}|\Psi^{\mathrm{raw/comp}}(e_1,z;D,a,b)|\,1_{(e_1,G)\text{ bad at }-\nu r}\,dr\,dt_0\,ds.
\end{multline*}
For $z\in\Zz$ the determinant $\det(e_1,z)=z_2$ is fixed in the raw term and takes $O(Y)$ values, with $|\Psi|\ll L^{3A_0}/Y$, in the comparison term. So by \eqref{eq:count} the sum over $z$ is $\ll1$, respectively $\ll L^{3A_0}$. The map $r\mapsto-\nu r$ preserves the measure on $\T$, so the integral of the indicator is $\ll \ff^{-1/3}$ by \eqref{eq:badmeasure}. The omission is an average, the sum over $(a_i)$ is at most $1$ by (U4), and the sum over $G$ is $\|\bu\|^2\le1$ by Lemma~\ref{lem:vacuum}.
\end{proof}

\emph{The moment.} The bound \eqref{eq:submult} uses only that the start vector lies in the sector $E=\varnothing$. Therefore $M_R^{(G)}\le\|\bu_G\|^2\|\Pi_B\bA\Pi_B\|^{2R}$ for each $G$, and $\sum_G\|\bu_G\|^2=\|\bu\|^2\le1$ by Lemma~\ref{lem:vacuum}. So $\sum_GM_R^{(G)}$ obeys the bound of Theorem~\ref{thm:moment}. Given $E_*>0$, take $A_0>E_*+1$ and $K_0\ge(2E_*+2)/\kappa$, and apply the theorem with $C=1$, which is possible since $R\le L$. Then $R(J+1)^{-K_0}\ll L^{-2E_*-1}$. We require $C_\flat\ge20(K_0+3A_0+E_*+2)$. Then $\ff\ge L^{4K_0+1}$, and the third term of \eqref{eq:main}, which is $L^{K_0+3A_0+1}\ff^{-1/20}$, is at most $L^{-E_*-1}$. So $\sum_GM_R^{(G)}\le L^{-2RE_*}$ for large $x$. The choice of $K_0$ is made here; earlier implied constants may depend on $K_0$. Since $R\log L=o(L)$, the error in \eqref{eq:rootmoment} is smaller than $d_0YMN'L^{-2RE_*}$, so
\begin{equation}\label{eq:momentar}
\sum_{(P,G)}C_*^2\bigl[(\mathcal A\mathcal A^*)^R\bigr]_{(P,G),(P,G)}\ll d_0YMN'L^{-2RE_*}.
\end{equation}

\emph{Moments to pairings.} Partition the positions by the intervals $I_j$ of length $1/(d_0YM^2)$ for $P_2/P_1$. An edge has $|P_2/P_1-Q_2/Q_1|=|\det(P,Q)|/(P_1Q_1)\ll|\nu|/(d_0YM^2)$, so it meets $O(|\nu|)$ intervals. Each interval contains $O(d_0Y)$ primitive positions: for $P,Q$ in one interval $\det(P,Q)\ll d_0Y$, and two solutions $Q$ of one equation $\det(P,Q)=j$ differ by a multiple of $P$, which leaves $O(1)$ of them since $P_1,Q_1\asymp d_0YM$. Let $f_j$ be the restriction of $f_\sigma$ to $I_j$, let $h_j$ be its restriction to the intervals that can interact with $I_j$, and put $\mathcal B=\mathcal A\mathcal A^*$. Let $\mathrm{tr}_j=\sum_{(P,G),\,P\in I_j}[\mathcal B^R]_{(P,G),(P,G)}$. The matrix $\mathcal B^R$ restricted to the states over $I_j$ is positive semidefinite, with trace $\mathrm{tr}_j$, so its largest eigenvalue is at most $\mathrm{tr}_j$. As $P_1\le x^2$ has $O(L)$ prime factors, there are $\#_j\ll d_0YL^{O(K_0J)}$ states over $I_j$, and
\[
\langle f_j,\mathcal B^Rf_j\rangle_*\le C_*^2\,\mathrm{tr}_j\,\#_j\,(\sup|f_\sigma|)^2.
\]
By the spectral decomposition of $\mathcal B$ and H\"older's inequality,
\[
\|\mathcal A^*f_j\|_*^2=\langle f_j,\mathcal Bf_j\rangle_*\le\|f_j\|_*^{2-2/R}\langle f_j,\mathcal B^Rf_j\rangle_*^{1/R},
\]
so that $|\langle f_j,\mathcal Ah_j\rangle_*|\le\|h_j\|_*\|f_j\|_*^{1-1/R}\langle f_j,\mathcal B^Rf_j\rangle_*^{1/(2R)}$.
Summing over $j$ with H\"older's inequality for the exponents $2$, $2R/(R-1)$ and $2R$, using \eqref{eq:momentar} and \eqref{eq:fnorm}, and noting that $(\max_j\#_j)^{1/(2R)}\ll1$ by (U2), since $J\log L=o(R)$, we obtain
\begin{equation}\label{eq:pairing}
|\langle f_\sigma,\mathcal Af_\sigma\rangle_*|\ll d_0YMN'L^{2C-E_*}.
\end{equation}

\emph{Removing restrictions.} Since $\mathcal A=1_{\mathrm{good}}\mathcal K1_{\mathrm{good}}$, the bound \eqref{eq:rootedge} and $\sup|f_\sigma|\le L^C$ give
\begin{equation}\label{eq:goodremoved}
\langle f_\sigma,\mathcal Kf_\sigma\rangle_*=\langle f_\sigma,\mathcal Af_\sigma\rangle_*+O\bigl(d_0YMN'L^{2C}(L^{3A_0}\ff^{-1/3}+x^{-c_1})\bigr).
\end{equation}
Now $C_*^2\prod_i(V_i(J+1))^{-1}=\prod_iV_i^{-(J+2)}J!$. Dividing by $d_0$ turns the factor $d_0/D$ into $1/D$, and $J!/D$ over unordered lists is $1/D$ over ordered tuples. By (U4) this is an ordered harmonic draw, with total mass one over all dyadic $d_0$. Let $w(a,b)$ be the probability that the draws are distinct within each band and avoid $a_i,b_i$. Then, by the bijection above and the treatment of $t=0$,
\[
\sum_{d_0}\frac1{d_0}\langle f_\sigma,\mathcal Kf_\sigma\rangle_*=\prod_iV_i^{-2}\sum_{(a,b)=1}\sigma(a)\bar\sigma(b)w(a,b)\mathcal D(a,b)+O\bigl(XL^{2C+3+3A_0}\bigr).
\]
A union bound gives $0\le1-w(a,b)\ll_{K_0}(J+1)^2\ff^{-1}\ll L\ff^{-1}$, and there are $O(L)$ values of $d_0$. The error terms collected so far are $XYL^{2C+3+3A_0}\ff^{-1}$ from \eqref{eq:split-maj} and from $t=0$, then $XYL^{2C+4+3A_0}\ff^{-1}$ from $1-w(a,b)$ and the bound on $\sum|\mathcal D(a,b)|$, and $XYL^{2C+1+3A_0}\ff^{-1/3}$ from \eqref{eq:goodremoved} summed over $d_0$. We require $C_\flat\ge9A_0+3E_*+9$; then each of them is $\ll XYL^{2C+1-E_*}$. So \eqref{eq:split-maj}, \eqref{eq:pairing} and \eqref{eq:goodremoved} give
\[
Q_Y^\xi-Q_Y^{\xi,\mathrm{maj}}\ll XYL^{2C+1-E_*},
\]
which is $\ll XYL^{-2D_*-5}$ on taking $E_*>2D_*+2C+8$. This fixes $E_*$, and then $A_0$ and $K_0$. These choices do not depend on $\nu$.

\emph{Major arcs.} It remains to bound $Q_Y^{\xi,\mathrm{maj}}$. The set $\mathcal M_\nu$ has $O(|\nu|L^{2A_0})$ arcs, with denominators $q\ll|\nu|L^{A_0}$ and widths $\ll L^{A_0}/Y$. Fix an arc and write $\theta=h/q+\lambda/Y$, with $\lambda\ll L^{A_0}$, so that $d\theta=d\lambda/Y$. We require $C_\flat>3A_0$. Then, for large $x$, the arcs are pairwise disjoint, because distinct fractions with denominators $\ll|\nu|L^{A_0}$ differ by $\gg_\nu L^{-2A_0}$, while $Y\gg\ff\ge L^{C_\flat}$. Also $q<\ff$, so band primes and $Z$-sifted integers are units modulo $q$ by (U1), but $m,r$ need not be. Write $m=s_0m_1$ and $r=s_0'r_1$ with $s_0,s_0'\mid q^\infty$ and $(m_1r_1,q)=1$, and fix $s_0,s_0'$. The phase $e(h(bmk-ars-\nu(a-b))/q)$ is then a function on the six unit groups of $a,b,m_1,k,r_1,s$, so it is a combination of products of six characters modulo $q$ with total coefficient mass at most $q^6$. Fix one product $\chi_a(a)\chi_b(b)\chi_m(m_1)\chi_k(k)\chi_r(r_1)\chi_s(s)$.

Let $w=bmk/(YX)$ and $w'=ars/(YX)$, both in $[1,16]$ on the support. With $\Phi(u)=\psi_\nu(u)e(\lambda u)$, the remaining kernel is $\Phi(X(w-w'))\,e(\nu\lambda b/Y)\,e(-\nu\lambda a/Y)$. Fix $\phi_0\in C_c^\infty((0,\infty))$ equal to $1$ on $[1,16]$. In the coordinates $z=\log w'$, $\zeta=X\log(w/w')$ put
\[
K(z,\zeta)=\phi_0(e^z)\,\phi_0(e^{z+\zeta/X})\,\Phi\bigl(Xe^z(e^{\zeta/X}-1)\bigr).
\]
Then $K$ has support in a fixed compact set and $\partial_z^{j_1}\partial_\zeta^{j_2}K\ll_{j_1,j_2}L^{A_0(j_1+j_2)}$. Fourier inversion, with $t=Xv$, gives on the support
\[
\Phi(X(w-w'))=\frac1X\iint_{\mathbb R^2}F\Bigl(\frac tX,s\Bigr)w^{it}(w')^{i(s-t)}\,dt\,ds,
\]
where $F(v,s)\ll_j(1+|v|L^{-A_0})^{-j}(1+|s|L^{-A_0})^{-j}$ for every $j$.
Let
\begin{gather*}
B_\lambda(t)=\prod_iV_i^{-1}\,\frac1Y\sum_{b\in A_T}\bar\xi(b)\,\psi_0\Bigl(\frac bY\Bigr)e\Bigl(\frac{\nu\lambda b}Y\Bigr)\chi_b(b)b^{it},\\
M_\alpha^{(s_0)}(t)=\frac1M\sum_{\substack{s_0\mid m\\(m/s_0,q)=1}}\alpha_m\chi_m\Bigl(\frac m{s_0}\Bigr)m^{it},\qquad N_\beta(t)=\frac1{N'}\sum_k\beta_k\chi_k(k)k^{it},
\end{gather*}
and put $Q_1=B_\lambda M_\alpha^{(s_0)}N_\beta$. Let $Q_2$ be the analogous product in the variables $a,r,s$, with $\xi,\bar\alpha,\bar\beta$, $-\lambda$, $s_0'$ and $\chi_a,\chi_r,\chi_s$. Since $(YMN')^2X^{-1}Y^{-1}=XY$, the contribution of the fixed data to $Q_Y^{\xi,\mathrm{maj}}$ is $XY$ times an integral over $\lambda$ of
\begin{equation}\label{eq:arcint}
\iint F\Bigl(\frac tX,s\Bigr)Q_1(t)Q_2(s-t)(YX)^{-is}\,dt\,ds.
\end{equation}

On every interval $I$ of length $T\ge1$, the mean value theorem for Dirichlet polynomials gives
\begin{equation}\label{eq:mvmaj}
\int_I|M_\alpha^{(s_0)}(t)N_\beta(t)|^2\,dt\ll L^{2C+3}s_0^{-1}(1+T/X),
\end{equation}
because the coefficient at $n$ is $\ll L^C\tau(n/s_0)1_{s_0\mid n}/X$. Also $|B_\lambda|\ll1$ by (U4). So Cauchy's inequality gives $\int_I|Q_1(t)Q_2(s-t)|\,dt\ll L^{2C+3}(s_0s_0')^{-1/2}(1+T/X)$, uniformly in $s$. By the decay of $F$, the part of \eqref{eq:arcint} with $|s|>L^{A_0+1}$ or $|t|>XL^{A_0+1}$ is $\ll_DL^{-D}(s_0s_0')^{-1/2}$ for every $D$. On the rest $|F|\ll1$ and $|s-t|\le2XL^{A_0+1}$, and $Q_1,Q_2$ have the same shape. So it is enough to show, for every fixed $A_\dagger$,
\begin{equation}\label{eq:arcL2}
\int_{|t|\le2XL^{A_0+1}}|B_\lambda(t)M_\alpha^{(s_0)}(t)N_\beta(t)|^2\,dt\ll L^{-2A_\dagger}s_0^{-1}.
\end{equation}

Let $g(y)=y\psi_0(y)e(\nu\lambda y)$, so that $g(y)=\int_\mathbb R\hat g(u)y^{iu}\,du$ with $\|\hat g\|_1\ll L^{2A_0}$. Since $\psi_0(b/Y)e(\nu\lambda b/Y)/Y=g(b/Y)/b$, extracting the prime of band $1$ from $b$ gives, by the multiplicativity of $\xi$,
\[
B_\lambda(t)=\int_\mathbb R\hat g(u)Y^{-iu}\Bigl(\frac1{V_1}\sum_{p\in\Pp_1}\frac{\bar\xi(p)\chi_b(p)p^{i(t+u)}}p\Bigr)H(t+u)\,du,
\]
where $|H|\le1$ by (U4). Split $\Pp_1$ into $O(L)$ pieces $\Pp_1\cap[P,2P)$. On each the bracket is $V_1^{-1}P_s(t+u)$, with $P_s$ as in Lemma~\ref{lem:sparse}, $\chi=\chi_b$ and $v_p=\bar\xi(p)P/p$, and $2P>\ff\ge L^{C_\flat}$ and $\log P\le L^\vartheta$ by (U1). By Minkowski's inequality and $V_1^{-1}\ll_c1$, it suffices to prove \eqref{eq:arcL2} with $P_s(t+u)$ in place of $B_\lambda(t)$, uniformly in $u$, for larger $A_\dagger$.

Let $A_s,A'$ be large, and let $C_\flat$ satisfy the condition of Lemma~\ref{lem:sparse} for this $A_s$. Where $|P_s(t+u)|\le L^{-A_s}$, the bound \eqref{eq:mvmaj} gives $\ll L^{-2A_s+2C+4+A_0}s_0^{-1}$. The rest lies in the union of the family $\mathcal I$ of Lemma~\ref{lem:sparse}, with $B=A_0+2$. There $|P_s|\ll1$. Next, $s(m)=s_0s_1$ with $(s_1,q)=1$, and $r(m)=d$ is prime to $q$ since $q<Z$. So for $|t|\le x^2$
\[
|M_\alpha^{(s_0)}(t)|\le\frac1M\sum_{\substack{(s_1,q)=1\\P^+(s_1)\le Z}}\Bigl|\sum_{d\in I(s_0s_1)}\mu(d)R_Z(d)\chi_m(d)d^{i(t+v)}\Bigr|\ll\frac{L^{1-A'}}{s_0}
\]
by Lemma~\ref{lem:mellin}. Indeed each interval $I(s_0s_1)$ lies above $U$ and in $[H,2H]$ with $H=M/(s_0s_1)$, it is empty unless $H\gg U$, one has $|t+v|\le x^3$, and $\sum_{P^+(s_1)\le Z}1/s_1\ll L$. With Lemma~\ref{lem:sparse} this part is $\ll L^{2-2A'+2C+1}s_0^{-2}$, which proves \eqref{eq:arcL2} on taking $A_s,A'$ large. Finally sum over $\lambda$, the $q^6$ characters, the arcs and $s_0,s_0'$, using $\sum_{s_0\mid q^\infty}s_0^{-1/2}\le\tau(q)^2$, and choose $A_\dagger$ large in terms of $A_0$, $C$ and $D_*$. Then $A_s$ and $A'$ are chosen in terms of $A_\dagger$, and $C_\flat$ after them. This gives $Q_Y^{\xi,\mathrm{maj}}\ll XYL^{-2D_*-5}$ for the $K_0$ just fixed, and Theorem~\ref{thm:engine} is proved.

\section{Three auxiliary estimates}\label{sec:aux}

\begin{lemma}\label{lem:zetasum}
Fix $\delta,C_0>0$. There is $c=c(\delta,C_0)>0$ such that for $N\ge x^\delta$, every interval $J\subset[N,2N]$ and $1\le|u|\le x^{C_0}$,
\[
\sum_{n\in J}n^{iu}\ll\frac N{|u|}+N^{1-c}.
\]
\end{lemma}

\begin{proof}
By conjugation take $u>0$. If $u\le N^{1/3}$, comparison with the integral gives $\sum_{n\in J}n^{iu}=\int_Jy^{iu}\,dy+O(1+u)\ll N/u$. Let $u>N^{1/3}$. Fix $\delta_1\in(0,1/4]$ with $4.45\,C_0\delta_1^{1/2}\le\delta/2$, and put $T=N^{3\delta_1/4}$, so that $T\le u/2$ for large $x$. For $N\le y\le2N+1$ and $c_0=1+1/\log y$, \cite[Corollary~5.3]{MV} gives
\[
\sum_{n\le y}n^{iu}=\frac1{2\pi i}\int_{c_0-iT}^{c_0+iT}\zeta(s-iu)\frac{y^s}s\,ds+O\Bigl(\frac{yL}T\Bigr).
\]
Move the line to $\Re s=1-\delta_1$. No pole is crossed, since $|\Im(s-iu)|\ge u/2$. By \cite[Theorem~1]{Ford} for $\Re s\le1$, and the elementary bound $\zeta(\sigma+i\tau)\ll\log(|\tau|+2)$ for $\sigma\ge1$, $|\tau|\ge1$, in this region $\zeta(s-iu)\ll u^{4.45\delta_1^{3/2}}L\ll N^{\delta_1/2}L$; the second bound is the choice of $\delta_1$, with $u\le x^{C_0}\le N^{C_0/\delta}$. Therefore the sum is $\ll N^{1-\delta_1/4}L^2$.
\end{proof}

For the next lemma let $C_\flat\ge1$ be a constant, let $2P\ge L^{C_\flat}$ and $\log P\le L^\vartheta$, let $\mathcal P\subset[P,2P)$ be a set of primes, let $\chi$ be a Dirichlet character, and put $P_s(t)=P^{-1}\sum_{p\in\mathcal P}v_p\chi(p)p^{it}$ with $|v_p|\le1$. Let $N_\beta(t)=N'^{-1}\sum_{k}\beta_k\chi'(k)k^{it}$ be supported on a subinterval of $(N',2N']$, where $N'\ge x^{1/6}$, $|\beta_k|\le L^C$ and $\chi'$ is a Dirichlet character.

\begin{lemma}\label{lem:sparse}
Fix $A_s,B>0$, let $c_z=c(1/6,2)$ be the constant of Lemma~\ref{lem:zetasum}, and suppose that $C_\flat\ge6(2A_s+2)/c_z$. Let $X\asymp x$ and $u\in\mathbb R$, and let $\mathcal I$ be the family of intervals $[n,n+1)$, $n\in\Z$, which meet $\{t:|t|\le XL^B,\ |P_s(t+u)|>L^{-A_s}\}$. Then, for large $x$, $|\mathcal I|\le\exp((2A_s+2)L/C_\flat)$ and
\[
\sum_{I\in\mathcal I}\sup_{t\in I}|N_\beta(t)|^2\ll L^{2C+1},
\]
uniformly in $u$, $\mathcal P$, the $v_p$, $\chi$, $\chi'$ and $\beta$.
\end{lemma}

\begin{proof}
Let $T_0=4XL^B$ and $j=\lfloor\log T_0/\log(2P)\rfloor$, so that $1\le j\le(1+o(1))L/(C_\flat\log L)$, and expand $F(t)=P_s(t+u)^j=\sum_{n\le(2P)^j}c_nn^{it}$. By unique factorization, $\sum_n|c_n|^2\le P^{-2j}\,j!\,|\mathcal P|^j\le j!(2/P)^j$. Pick $t_I\in I$ with $|P_s(t_I+u)|>L^{-A_s}$, and split $\mathcal I$ into three classes by $n\bmod3$, so that within a class the points are $2$-separated. From $|F(t)|^2\ll\int_{t-1/2}^{t+1/2}(|F|^2+|FF'|)$, the mean value theorem for Dirichlet polynomials, applied to $F$ and $F'$, and Cauchy's inequality,
\[
\sum_I|F(t_I)|^2\ll T_0L\sum_n|c_n|^2,
\]
since $(2P)^j\le T_0$. As $|F(t_I)|\ge L^{-A_sj}$, this gives $|\mathcal I|\ll L^{2A_sj}T_0L\,j!(2/P)^j$. Now $\log T_0-j\log P\le\log(2P)+j\log 2$ and $\log j!\le j\log L$. So the logarithm of the right side is at most $(2A_s+1)j\log L+O(j+L^\vartheta)$, which is at most $(2A_s+2)L/C_\flat$ for large $x$. For a start of size $\log L$ the term $\log j!$ is of the same order as the others.

For the second claim, in each $\bar I$ choose $t_I$ where $|N_\beta|$ attains its maximum, and take one class. By duality,
\[
\sum_I|N_\beta(t_I)|^2\le\max_I\sum_J|G_{I,J}|\sum_k\frac{|\beta_k|^2}{N'^2},\qquad G_{I,J}=\sum_{N'<k\le2N'}k^{i(t_I-t_J)}.
\]
Here $G_{I,I}\ll N'$, and for $I\ne J$ Lemma~\ref{lem:zetasum} with $\delta=1/6$, $C_0=2$ gives $G_{I,J}\ll N'/|t_I-t_J|+N'^{1-c_z}$. The points are separated, so that $\sum_{J\ne I}|t_I-t_J|^{-1}\ll\log(2+|\mathcal I|)\ll L$, and $|\mathcal I|N'^{-c_z}\le1$, since $N'\ge x^{1/6}$ and $(2A_s+2)/C_\flat\le c_z/6$. So the maximum is $\ll N'L$, and the sum is $\ll L^{2C+1}$.
\end{proof}

For coprime positive integers $u,v$ let $g(u,v)=\bigl(\begin{smallmatrix}u&c\\v&d\end{smallmatrix}\bigr)\in\mathrm{SL}_2(\Z)$ be the completion with $0\le c<u$.

\begin{lemma}\label{lem:rootcount}
Let $A,B\ge2$ be reals, let $S\ge1$ be squarefree, and let $g_0\in\mathrm{SL}_2(\Z/S\Z)$. For intervals $I_1,I_2\subset[1,16]$ and $I_3\subset[0,1)$, the number of coprime $u,v\ge1$ with $u/A\in I_1$, $v/B\in I_2$, $c/u\in I_3$ and $g(u,v)\equiv g_0\pmod S$ equals
\[
\frac{AB|I_1||I_2||I_3|}{\zeta(2)\,|\mathrm{SL}_2(\Z/S\Z)|}+O\bigl(ABS^2\min(A,B)^{-1/100}\bigr).
\]
\end{lemma}

\begin{proof}
This is \cite[Lemma~3.3]{PD} with an explicit error term; compare \cite[Lemma~A.1]{LWW}. For $m\ge1$ let $K_m(h,k)=\sum_{y\in(\Z/m)^*}e((hy+k\bar y)/m)$. Orthogonality gives $\sum_{h,k}|K_m(h,k)|^4=m^2T_m$, where $T_m$ counts units with $y_1+y_2\equiv z_1+z_2$ and $\bar y_1+\bar y_2\equiv\bar z_1+\bar z_2$. Eliminating $z_2$ gives $m\mid(y_1+y_2)(z_1-y_1)(z_1-y_2)$. The map $(y_1,y_2,z_1)\mapsto(y_1+y_2,z_1-y_1,z_1-y_2)$ is at most two-to-one, so $T_m\le2\sum_{d_1d_2d_3=m}m^3/(d_1d_2d_3)=2m^2\tau_3(m)$. Since $K_m(hs,k\bar s)=K_m(h,k)$ for units $s$, the pair $(h,k)$ has an orbit of size $\varphi(m/(h,k,m))$. Therefore
\begin{equation}\label{eq:kloosterman}
|K_m(h,k)|\ll_\varepsilon m^{3/4+\varepsilon}(h,k,m)^{1/4}.
\end{equation}

Let $A\le B$. Lift $g_0$ to integers $\bigl(\begin{smallmatrix}u_0&c_0\\v_0&d_0'\end{smallmatrix}\bigr)$, and fix $u\equiv u_0\pmod S$. Let $R_u$ be the set of pairs $(c,v)$ modulo $uS$ with $c\equiv c_0$, $v\equiv v_0\pmod S$ and $cv\equiv ud_0'-1\pmod{uS}$. These conditions are equivalent to the congruence on $g$, with $d=(1+cv)/u$, and they imply $(c,u)=1$. At a prime dividing $(u,S)$ this is automatic, as $u_0d_0'-c_0v_0\equiv1$, and for each admissible $c$ there is exactly one $v$. So $\#R_u=u\prod_{p\mid u,\,p\nmid S}(1-1/p)$.

Let $S_1=(u,S)$ and $S_2=S/S_1$, which is prime to $uS_1$, and let $\gamma S_2\equiv1\pmod{uS_1}$. By the Chinese remainder theorem and orthogonality modulo $S_1$,
\[
\Bigl|\sum_{(c,v)\in R_u}e\Bigl(\frac{hc+kv}{uS}\Bigr)\Bigr|\le\frac1{S_1}\sum_{j\bmod S_1}\bigl|K_{uS_1}\bigl(\gamma h+ju,\gamma k(ud_0'-1)\bigr)\bigr|.
\]
Here $\gamma(ud_0'-1)$ is a unit modulo $uS_1$. If $0<\max(|h|,|k|)\le u^{0.02}$, the gcd in \eqref{eq:kloosterman} is at most $S_1u^{0.02}$, and we get the bound $\ll u^{0.76}S^2$. Smooth majorants and minorants of two intervals $J_1,J_2\subset\mathbb R/\Z$ at scale $\Delta=u^{-0.01}/100$, give the following: the zero frequency contributes $\#R_u|J_1||J_2|+O(u\Delta)$, the $O(u^{0.04})$ frequencies with $\max(|h|,|k|)\le u^{0.02}$ contribute $O(u^{0.80}S^2)$, and the trivial bound $\#R_u\le u$ with rapid decay gives $O(u^{0.93})$ for the rest. Thus
\[
\sum_{(c,v)\in R_u}1_{J_1}\Bigl(\frac c{uS}\Bigr)1_{J_2}\Bigl(\frac v{uS}\Bigr)=\#R_u|J_1||J_2|+O\bigl(u^{0.99}S^2\bigr).
\]
Now $c/u\in I_3$ is a torus interval of length $|I_3|/S$, and $BI_2$ splits at multiples of $uS$ into $O(B/(uS)+1)$ pieces. So for fixed $u$ the number of $(c,v)$ is $B|I_2||I_3|S^{-2}\prod_{p\mid u,\,p\nmid S}(1-1/p)+O((B/u+1)u^{0.99}S^2)$. Summing over $u\in AI_1$ with $u\equiv u_0\pmod S$, the error is $\ll BA^{0.99}S^2$, as $A\le B$. For the main term, expanding the product over divisors $\ell$ prime to $S$,
\[
\sum_{u}\prod_{p\mid u,\,p\nmid S}\Bigl(1-\frac1p\Bigr)=\frac{A|I_1|}{S\,\zeta(2)}\prod_{p\mid S}(1-p^{-2})^{-1}+O(\log2A),
\]
and $|\mathrm{SL}_2(\Z/S\Z)|=S^3\prod_{p\mid S}(1-p^{-2})$. This proves the case $A\le B$.

If $B<A$, note that $0<d\le v$, and that $\tilde g=\bigl(\begin{smallmatrix}v&v-d\\u&u-c\end{smallmatrix}\bigr)$ is the completion of $(v,u)^T$. The map $g\mapsto\tilde g$ is a bijection, also modulo $S$, and $(v-d)/v=1-c/u-1/(uv)$. Apply the first case with the two coordinates interchanged, enlarging or shrinking $1-I_3$ by $1/(AB)$. That changes the main term by $O(1)$.
\end{proof}

\section{Bands starting at a power of \texorpdfstring{$L$}{L}}\label{sec:low}

The estimate \eqref{eq:cofactorg} was proved for every start. With the lowest start, and with $T$ the set of the first $K_0$ bands, the multipliers $a\in A_T$ are at most a fixed power of $L$.

\begin{theorem}\label{thm:low}
Fix $c\ge2$, $0<\vartheta<1/2$, $0<\kappa<\kappa_0$ and $A>0$. There are fixed $K_0$, $B$ and $C_\flat$ such that the two estimates of Theorem~\ref{thm:cofactor} hold for the bands with any start $w_1$, $C_\flat\log L\le w_1\le L^\kappa$, with the uniformity stated there and uniformly in $w_1$. The same is true with any larger constant in place of $C_\flat$.
\end{theorem}

\begin{proof}
This is \eqref{eq:cofactorg} with $\fa=1$ and the same choice of $\gamma$ as for Theorem~\ref{thm:cofactor}. A start that is admissible for a larger constant is admissible for $C_\flat$.
\end{proof}

For the start $w_1=C_\flat\log L$ and $T=\{1,\dots,K_0\}$ every $a\in A_T$ is at most $\exp(c\sum_{i\le K_0}w_i)$, a fixed power of $L$. So Theorem~\ref{thm:low} concerns, for almost all $h$, the integers $ah-\nu$ with $a$ in a set of $L^{O(1)}$ multipliers of size $L^{O(1)}$. Theorem~\ref{thm:cofactor} is the case of the standard start.

\begin{corollary}\label{cor:modulilow}
For every $A>0$ there is $C_\sharp$ such that, for every fixed integer $b\ne0$ and all large $H$, all but $O_{A,b}(H(\log H)^{-A})$ integers $h\le H$ coprime to $b$ have at least $(\log h)^{C_\sharp-3}$ primes $p\equiv b\pmod h$ with $h<p\le h(\log h)^{C_\sharp}$.
\end{corollary}

The proof gives a very large $C_\sharp$: it exceeds $16^{K_0-1}$, where $K_0>180$ is the number of bands in Theorem~\ref{thm:low}.

\begin{proof}
Put $\nu=-b$, and fix $c=2$, $\vartheta=1/4$ and $\kappa=1/10$. Take $K_0,B,C_\flat$ from Theorem~\ref{thm:low} with $A+2$ in place of $A$; we may assume $B\ge1$, since a larger $B$ shortens the range of $w$. Let $s_*\ge1$ be an absolute constant, fixed below, and enlarge $C_\flat$ so that $C_\flat\ge3Bs_*$. For large $x$ let $L=\log x$, take the start $w_1=C_\flat\log L$, so that $w_i=16^{i-1}w_1$, take $T=\{1,\dots,K_0\}$, so that $T^-$ is empty, and take $\xi=1$ and $w=L^B$. All band primes exceed $L^{C_\flat}>w$. Put $\Sigma'=\sum_{i<K_0}w_i\le w_{K_0}/15$ and $Y_0=\exp\bigl(\frac32(\Sigma'+w_{K_0})\bigr)$, which is $L^\delta$ for a fixed $\delta\ge\frac32\cdot16^{K_0-1}$, and a continuous function of $x$. Consider the integers $h$ with $x/(2Y_0)<h\le x/Y_0$, $(h,\nu)=1$ and $h+\nu$ odd, so that $ah-\nu$ is odd for $a\in A_T$.

Fix such an $h$, and put $u=(x+\nu)/h$ and $u'=(2x+\nu)/h$, so that $x<ah-\nu\le2x$ means $u<a\le u'$. For large $x$ we have $Y_0/2\le u$, $u'\le5Y_0$ and $u'/u\ge3/2$. Let $a'$ be a product of one prime from each $\Pp_i$, $i<K_0$, so that $e^{\Sigma'}<a'\le e^{2\Sigma'}$. Then
\[
\frac u{a'}\ge\tfrac12\exp\bigl(\tfrac32w_{K_0}-\tfrac12\Sigma'\bigr)>e^{1.4w_{K_0}},\qquad\frac{u'}{a'}\le5\exp\bigl(\tfrac32w_{K_0}+\tfrac12\Sigma'\bigr)<e^{2w_{K_0}}.
\]
So the $a\in A_T$ with $u<a\le u'$ are exactly the products $a'p$ with $a'$ as above and $p$ a prime in $I=(P,P']$, where $P=u/a'$ and $P'=u'/a'$, and
\[
\sum_{\substack{a\in A_T\\x<ah-\nu\le2x}}\Lambda_w(ah-\nu)=\cw\sum_{a'}\#\bigl\{p\in I:\ (a'hp-\nu,q)=1\text{ for all primes }q\le w\bigr\}.
\]
We bound the inner count from below, for fixed $a'$, by sieving the primes $p\in I$. Let $q\le w$ be prime. If $q=2$, then $a'hp-\nu$ is odd. If $q$ is odd and $q\mid h$, then $q\nmid\nu$, and $q\nmid a'hp-\nu$. If $q\mid\nu$, then $q\nmid h$, and $q\nmid a'hp$, because $a'p$ has only prime factors above $w$. For the remaining $q$, those in the set $\mathcal Q$ of odd primes $q\le w$ with $q\nmid h\nu$, the condition $q\mid a'hp-\nu$ says that $p$ lies in the reduced class $\nu(a'h)^{-1}$ modulo $q$. Hence, for squarefree $d$ composed of primes of $\mathcal Q$, the number of $p\in I$ with $d\mid a'hp-\nu$ is the number of primes of $I$ in one reduced class modulo $d$, which we write as $\pi(I)/\varphi(d)+R_d$, with $\pi(I)$ the number of primes in $I$. The sieve has dimension one, with density $1/(q-1)$ at $q\in\mathcal Q$. By the fundamental lemma of the sieve with level $D=w^{s_*}$, if $s_*$ is a sufficiently large absolute constant, the inner count is at least
\[
\frac12\,\pi(I)\prod_{q\in\mathcal Q}\Bigl(1-\frac1{q-1}\Bigr)-\sum_{d\le D}|R_d|.
\]
Now $D=L^{Bs_*}\le L^{C_\flat/3}\le P^{1/3}$, since $P>e^{1.4w_{K_0}}\ge L^{1.4C_\flat}$. So the Bombieri--Vinogradov theorem \cite[Theorem~17.1]{IK}, which is uniform in the reduced class, applied at each height $t\in[P,P']$, gives $\sum_{d\le D}|R_d|\ll P(\log P)^{-5}$, after removing prime powers and summing by parts on this interval; the main term $\pi(I)/\varphi(d)$ comes from the modulus $1$ in that theorem. Here $\log P\asymp\log L\asymp\log w$, with constants depending on the fixed parameters, and $\pi(I)\gg P/\log P$ since $P'/P\ge3/2$. As in the proof of Corollary~\ref{cor:moduli}, $\cw\prod_{q\in\mathcal Q}(1-1/(q-1))\gg1$. Therefore $\cw$ times the inner count is $\gg P/\log P\gg Y_0/(a'\log L)$, and since $\sum_{a'}1/a'=\prod_{i<K_0}V_i\gg1$,
\[
\sum_{\substack{a\in A_T\\x<ah-\nu\le2x}}\Lambda_w(ah-\nu)\gg\frac{Y_0}{\log L}
\]
for every $h$ under consideration, with an implied constant that does not depend on $h$.

By Theorem~\ref{thm:low} at accuracy $A+2$, the corresponding sum with $\Lambda$ is at least half of this for all but $\ll xL^{-A-2}(\log L)/Y_0\ll(x/Y_0)L^{-A-1}$ of these $h$. Prime powers $ah-\nu$ occur for $O(x^{1/2+o(1)})$ values of $h$ only. For every other $h$ the sum with $\Lambda$ runs over primes $p=ah-\nu$ with $h<x<p\le2x<4Y_0h$ and $p\equiv b\pmod h$. They are distinct for distinct $a$, and each has weight at most $2L$, so there are $\gg Y_0/(L\log L)$ of them. Since $\log h=L+O(\log L)$ and $Y_0=L^\delta$, for large $x$ these primes are at most $h(\log h)^{\delta+1}$, and there are at least $(\log h)^{\delta-2}$ of them. As $x$ varies, $x/(2Y_0)$ takes all large values. Taking the ranges $(H',2H']$ with $H'=2^{-k}H\ge H(\log H)^{-A}$ proves the claim, with $C_\sharp=\delta+1$, for the $h$ with $h+\nu$ odd. The other $h$ coprime to $\nu$ are odd, with $\nu$ odd. Then $2h$ is coprime to $\nu$ and $2h+\nu$ is odd, and a prime $p\equiv b$ modulo $2h$ with $p>2h$ is one modulo $h$ with $p>h$. The primes found for the modulus $2h$ are less than $8Y_0h\le h(\log h)^{\delta+1}$, and there are at least $(\log2h)^{\delta-2}\ge(\log h)^{\delta-2}$ of them. So the corollary holds with $C_\sharp=\delta+1$, which does not depend on $b$.
\end{proof}

\begin{remark}\label{rem:lowosc}
In Corollary~\ref{cor:modulilow} the moduli are $h=x/y$ with $y$ a fixed power of $L$. This is inside the range $\log(x/Q)\le(1-\varepsilon)A(\log_2x)^2/\log_3x$ of \cite[(2.15)]{FGHM}, so the comparison of ranges in the remark on \cite{FG,FGHM} in the last section is not available here. We can say the following, from the statements of \cite{FGHM}. Theorem~A1 there chooses the residue class for each modulus. Theorem~A3 and Corollary~2.2 there concern a class that grows with $x$. Proposition~2.1 there is an upper bound for the signed sum over the moduli $q\sim Q$, for each class $a$ with $0<|a|<(\log x)^A$. None of these is a lower bound for the deviation in a fixed class, and $b$ is fixed here. Moreover Corollary~\ref{cor:modulilow} gives at least $(\log h)^{C_\sharp-3}$ primes below $h(\log h)^{C_\sharp}$, allows $O(H(\log H)^{-A})$ exceptional moduli and does not assert an asymptotic count, and Theorem~\ref{thm:low} compares the primes with $\Lambda_w$ on the multipliers $a\in A_T$, not with a constant density on the whole progression. So again we find no conflict, which is not evidence for the theorem. In \cite{FG} the classes grow with $x$. For a fixed class there is \cite{FG3}: for each $N>2$ and each fixed $a\ne0$ there is $\delta_N>0$ such that, for large $Q$, at least $Q^{1-1/\log\log Q}$ moduli $q\in(Q,2Q]$ prime to $a$ have $\pi(q\log^Nq;q,a)>(1+\delta_N)\pi(q\log^Nq)/\varphi(q)$, and as many have the reverse inequality with $1-\delta_N$. In the proof given there the moduli are taken from a progression modulo a product $P$ of primes up to $z=\log Q/(\log\log Q)^2$, chosen so that an unusual number of the $r\le\log^NQ$ prime to $a$ have $a+rq$ prime to $P$. It is remarked there that the number of moduli can be raised to $Q/\exp(\log^\varepsilon Q)$, which is still $o(Q(\log Q)^{-A})$ for every $A$. The model $\Lambda_w$ sifts by all primes up to $w\ge L$, so a deviation of this kind from the constant density does not by itself contradict Theorem~\ref{thm:low}; and \cite{FG3} does not assert that any of these progressions has no prime up to $q\log^Nq$.

The question in Corollaries~\ref{cor:moduli} and \ref{cor:modulilow} is that of \cite{Gr89}. For fixed $a\ne0$ let $p(q,a)$ be the least prime greater than $a$ in the class $a$ modulo $q$. It is proved there, from the theorem of Bombieri, Friedlander and Iwaniec, that $p(q,a)<q^2/g(q)$ for almost all $q$ prime to $a$ whenever $\log g(x)=o(\log x)$ and $x^2/g(x)$ is increasing, and, by a second moment with an upper bound sieve, that $p(q,a)<bq\log q$ on a set of $q$ of positive lower density, for each $b>0$. Conjecture~1 there is that $p(q,a)<q(\log q)f(q)$ for almost all $q$ prime to $a$, for every $f$ tending to infinity. It is proved there under a strong form of the prime $k$-tuples conjecture, and it is recalled there that the same bound for almost all $q$ and almost all classes $a$ is a theorem of Elliott and Halberstam and of Wolke. In the other direction it is recalled there that, by Prachar and Schinzel, for an absolute $c>0$ and every $a\ne0$ there are infinitely many $q$ prime to $a$ with $p(q,a)>cq\log q\,\log_2q\,\log_4q/(\log_3q)^2$. Compared with Conjecture~1, the two corollaries have the weaker bounds $q\exp((\log q)^\kappa)$ and $q(\log q)^{C_\sharp}$ for the prime, and a stronger bound for the exceptional moduli, with a power of $\log H$ saved. So neither corollary implies the conjecture; and the conjecture implies their bounds for one prime outside a set of moduli of density zero, but neither the saving in the exceptional set nor the number of primes. For a fixed class and almost all moduli we know of no unconditional result beyond Theorem~1 of \cite{Gr89}, although our search was limited; Theorem~3 there counts the moduli with $p(q,a)<qf(q)$ when $f$ tends to infinity, is eventually strictly increasing and is $o(\log q)$, and these have density zero. Statements this far beyond them should be weighed with the status of the method in mind; it is stated in the introduction.
\end{remark}

\section{Remarks}

\begin{remark}\label{rem:order}
The parameters are chosen in this order, all before $x$. First $c,\vartheta,\kappa$ with $\kappa<\kappa_0$; in Theorems~\ref{thm:mobius}--\ref{thm:cramer} they are functions of $\eta$. Next the target $A$ in \eqref{eq:cofactorg}, with $A=1$ in Theorems~\ref{thm:mobius} and \ref{thm:cramer} and $A=2$ in Theorem~\ref{thm:chowla}; in Theorem~\ref{thm:divisor} Lemma~\ref{lem:trunc} raises the accuracy to a value depending on $C$. It gives $B$ and the $C,D_*$ of Theorem~\ref{thm:engine}, through exponents of $L$ in \S\ref{sec:typeI} that are absolute once $A$ is fixed and do not involve $K_0$. Then $E_*>2D_*+2C+8$, $A_0>E_*+1$ and $K_0\ge(2E_*+2)/\kappa$, in this order. None of these depends on $\fa$, $\nu$ or the forms.\par Last comes $C_\flat$. With $A$ the accuracy at which \eqref{eq:cofactorg} is applied, it must satisfy $C_\flat\ge10(21A+90+3C_2)$ in \S\ref{sec:typeI}, and in \S\ref{sec:engine} the conditions $C_\flat\ge30\kappa K_0+1$, $C_\flat\ge20(K_0+3A_0+E_*+2)$, $C_\flat\ge9A_0+3E_*+9$, $C_\flat>3A_0$ and $C_\flat\ge6(2A_s+2)/c_z$, where $A_s$ is fixed in the treatment of the major arcs. No constant chosen before $C_\flat$ depends on it. For the standard start $\ff=\exp(L^\kappa)\ge L^{C_\flat}$ for large $x$, whatever $C_\flat$ is. The quantities $J$, $R$, $Z$, $U$, $E$, $Q$ and, for a given start, the bands are functions of $x$ and of $c,\vartheta,\kappa$. In the standard-start conclusions, the fixed forms, $\fa$, $\nu$ and $K_0$ affect the implied constants and the threshold for $x$; in Corollary~\ref{cor:modulilow}, $K_0$ and $C_\flat$ also determine the explicit exponent $C_\sharp=1+C_\flat(16^{K_0}-1)/10$, while the sources of ineffectivity are described in the final remark. The condition $2\vartheta+3\kappa<1$ is used only through (U3), and Theorem~\ref{thm:moment} does not need it.
\end{remark}

\begin{remark}
What disappears from \cite[\S\S4.4--4.5]{LWW}, and why:
\begin{itemize}
\item \emph{Ghost operators and damping} were there to absorb the multiplicity when a position meets several retained copies of a prime \cite[(4.37)]{PD}. With no damping there are no ghosts, and with one register per prime there is no multiplicity.
\item \emph{The truncation at $L^2$ retained primes} controlled ghost births. Here $|E|\le KR$ automatically.
\item \emph{The rank expansion} restored the distinctness of births, which is not a local condition. Here no restoration is needed: in the vacuum channel two births of the same prime factor, and the correlation between them is carried by the stored channel. This is exact, because
\[
\mathbb E\bigl[1_{\ell_p=\lambda}1_{\ell_p=\lambda'}\bigr]=\frac1{(p+1)^{2}}+\frac{\bra\lambda Q_p\ket{\lambda'}}{p+1}:
\]
the first term is the vacuum channel, and the second is the stored channel.
\end{itemize}
Centred operators and signed closed-walk moments go back to \cite[\S1.5]{HR} and \cite{Pi}, and an orthogonal mean-zero decomposition appears on the list coordinates, in a different role, in \cite[\S4]{WDG}.
\end{remark}

\begin{remark}
The exponent $1/2$ has two sources. First, for fixed $c,\vartheta,\kappa$ the bound is an absolute value over the integers with fewer than $K_0$ marked bands, of density $L^{-\gamma_0+o(1)}$ with $\gamma_0=(\vartheta-\kappa)\frac{\log c}{\log(8c)}<\vartheta$ as in \eqref{eq:gamma} (which can be made arbitrarily close to $\vartheta$, and hence to $1/2$, by taking $\kappa$ small and $c$ large); so an exponent beyond $1/2$ needs a larger $\vartheta$ or cancellation among the unmarked integers; for arbitrary $f$ the second option is limited by Proposition~\ref{prop:sharp}. Second, $\vartheta<1/2$ is a limit of this implementation, and we do not claim that it is a barrier. It is a mixing time. The operator has an entry of size about $L^{-O(1)}$ at the prime scale, so a moment of order $2R$ averaged over $n\asymp d_0Y$ positions cannot exclude one unit eigenvalue with a flat eigenvector unless $R\log L\gg\log(d_0Y)$, and $\log Y$ can be of size $L^\vartheta$. A path then uses about $R$ primes of logarithmic size up to $L^\vartheta$, and the root replacement prescribes a residue modulo each of them. So $S$ stays below a power of $x$ only if $R\,L^{\vartheta}\ll L$, which forces $2\vartheta<1$, up to smaller powers. Getting past this needs a different input, such as an equidistribution theorem for $\mathrm{SL}_2$ roots to moduli that are not powers of $x$, or a way to prescribe fewer residues. For a different class of arguments, dilation--spectral certificates, \cite[Corollary~6.11]{W} proves a ceiling on the same scale, $\exp(O(\sqrt{\log x}))$, for parity on rough integers. That class does not contain the argument here, and we do not know whether the two limits have a common explanation. Corollary~\ref{cor:parity} extends \cite[Remark~6.17]{W} to the range $\log Z_0\le L^{1/2-2\eta}$.
\end{remark}

\begin{remark}
In Theorem~\ref{thm:chowla} the set estimated absolutely consists of the $n$ for which both forms have fewer than $K_0$ marked bands, of density $L^{-2\gamma_0+o(1)}$ for fixed $c,\vartheta,\kappa$ (with $2\gamma_0$ arbitrarily close to $2\vartheta<1$). Nothing in the proof sees the signs there: for $f=g=\mu1_{(\cdot,\Pi)=1}$, with $\Pi$ the product of the primes up to $\exp(L^{\vartheta})$, the sum runs over pairs of $\exp(L^\vartheta)$-rough integers and the theorem is the trivial bound. So a saving of more than $L$ would need cancellation of $\mu(n)\mu(n+\nu)$ on such pairs, which is parity at the roughness level of \cite[Corollary~6.11]{W}. For the sum over primes in Corollary~\ref{cor:parity} the argument at $n$ is not available, since a prime has no marked bands.
\end{remark}

\begin{remark}
In Theorem~\ref{thm:cramer} one cannot take $w=o(L^{1/2-\eta})$. For a primitive character $\chi$ modulo a prime $q\in(w,2w]$, the prime number theorem in progressions gives $\sum_{p\le x}(\log p)\chi(p+2)\sim-\chi(2)x/(q-1)$, because $p+2\not\equiv2\pmod q$, while $\sum_{n\le x}\Lambda_w(n)\chi(n+2)=o(x/q)$, because $\Lambda_w$ does not see $q$; and $x/q\gg x/w$ exceeds the error term. In Theorem~\ref{thm:mobius} the hypothesis on $g$ cannot simply be dropped, since $g=f=1$ gives a sum of size $x$. For a non-pretentious $g$ with arbitrary values on large primes the integers $n=kp$ with small $k$ have no bilinear structure, and the method saves nothing on them. Also, three or more correlated factors remain out of reach, because after Cauchy's inequality a further factor depends on $a$.
\end{remark}

\begin{remark}
Theorem~\ref{thm:cofactor} and Corollary~\ref{cor:moduli} concern moduli $q=x/y$ with $L^\kappa\ll\log y\ll L^\vartheta$, which overlaps the range of the oscillation theorems of \cite{FG,FGHM}. Take $\log y=L^\alpha$ with fixed $\alpha>0$. By \cite[Theorem~A1]{FGHM}, for moduli with few small prime factors and $\alpha<5/11$, there are classes $a_\pm$ coprime to $q$ and points $x_\pm$ near $x$ at which the relative deviation is at least $y^{-(1+\varepsilon)\delta_1}$ in each direction, with $\delta_1=\log(\log y/\log_2x)/\log(\log x/\log y)$. This is $\exp(-(1+\varepsilon)(\alpha/(1-\alpha)+o(1))L^\alpha)$. Theorem~A2 there holds for all $q$ and $\alpha<1/3$, with an extra factor $(\log x)^{-5}$ and with $\delta_2=3\log(\log y/\log_2x)/\log(\log x\log y)$. Theorem~A3 there bounds below the signed average $\sum_{q\sim Q_\pm,\,(q,a_\pm)=1}\Delta(x;q,a_\pm)/\phi(q)$, where $\Delta(x;q,a)$ is the relative deviation of the prime count in $a\pmod q$ as in \cite{FGHM}, for $\alpha<1/2$, with an extra factor $1/\log_2x$ and with $\delta_3=\log(\log y/\log_2x)/\log_2x$. At these $y$ all three stated lower bounds are far below every power of $L$, which says nothing about the true size of the deviations. The lower bound $xL^{-A}$ in \cite[(2.15)]{FGHM} comes from a dyadic block $q\sim Q/2$ with $\log(x/Q)\le(1-\varepsilon)A(\log_2x)^2/\log_3x$, which is outside our range, and its class depends on $x$ and $A$. Moreover those results count the whole progression, whereas Theorem~\ref{thm:cofactor} samples only $a\in A_T$ against the model $\Lambda_w$. So we find no conflict, which is not evidence for our theorems. These theorems are a caution for uniformity in the shift: our implied constants and the threshold for $x$ depend on $\nu$, so the residues that grow with $x$ in those theorems are not covered by what we prove. For a signed average over $q\sim Q$ with $2\le Q\le x/2$, \cite[Proposition~2.1]{FGHM} gives an upper bound when $0<|a|<(\log x)^A$. We have not attempted an extension to $|\nu|\le L^{C}$. For the bands of \S\ref{sec:low} the comparison is different; see Remark~\ref{rem:lowosc}.
\end{remark}

\begin{remark}\label{rem:twist}
Theorems~\ref{thm:mobius} and \ref{thm:chowla} allow twists. A bounded weight of fixed period $Q$ needs no new argument (with implied constants depending also on its bound and $Q$): split $n$ into classes $n=Qm+r$. The forms $a_iQm+a_ir+b_i$ have determinant $Q(a_1b_2-a_2b_1)\ne0$, and the theorems apply to them with any smaller $\eta'<\eta$: for large $x$ the threshold $\exp((\log(x/Q))^{1-\eta'})$ exceeds $\exp(L^{1-\eta})$, so the large-prime hypothesis still holds at the new scale. In particular Dirichlet characters of fixed modulus may be inserted at the two forms. For an archimedean twist let $v$ be real and let $g_1$ be of M\"obius type. Then the first estimate of \eqref{eq:cofactorg} holds for $g(n)=n^{iv}g_1(n)$, with an extra error $O(|v|)$ and uniformly in $v$. Indeed, if $\fa n+\nu=ah$, then $n^{iv}=\fa^{-iv}a^{iv}h^{iv}(1+O(|\nu v|/x))$. So $n^{iv}\Fb(\fa n+\nu)$ is, up to a total error $O(|v|)$, the form \eqref{eq:bilinear} with $\xi(a)a^{iv}$, which is still a product over $p\mid a$ of values in the unit disc, and $\fa^{-iv}\gamma(h)h^{iv}$; the function $g_1$ is unchanged. Hence Theorem~\ref{thm:mobius} holds with $N_1^{iv}g(N_1)$ in place of $g(N_1)$ for $|v|\le xL^{-2}$: the dyadic blocks below $x/L$ are trivial, and each remaining block uses $(\log L)^{O(K_0)}$ forms of bounded coefficient mass. In Theorem~\ref{thm:chowla} both functions may be twisted, with $|v_1|,|v_2|\le xL^{-2}$: the twisted $f$ is multiplicative, which is all that $S_1$ needs, in $S_2$ the forms exchange roles, so that $g_W$ is the twist of a function of M\"obius type, and $S_3$ is an absolute sieve bound, which the twists do not affect. The functions that must be of M\"obius type are the ones before twisting.
\end{remark}

\begin{remark}
The constants are ineffective. Two sources of ineffectivity in the analytic lemmas are the Siegel--Walfisz-type bound \cite[(5.80)]{IK} at low heights in Lemma~\ref{lem:mstt}, which feeds Lemma~\ref{lem:mellin}, and Siegel's theorem in the small-conductor zero-free argument of Lemma~\ref{lem:model}. Several of the deductions in \S\ref{sec:amp}, and the proof of Corollary~\ref{cor:modulilow}, use in addition the Siegel--Walfisz theorem or the Bombieri--Vinogradov theorem, which are ineffective for the same reason. The argument of \cite{GS} is not needed, since the large sieve in Lemma~\ref{lem:ls} replaces a large-sieve input for general multiplicative $f$ in progressions.
\end{remark}

\enlargethispage{2\baselineskip}
\medskip
\noindent\begin{minipage}{\linewidth}
\textsc{Independent Researcher}\\
\textit{Email:} \href{mailto:v@deltagray.com}{\texttt{v@deltagray.com}}
\end{minipage}
\end{document}